\documentclass[11pt,reqno]{amsart}
\usepackage{iftex}
\ifPDFTeX\usepackage[T1]{fontenc}\usepackage{lmodern}\fi
\usepackage{amsmath,amssymb,mathtools}
\usepackage[expansion=false]{microtype}
\usepackage[letterpaper,textwidth=6.3in,textheight=9.3in,centering,headheight=14pt,headsep=19pt]{geometry}
\usepackage[hypertexnames=false,colorlinks,linkcolor=black,citecolor=black,urlcolor=black]{hyperref}
\newtheorem{theorem}{Theorem}[section]
\newtheorem{lemma}[theorem]{Lemma}
\newtheorem*{gradineq}{Lemma}
\newtheorem{proposition}[theorem]{Proposition}
\newtheorem{corollary}[theorem]{Corollary}
\theoremstyle{remark}
\newtheorem{remark}[theorem]{Remark}

\newcommand{\tr}{\operatorname{tr}}
\newcommand{\osc}{\operatorname{osc}}
\newcommand{\Id}{\operatorname{Id}}
\newcommand{\cH}{\mathcal H}

\newcommand{\eps}{\varepsilon}

\newcommand{\cB}{\mathcal B}

\newcommand{\R}{\mathbb R}
\newcommand{\C}{\mathbb C}

\newcommand{\arxivref}[1]{\href{https://arxiv.org/abs/#1}{arXiv:#1}}
\numberwithin{equation}{section}

\newcommand{\HS}{\mathrm{HS}}
\allowdisplaybreaks[1]
\newcommand{\dd}{d}
\newcommand{\ii}{\mathrm i}
\newcommand{\F}{\mathcal F}

\newcommand{\QQ}{\mathcal Q}
\newcommand{\BB}{\mathcal W}

\newcommand{\oeff}{\Omega_{\mathrm{eff}}}
\newcommand{\Cls}{\mathcal C(K_F,\Omega)}
\title[Sharp Dini estimates on almost Hermitian manifolds]{Sharp Dini estimates for the complex Monge--Amp\`ere equation on compact almost Hermitian manifolds}

\author[Y.-J. Miao]{Yijie Miao}
\address{School of Mathematics, Southeast University, Nanjing 211189, P. R. China}
\email{yijiemiao@seu.edu.cn}

\author[B. Shen]{Bin Shen}
\address{School of Mathematics, Southeast University, Nanjing 211189, P. R. China}
\email{shenbin@seu.edu.cn}

\begin{document}
\begin{abstract}
We prove a global estimate for the real Hessian of solutions of the complex Monge--Amp\`ere equation on compact almost Hermitian manifolds of complex dimension at least two.
For log densities with a common Dini modulus and a uniform $L^\infty$ bound, the normalized solutions exist, are unique in $C^2$ and have equicontinuous Hessians in local coordinates.
The proof is purely elliptic and requires no a priori bound on the complex trace.
For continuous concave moduli, the Dini condition is also necessary on each fixed background, both for a uniform trace bound and for classical solvability throughout the data class.
\end{abstract}
\maketitle

\hypersetup{bookmarksdepth=2,linktoc=all}
\setcounter{tocdepth}{1}
\vspace{-0.75\baselineskip}
\tableofcontents
\vspace{-0.75\baselineskip}
\setcounter{tocdepth}{2}

\section{Introduction}\label{sec:intro}

In his solution of the Calabi conjecture, Yau~\cite{Yau} showed that one can prescribe the volume form of a K\"ahler metric in a fixed K\"ahler class.
Let $(M,\omega_g)$ be a compact connected K\"ahler manifold of complex dimension $n\ge2$.
For each smooth $F$ with $\int_M e^F\omega_g^n=\int_M\omega_g^n$, the complex Monge--Amp\`ere equation
\begin{equation*}
 (\omega_g+\ii\partial\bar\partial\varphi)^n=e^F\omega_g^n,\qquad
 \omega_g+\ii\partial\bar\partial\varphi>0,\qquad \sup_M\varphi=0
\end{equation*}
has a unique smooth solution.
The new Ricci form is $\operatorname{Ric}(\omega_g)-\ii\partial\bar\partial F$, so the $\partial\bar\partial$-lemma allows one to prescribe the Ricci form in its cohomology class.

Beyond the K\"ahler case, Cherrier~\cite{Cherrier} treated Hermitian surfaces and balanced manifolds.
On a compact Hermitian manifold, Tosatti and Weinkove~\cite[Corollary~1]{TW} proved existence and uniqueness with $F$ replaced by $F+b$, where $b$ is a constant determined by the equation.
Chu, Tosatti and Weinkove~\cite[Theorem~1.1]{CTW} extended this result to compact almost Hermitian manifolds.

In the K\"ahler case, Ko{\l}odziej~\cite{Kol98,Kol08} established an $L^\infty$ estimate and later H\"older continuity for $\varphi$ when the density $e^F$ belongs to $L^p$ for some $p>1$.
For the second derivatives, Yau's Laplacian estimate involves a lower bound for $\Delta_g F$.
How much regularity of $F$ is needed to control these derivatives?

Using integration by parts and Moser iteration, Chen and He~\cite{ChenHe} obtained a classical solution in $W^{3,p}$ for $F\in W^{1,p}$ with $p>2n$.
The Sobolev embeddings give $F\in C^\alpha$ and $\varphi\in C^{2,\alpha}$ with the same exponent $\alpha=1-2n/p$.
This led them to suggest that $F\in C^\alpha$ alone might suffice for $C^{2,\alpha}$ regularity~\cite[Section~4]{ChenHe}.

Chen and Cheng~\cite[Theorem~1.1(iii)]{ChenCheng} proved a gradient estimate when the modulus of continuity $\Omega$ of $F$ satisfies $\int_0^1\Omega(r)^2\,dr/r<\infty$.
For the second derivatives, they asked whether a bound on $\|F\|_{C^\alpha}$ gives a global bound on $\|\varphi\|_{C^{2,\alpha}}$~\cite[Conjecture~1.1]{ChenCheng}.
The corresponding interior estimate fails even for bounded potentials and constant density~\cite[Proposition~5.1]{LWZ}.

Li, Wang and Zheng~\cite[Theorem~1.1]{LWZ} answered this question affirmatively for bounded pluripotential solutions and every $0<\alpha<1$.
They first obtain $C^{1,\beta}$ estimates for $0<\beta<\alpha$ by elliptic approximation.
To improve $\beta$, they use the background heat semigroup to regularize $F$ and, for smooth data, study the auxiliary flow~\cite[(3.42)]{LWZ}
\begin{equation*}
 \frac{\partial\psi}{\partial t}
 =\log\frac{(\omega_g+\ii\partial\bar\partial\psi)^n}{\omega_g^n}
   -e^{t\Delta_g}F,\qquad \psi(0)=\varphi.
\end{equation*}
The elliptic equation gives $\partial_t\psi(0)=0$.
Using this cancellation, they obtain~\cite[(3.45)]{LWZ}
\begin{equation*}
 \|\partial_t\psi(t)\|_\infty\le Ct^{\alpha/2},\qquad
 \|\psi(t)-\varphi\|_\infty\le Ct^{1+\alpha/2}.
\end{equation*}

Weighted energy estimates and parabolic Moser iteration bound the complex trace at positive times independently of its initial size.
Interpolation with the estimate for $\psi(t)-\varphi$ then improves the H\"older exponent of $\nabla\varphi$.
After finitely many steps the exponent is large enough to apply the interior $C^{2,\alpha}$ estimate of Li, Li and Zhang~\cite{LLZ}.

The work of Li, Wang and Zheng led us to ask whether their global $C^{2,\alpha}$ estimate extends to compact almost Hermitian manifolds.
The integration by parts in the energy estimates~\cite[(2.1)]{LWZ} uses the closedness of the K\"ahler forms, and the interior estimate of Li, Li and Zhang requires holomorphic coordinates.
In general $\omega_g$ need not be closed and $J$ need not be integrable.

For $F\in C^\alpha$, Tosatti, Wang, Weinkove and Yang~\cite{TWWY} obtained a $C^{2,\gamma}$ estimate for some $\gamma>0$ on almost Hermitian manifolds, assuming a bound for the potential and an upper bound for its complex Laplacian.
Under the same bounds, Chu~\cite[Theorem~1.1]{Chu} recovered the full exponent $\alpha$ for smooth background forms by freezing the linearization and applying Schauder estimates.

The $C^0$ estimate of Chu, Tosatti and Weinkove~\cite[Proposition~3.1]{CTW} requires only a bound on $\|F\|_\infty$ once the background is fixed.
It remains to bound the complex Laplacian.
The equation controls the product of the eigenvalues of the deformed metric relative to the background metric, whereas we need an upper bound for their sum.

We first sought a purely elliptic proof of this bound for $F\in C^\alpha$.
We regularize the log density at successive scales and solve an auxiliary elliptic equation at each scale.
We then compare the largest eigenvalues of the real Hessians of two consecutive solutions.
For $F\in C^\alpha$, the oscillation of $F$ at scale $2^{-j}r$ is at most $C2^{-j\alpha}r^\alpha$.

In summing the comparison estimates, we found that each fractional power of the modulus is multiplied by a summable geometric factor.
Only the terms linear in the modulus require us to sum the oscillations themselves.
For a nondecreasing modulus $\Omega$, we have
\begin{equation*}
 (\log 2)\sum_{j=1}^\infty\Omega(2^{-j}r)
 \le \int_0^r\Omega(s)\,\frac{ds}{s}
 \le (\log 2)\sum_{j=0}^\infty\Omega(2^{-j}r).
\end{equation*}
This observation led us to ask whether Dini continuity suffices for a global Hessian bound and whether the condition is sharp.
We prove that a common Dini modulus and a uniform bound on $F$ suffice.
For continuous concave moduli, the Dini condition is necessary on each fixed manifold even for a uniform bound on the complex trace.

\subsection{Main results}\label{sec:modulus-intro}
Let $(M^{2n},J)$ be a compact connected smooth almost complex manifold without boundary, with $n\ge2$, and let $\omega_g$ and $\chi$ be smooth positive real $(1,1)$-forms on $M$.
We denote by $\nabla$ the Levi--Civita connection of the almost Hermitian metric $g(X,Y)=\omega_g(X,JY)$.
Following Chu, Tosatti and Weinkove~\cite[Section~2]{CTW}, we set
\begin{equation*}
 d^c\varphi=-d\varphi\circ J,\qquad
 \cH_J\varphi=\tfrac12(dd^c\varphi)^{1,1},\qquad
 \omega_\varphi=\omega_g+\cH_J\varphi.
\end{equation*}
For a real two-form $\eta$, $2\eta^{1,1}(X,Y)=\eta(X,Y)+\eta(JX,JY)$.
If $J$ is integrable, $\cH_J\varphi=\ii\partial\bar\partial\varphi$.

Given $F\colon M\to\R$, we seek a potential $\varphi$ and a constant $b\in\R$ such that
\begin{equation}\label{eq:main}
 \omega_\varphi^n=e^{F+b}\chi^n,\qquad
 \omega_\varphi>0,\qquad \sup_M\varphi=0.
\end{equation}
Here $\omega_\varphi>0$ means that $\omega_\varphi(X,JX)>0$ for every $X\ne0$.
Neither background form is assumed to be closed, and we impose no smallness condition on the Nijenhuis tensor of $J$ or on $\osc_M F$.

Fix $0<r_0\le1$.
A modulus is a nondecreasing function $\Omega\colon[0,r_0]\to[0,\infty)$ with $\Omega(0)=\Omega(0+)=0$.
We say that $F$ has modulus $\Omega$ if
\begin{equation*}
 |F(x)-F(y)|\le\Omega(d_g(x,y))\qquad(d_g(x,y)\le r_0).
\end{equation*}
The complex trace with respect to $\chi$ is $\tr_\chi\omega_\varphi=n\,\omega_\varphi\wedge\chi^{n-1}/\chi^n$.

For $K_F>0$ let $\Cls$ consist of all $F$ with this modulus and $\|F\|_\infty\le K_F$.
We use $\|u\|_{C^1}=\|u\|_\infty+\|du\|_{\infty,g}$ and the operator norm for $\nabla^2u$.

\begin{theorem}[Global estimates and classical solvability]\label{thm:modulus}
Suppose that
\begin{equation}\label{eq:dini}
 \int_0^{r_0}\Omega(s)\,\frac{\dd s}{s}<\infty.
\end{equation}
For every $F\in\Cls$, equation~\eqref{eq:main} admits a unique normalized classical solution $(\varphi,b)\in C^2(M)\times\R$.
It satisfies
\begin{align}
 |b|+\|\varphi\|_{C^1}+\|\nabla^2\varphi\|_\infty
   +\sup_M\tr_\chi\omega_\varphi&\le C,\label{eq:bound}\\
 C^{-1}\chi\le\omega_\varphi&\le C\chi.\label{eq:metric}
\end{align}
The constant depends only on $M,J,g,\chi,K_F,r_0$ and the function $\Omega$.
On each compact subset of a fixed chart the coordinate Hessians share a modulus of continuity depending only on the same data, the chart and the subset.
\end{theorem}

\begin{theorem}[Sharpness on each fixed background]\label{thm:B}
Assume that $\Omega$ is continuous and concave.
The following assertions are equivalent:
\begin{enumerate}\setlength{\itemsep}{1pt}
 \item $\Omega$ satisfies \eqref{eq:dini}.
 \item The smooth solutions of \eqref{eq:main} with $F\in\Cls$ have a common upper bound for $\tr_\chi\omega_\varphi$.
 \item These smooth solutions have a common bound for $\|\nabla^2\varphi\|_\infty$.
 \item Every $F\in\Cls$ admits a classical solution of \eqref{eq:main}.
\end{enumerate}
If \eqref{eq:dini} fails, then for any $o\in M$ there are smooth $F_N\in\Cls$ converging uniformly to some $F_\infty\in\Cls$.
The normalized solutions $(\varphi_N,b_N)$ for these $F_N$ satisfy $\sup_N\|\varphi_N\|_{C^1}<\infty$ and $\tr_\chi\omega_{\varphi_N}(o)\to\infty$.
For $F_\infty$ there is no positive form $\omega_\varphi$ satisfying \eqref{eq:main} with $\varphi\in C^2(M)$ for any $b\in\R$.
\end{theorem}

\begin{remark}
The necessity in Theorem~\ref{thm:B} concerns the whole data class.
A smooth function can have a non-Dini upper modulus.
The final remark in Section~\ref{converse} gives the criterion for arbitrary nondecreasing upper moduli.
\end{remark}

For $\Omega(t)=K_Ft^\alpha$, the Dini integral equals $K_Fr_0^\alpha/\alpha$.
Theorem~\ref{thm:modulus} therefore supplies both bounds required by Chu's estimate~\cite[Theorem~1.1]{Chu}, which yields the same exponent $\alpha$ for the second derivatives.
\begin{corollary}[H\"older data]\label{thm:main}
Let $0<\alpha<1$ and $\|F\|_{C^\alpha(M,g)}\le K_F$.
Equation~\eqref{eq:main} has a unique normalized classical solution $(\varphi,b)\in C^{2,\alpha}(M)\times\R$.
It satisfies
\begin{equation}\label{eq:holder}
 |b|+\|\varphi\|_{C^{2,\alpha}(M,g)}\le C,\qquad
 C^{-1}\chi\le\omega_\varphi\le C\chi,
\end{equation}
where $C$ depends only on $M,J,\omega_g,\chi,\alpha,K_F$.
\end{corollary}

We take $\|F\|_{C^\alpha}=\|F\|_\infty+\sup_{x\ne y}|F(x)-F(y)|/d_g(x,y)^\alpha$.
A finite cover by coordinate balls $V_a\Subset U_a$ with charts $\kappa_a$ on $U_a$ is fixed as part of the background before choosing $\alpha$ and $K_F$.
With $D_a=\kappa_a(V_a)$ and $u_a=u\circ\kappa_a^{-1}$, we set
\begin{align*}
 \|u\|_{C^2}&=\max_a\sup_{z\in D_a}
    \big(|u_a(z)|+|Du_a(z)|+\|D^2u_a(z)\|\big),\\
 \|u\|_{C^{2,\alpha}}&=\|u\|_{C^2}
      +\sum_a\sum_{i,k=1}^{2n}[\partial_i\partial_k u_a]_{C^\alpha(D_a)}.
\end{align*}
Since $\partial_i\partial_k u_a=(\nabla^2u)_{ik}+\Gamma^\ell_{ik}\partial_\ell u_a$, the $C^2$ norm is equivalent to $\|u\|_{C^1}+\|\nabla^2u\|_\infty$ on this fixed cover.

In the non-Dini example of Theorem~\ref{thm:B} the trace becomes unbounded.
A different example shows that even a fixed trace bound cannot replace the Dini condition in a real Hessian estimate.

\begin{theorem}[A prescribed trace bound and sharpness]\label{thm:trace}
Fix $K_F$, $r_0$, $\Omega$ and $T_0$.
Consider all smooth normalized solutions of \eqref{eq:main} for which $F$ has modulus $\Omega$ and
\begin{equation*}
 \|F\|_\infty\le K_F,\qquad \sup_M\tr_\chi\omega_\varphi\le T_0.
\end{equation*}
\begin{enumerate}
\item If $\Omega$ is Dini, then
\begin{equation*}
 \|\nabla^2\varphi\|_\infty
 \le C(M,J,\omega_g,\chi,K_F,r_0,\Omega,T_0).
\end{equation*}
On compact subsets of a fixed chart the coordinate Hessians share a modulus depending only on these data, the chart and the subset.
Conversely, every smooth solution satisfies $\sup_M\tr_\chi\omega_\varphi\le C(1+\|\nabla^2\varphi\|_\infty)$ with $C$ depending only on the geometry.
\item On the standard flat product
\begin{equation*}
 M=\big(\C/(\mathbb Z+\ii\mathbb Z)\big)^n,\qquad
 \chi=\omega_g=\ii\sum_{k=1}^n dz_k\wedge d\bar z_k,
\end{equation*}
fix $K_F>0$, $T_0>n$ and a continuous concave modulus $\Omega$.
The real Hessians in this class are uniformly bounded if and only if $\Omega$ is Dini.
If the Dini integral diverges, there are solutions $(\varphi_j,0)$ in the class with
\begin{equation*}
 \tfrac12\omega_g\le\omega_{\varphi_j}\le\tfrac32\omega_g,\qquad
 \sup_j\|\varphi_j\|_{C^1}<\infty,\qquad
 \|\nabla^2\varphi_j\|_\infty\longrightarrow\infty.
\end{equation*}
\end{enumerate}
\end{theorem}

For part~(2), we multiply $\operatorname{Re}(z_1^2)$ by cutoff functions at dyadic scales.
At the origin all the terms contribute to the same real second derivative, whereas their complex Hessians are nonzero only on pairwise disjoint open annuli.

\subsection{Idea of the proof}\label{sec:idea}
For complex $k$-Hessian equations, Xu~\cite{Xu} proved global $C^{2,\alpha}$ estimates on compact K\"ahler manifolds, and Jin, Liu and Zhang~\cite[Theorem~1.1]{JLZ} obtained the corresponding estimates on compact Hermitian manifolds.
Jin, Liu and Zhang~\cite[Lemma~5.1]{JLZ} compare a weighted largest eigenvalue at times $t$ and $2t$ along an auxiliary flow.
We retain the regularization at length scale $\sqrt t$ used by Li, Wang and Zheng~\cite[(3.42)]{LWZ} and compare the largest eigenvalues of the real Hessians of two successive elliptic solutions.

Assume that $\Omega$ satisfies \eqref{eq:dini}.
Suppose that the largest eigenvalue of the real Hessian is unbounded along a sequence of smooth normalized solutions $u$ with data in $\Cls$.
By compactness of the potentials and interpolation, we may pass to a subsequence along which
\begin{equation*}
 K=1+\max_M\lambda_{\max}(\nabla^2u)\longrightarrow\infty,\qquad
 r=\frac{1+\|du\|_\infty^2}{K}\longrightarrow0.
\end{equation*}

For each $u$ let $\ell_t$ be the regularization of $\log(\omega_u^n/\omega_g^n)$ at radius $\sqrt t$.
We fix a large constant $D_0$ and take $N\ge2$ sufficiently large, depending on $u$.
Starting with $v_0=u$, we solve
\begin{equation*}
 \log\frac{\omega_{v_j}^n}{\omega_g^n}
 =\ell_{t_j}+\frac{v_j-v_{j-1}}{t_j},\qquad
 t_j=2^{j-N}D_0r,\qquad 1\le j\le N.
\end{equation*}

Each equation has the form of an implicit Euler step.
We divide the positive part of the largest eigenvalue of $\nabla^2v_j$ by $K$ and take a weighted power as in Section~\ref{local}.
Let $M_j$ be its maximum on $M$, with a lower cutoff at $1/4$.
The choice of weight gives $M_0\ge1$, while the maximum principle gives $M_N=1/4$.

The total decrease is therefore at least $3/4$.
To estimate $d_j=(M_j-M_{j+1})_+$, $0\le j<N$, we compare $v_{j+1}(\exp_x z)$ with the first Taylor polynomial of $v_j$ at $x$.

On an almost Hermitian manifold, Levi--Civita parallel transport need not carry $X,JX$ to a pair of the same form at the other endpoint.
We correct the horizontal directions on the tangent bundle so that the differential of the exponential map agrees with unitary transport to first order.
The resulting error in the coefficient of the Hessian is quadratic in the displacement.
For $1\le j<N$, a mixed variation in a top eigendirection gives
\begin{equation*}
 d_j\le\tfrac12d_{j-1}
     +C\left(\mu(t_j)+\big(t_j\mu(t_j)/r\big)^{1/3}\right),
 \qquad \mu(t)\le\Omega(\sqrt t)+Ct^{1/4}.
\end{equation*}
Here $\mu$ is the modulus defined in Section~\ref{scale}.
The factors $(t_j/r)^{1/3}$ form a summable geometric progression, so the Dini integral involves only the first power of $\mu$.
For each fixed solution, $d_0\to0$ as $N\to\infty$.
Summing over $j$, letting $N\to\infty$ for each $u$ and then passing along the sequence, we obtain the contradiction
\begin{equation*}
 \tfrac34\le\limsup_{N\to\infty}\sum_{j=0}^{N-1}d_j
 \le C\left(\mu(D_0r)+\int_0^{D_0r}\mu(t)\,\frac{dt}{t}
            +\mu(D_0r)^{1/3}\right)\longrightarrow0.
\end{equation*}

\subsection{The normalizing constant}\label{sec:context-intro}
To bound $b$, we evaluate \eqref{eq:main} at a minimum $x_-$ and a maximum $x_+$ of $\varphi$.
Let $f_\varphi=\omega_\varphi^n/\omega_g^n=e^{F+b}\chi^n/\omega_g^n$.
Since the gradient vanishes at both points, the signs of the real Hessian give
\begin{align*}
 \omega_\varphi(x_-)\ge\omega_g(x_-)
 &\ \Longrightarrow\ f_\varphi(x_-)\ge1
 \ \Longrightarrow\ b\ge\log\frac{\omega_g^n}{\chi^n}(x_-)-F(x_-),\\
 \omega_\varphi(x_+)\le\omega_g(x_+)
 &\ \Longrightarrow\ f_\varphi(x_+)\le1
 \ \Longrightarrow\ b\le\log\frac{\omega_g^n}{\chi^n}(x_+)-F(x_+).
\end{align*}
Thus $\|F\|_\infty\le K_F$ controls $b$ and bounds the density above and away from zero.
When $\chi=\omega_g$ is K\"ahler, set $V_g=\int_M\omega_g^n$ and $d\mu_g=\omega_g^n/V_g$.
If $\int_M e^F\,d\mu_g=1$, Stokes' theorem gives $b=0$.

For degenerate equations, Chu~\cite[Theorem~1.1]{ChuDeg} allowed $f_\varphi$ to approach zero under upper bounds on $f_\varphi$ and $|\nabla(f_\varphi^{1/n})|$ and a lower bound on $\nabla^2(f_\varphi^{1/n})$.
Here $f_\varphi$ stays bounded away from zero, and the estimates are independent of its derivatives.

\medskip\noindent
The paper is organized as follows.
Section~\ref{sec:prelim} contains the compactness and approximation lemmas.
We introduce the auxiliary equations in Section~\ref{scale} and prove their solvability in Section~\ref{local}.
The comparison in Section~\ref{comparison} completes the smooth estimate.
Section~\ref{sec:example} treats the prescribed trace problem and the flat example.
We complete the proof of Theorem~\ref{thm:modulus} in Section~\ref{sec:existence} and prove Theorem~\ref{thm:B} in Section~\ref{converse}.

\section{Geometric and analytic preliminaries}\label{sec:prelim}

Throughout Sections~\ref{sec:prelim}--\ref{sec:example} we consider smooth solutions of \eqref{eq:main} with $\|F\|_\infty\le K_F$.
Intrinsic norms and distances refer to $g$, and we use the cover fixed in Section~\ref{sec:modulus-intro}.
The volume form of $g$ is $dV=\omega_g^n/n!$.

Unless specified otherwise, $C$ depends only on $M,J,\omega_g,\chi$, the fixed cover and $K_F$, and may increase from line to line.

\subsection{The real and complex Hessians}\label{sec:projection}

For a real function $\varphi$ let
\begin{equation*}
 H_\varphi=\nabla^2\varphi,\qquad
 A_\varphi(X,Y)=\omega_\varphi(X,JY).
\end{equation*}
For fixed $\varphi$ we abbreviate their values at $x$ to $H_x$ and $A_x$.
The metric $g$ identifies each symmetric form with a self-adjoint endomorphism.
Since $\omega_\varphi$ is real and of type $(1,1)$,
\begin{align*}
 A_x(Y,X)&=-\omega_\varphi(JX,Y)
           =-\omega_\varphi(-X,JY)=A_x(X,Y),\\
 A_x(JX,JY)&=-\omega_\varphi(JX,Y)=A_x(X,Y).
\end{align*}
Thus $A_x$ is self-adjoint and commutes with $J$.
We may therefore choose an orthonormal eigenbasis in pairs $X_i,JX_i$, with a common eigenvalue $\gamma_i$ on each pair.
If $\omega_\varphi>0$, all the $\gamma_i$ are positive.
Let $\eta_i=X_i^\flat\wedge(JX_i)^\flat$.
Since $\eta_i^2=0$ and $\eta_i\wedge\eta_j=\eta_j\wedge\eta_i$,
\begin{align*}
 \omega_g^n
 &=\Big(\sum_i\eta_i\Big)^n=n!\,\eta_1\wedge\cdots\wedge\eta_n,\\
 \omega_\varphi^n
 &=\Big(\sum_i\gamma_i\eta_i\Big)^n
   =n!\Big(\prod_i\gamma_i\Big)\eta_1\wedge\cdots\wedge\eta_n,\\
 n\,\omega_\varphi\wedge\omega_g^{n-1}
 &=n\sum_i\gamma_i\eta_i\wedge\Big(\sum_{j\ne i}\eta_j\Big)^{n-1}
   =\Big(\sum_i\gamma_i\Big)\omega_g^n.
\end{align*}
Counting each eigenvalue once over $\C$ and twice over $\R$ gives
\begin{equation}\label{eq:wedge-trace}
 \begin{aligned}
 f_\varphi(x)=\frac{\omega_\varphi^n}{\omega_g^n}(x)
 &=\prod_i\gamma_i=\det\nolimits_\C A_x,\qquad
 \det\nolimits_\R A_x=(\det\nolimits_\C A_x)^2,\\
 \tr_g\omega_\varphi
 &=\frac{n\,\omega_\varphi\wedge\omega_g^{n-1}}{\omega_g^n}
   =\sum_i\gamma_i=\tfrac12\tr_\R A_x.
 \end{aligned}
\end{equation}
Here $\tr_g$ is the complex trace relative to $\omega_g$.
Unless otherwise indicated, traces and determinants of complex linear maps are taken over $\C$.

\medskip\noindent\textbf{The logarithmic determinant.}
For Hermitian matrices $A>0$ and $\dot A$, consider $\ell(s)=\log\det(A+s\dot A)$ on the interval where $A+s\dot A>0$.
If $\mu_i$ are the eigenvalues of $D=A^{-1/2}\dot A A^{-1/2}$, then
\begin{align*}
 A+s\dot A&=A^{1/2}(\Id+sD)A^{1/2},\\
 \ell(s)-\ell(0)&=\log\det(\Id+sD)=\sum_i\log(1+s\mu_i),\\
 \ell'(s)&=\sum_i\frac{\mu_i}{1+s\mu_i},\qquad
 \ell'(0)=\tr D=\tr(A^{-1}\dot A),\\
 \ell''(s)&=-\sum_i\frac{\mu_i^2}{(1+s\mu_i)^2}\le0,\qquad
 \ell''(0)=-\sum_i\mu_i^2.
\end{align*}
This proves the concavity of $\log\det$.
If $A+\dot A>0$, integrating the bound on the first derivative up to $s=1$ gives the supporting plane inequality
\begin{align*}
 \log\det(A+\dot A)-\log\det A
 &=\int_0^1\ell'(s)\,ds\le\ell'(0)=\tr(A^{-1}\dot A).
\end{align*}
If $\dot A\ge0$, then $D\ge0$, so
\begin{equation*}
 \mu_i\ge0\quad\Longrightarrow\quad
 \frac{\det(A+\dot A)}{\det A}=\det(\Id+D)=\prod_i(1+\mu_i)\ge1.
\end{equation*}
The same argument applies to real symmetric matrices.

\medskip\noindent\textbf{The first-order term.}
To compare the two Hessians we differentiate $d^c\varphi$ covariantly.
For $H=\nabla^2\varphi$, the definition of $d^c$ gives
\begin{align*}
 H(X,Y)&=X(Y\varphi)-d\varphi(\nabla_XY),\\
 (\nabla_Xd^c\varphi)(Y)
 &=-X\big(d\varphi(JY)\big)+d\varphi(J\nabla_XY)\\
 &=-H(X,JY)-d\varphi\big(\nabla_X(JY)-J\nabla_XY\big)\\
 &=-H(X,JY)-d\varphi\big((\nabla_XJ)Y\big).
\end{align*}
Projection onto the $(1,1)$ component of a real two-form $\eta$ preserves its value on $(X,JX)$.
Applying this observation to $dd^c\varphi$ and using the fact that the Levi--Civita connection is torsion free, we obtain
\begin{align*}
 2\eta^{1,1}(X,JX)&=\eta(X,JX)+\eta(JX,-X)=2\eta(X,JX),\\
 2\cH_J\varphi(X,JX)
 &=(dd^c\varphi)^{1,1}(X,JX)=dd^c\varphi(X,JX)\\
 &=(\nabla_Xd^c\varphi)(JX)-(\nabla_{JX}d^c\varphi)(X)\\
 &=-H(X,J^2X)-d\varphi((\nabla_XJ)JX)\\
 &\quad+H(JX,JX)+d\varphi((\nabla_{JX}J)X)\\
 &=H(X,X)+H(JX,JX)+d\varphi\big((\nabla_{JX}J)X-(\nabla_XJ)JX\big).
\end{align*}
Adding $2\omega_g(X,JX)=2|X|^2$ gives
\begin{equation}\label{eq:realprojection}
 \begin{aligned}
 \cB_x(X)&=(\nabla_{JX}J)X-(\nabla_XJ)JX,\\
 2A_x(X,X)&=2|X|^2+H_x(X,X)+H_x(JX,JX)+d\varphi_x(\cB_x(X)).
 \end{aligned}
\end{equation}

\medskip\noindent\textbf{The two Laplacians.}
To compute the drift in the trace formula, we take the symmetric polarization $\cB^{\rm pol}$ of $\cB$.
In any orthonormal frame $X_i,JX_i$ we have
\begin{align*}
 \cB^{\rm pol}(X,Y)&=\tfrac12\big(\cB(X+Y)-\cB(X)-\cB(Y)\big),\\
 \cB(JX)&=(\nabla_{-X}J)JX-(\nabla_{JX}J)(-X)=\cB(X),\\
 Z_0:=\tfrac14\tr_\R\cB^{\rm pol}
 &=\tfrac14\sum_i\big(\cB(X_i)+\cB(JX_i)\big)
   =\tfrac12\sum_i\cB(X_i).
\end{align*}
In particular, the vector field $Z_0$ is independent of the frame.
We use the conventions $\Delta_g\varphi=\tr_g\cH_J\varphi$ and $\Delta_g^{\rm R}\varphi=\operatorname{div}_g\nabla\varphi$ for the complex and real Laplacians, respectively.
Taking the trace of \eqref{eq:realprojection} now gives
\begin{align*}
 2(n+\Delta_g\varphi)
 &=2\tr_g\omega_\varphi=2\sum_i A_x(X_i,X_i)\\
 &=2n+\sum_i\big(H_x(X_i,X_i)+H_x(JX_i,JX_i)\big)
                +d\varphi_x\Big(\sum_i\cB_x(X_i)\Big)\\
 &=2n+\Delta_g^{\rm R}\varphi+2d\varphi(Z_0).
\end{align*}
We conclude that
\begin{equation}\label{eq:trace-drift}
 \tr_g\omega_\varphi=n+\Delta_g\varphi,\qquad
 \Delta_g\varphi=\tfrac12\Delta_g^{\rm R}\varphi+d\varphi(Z_0).
\end{equation}
In K\"ahler coordinates $\Delta_g\varphi=g^{i\bar j}\varphi_{i\bar j}$, as in \cite[Section~2]{LWZ}.

\medskip\noindent\textbf{Uniform bounds.}
Let $G_0=\log(\omega_g^n/\chi^n)$.
The drift vanishes at a minimum $x_-$ and a maximum $x_+$ of $\varphi$, so \eqref{eq:realprojection}, \eqref{eq:wedge-trace} and \eqref{eq:main} imply
\begin{align*}
 H_{x_-}\ge0&\ \Longrightarrow\ A_{x_-}\ge\Id
 \ \Longrightarrow\ 0\le\log f_\varphi(x_-)=(F+b-G_0)(x_-),\\
 H_{x_+}\le0&\ \Longrightarrow\ A_{x_+}\le\Id
 \ \Longrightarrow\ 0\ge\log f_\varphi(x_+)=(F+b-G_0)(x_+).
\end{align*}
It follows that
\begin{align*}
 -K_F-\|G_0\|_\infty
 &\le (G_0-F)(x_-)\le b\le (G_0-F)(x_+)\le K_F+\|G_0\|_\infty,\\
 \|\log f_\varphi\|_\infty
 &\le K_F+|b|+\|G_0\|_\infty\le 2(K_F+\|G_0\|_\infty).
\end{align*}
Exponentiating and applying the estimate of Chu, Tosatti and Weinkove~\cite[Proposition~3.1]{CTW} with datum $\log f_\varphi$ gives
\begin{equation}\label{eq:zero}
 |b|\le C,\qquad 0<c_0\le f_\varphi\le C,\qquad -C_0\le\varphi\le0.
\end{equation}
The $C^0$ bound in \cite[Proposition~3.1]{CTW} depends only on $(M,J,\omega_g)$ and $\|\log f_\varphi\|_\infty$.

If $F$ has modulus $\Omega$ and $r=d_g(x,y)\le r_0$, integration of the smooth background term along a minimizing geodesic gives
\begin{equation}\label{eq:fmod}
 \begin{aligned}
 |\log f_\varphi(x)-\log f_\varphi(y)|
 &=|F(x)-F(y)-G_0(x)+G_0(y)|\\
 &\le |F(x)-F(y)|+|G_0(x)-G_0(y)|\\
 &\le\Omega(r)+\|dG_0\|_\infty r.
 \end{aligned}
\end{equation}
The last coefficient depends only on the background geometry.

\subsection{An \texorpdfstring{$L^1$--$L^\infty$}{L\textonesuperior\textendash L\textinfty} estimate and compactness}\label{sec:contact}

The next estimate turns integral convergence of the potentials into uniform convergence even when the data have no common modulus of continuity.

\begin{lemma}\label{lem:compact}
Let $\varphi$ and $v$ be smooth normalized solutions of \eqref{eq:main} with respective data $F,G$ satisfying $\max\{\|F\|_\infty,\|G\|_\infty\}\le K_F$.
Then
\begin{equation}\label{eq:abp}
 \|\varphi-v\|_\infty^{2n+1}\le C\|\varphi-v\|_{L^1(dV)}.
\end{equation}
All smooth normalized solutions with this bound on the data have a common modulus of continuity.
Both $C$ and the modulus depend only on $M,J,\omega_g,\chi$ and $K_F$.
\end{lemma}

\begin{proof}
\textbf{Step 1. Contact points.}
Let $d=\|\varphi-v\|_\infty$.
We may assume $d>0$ in \eqref{eq:abp} and, interchanging the solutions if necessary, arrange that $\min_M(\varphi-v)=-d$.
By \eqref{eq:zero}, $-C_0\le\varphi,v\le0$ and hence $d\le C_0$.

We work in normal coordinates rescaled by a fixed radius less than the injectivity radius.
In these coordinates $D$ is the Euclidean derivative, $|\cdot|$ the Euclidean norm and $g$ the pullback metric.
All matrix inequalities in these coordinates are inequalities of bilinear forms.
We choose the constants in three steps.
\begin{enumerate}
\item We first fix uniform constants $k>0$, $L\ge1$ such that $k\Id\le g\le k^{-1}\Id$ and $\|J\|,\|DJ\|\le L$.
\item With these bounds fixed, we choose $a>0$ so that $a(1+7L^2/2)\le k/2$.
\item We then set $\eps=d/[2(C_0+a+1)]\in(0,1)$.
\end{enumerate}
We center the chart at a minimum of $w_0=\varphi-(1-\eps)v$.
The quadratic term in $w(u)=w_0(u)+a\eps|u|^2$ keeps the points of contact with planes of small slope away from the boundary.
More precisely, let
\begin{equation*}
 \Sigma=\{u\in B_1:\ |Dw(u)|\le a\eps/2,\quad
 w(z)\ge w(u)+Dw(u)\cdot(z-u)\ \text{for every }z\in B_1\}.
\end{equation*}
If $|q|<a\eps/2$, then on $\partial B_1$ we have
\begin{align*}
 w(u)-q\cdot u&\ge w_0(0)+a\eps-|q|>w(0).
\end{align*}
The minimum of the tilted function is therefore attained at an interior point $u$, where $Dw(u)=q$ and
\begin{equation*}
 w(z)-q\cdot z\ge w(u)-q\cdot u
 \quad\Longrightarrow\quad w(z)\ge w(u)+Dw(u)\cdot(z-u).
\end{equation*}
Thus $B_{a\eps/2}\subset Dw(\Sigma)$.
At every $u\in\Sigma$, the supporting plane condition, evaluated also at $z=0$, gives
\begin{align*}
 D^2w(u)&\ge0,\qquad
 w(u)\le w(0)+Dw(u)\cdot u\le w_0(0)+a\eps/2,\\
 |Dw_0(u)|&=|Dw(u)-2a\eps u|\le a\eps/2+2a\eps=5a\eps/2.
\end{align*}
Since $w_0(u)\ge w_0(0)$,
\begin{equation*}
 a\eps|u|^2\le w(u)-w(0)\le Dw(u)\cdot u\le\tfrac12a\eps|u|
 \quad\Longrightarrow\quad |u|\le\tfrac12.
\end{equation*}
Thus $\Sigma$ is closed in $\overline B_{1/2}$ and $Dw$ is Lipschitz there.

\medskip\noindent\textbf{Step 2. The projected Hessian.}
At a contact point we compare the Hermitian part of the Euclidean Hessian with the form associated to the first potential.
On $\Sigma$ let $S=D^2w$ and $Q=(S+J^{\mathsf T}SJ)/2$.
The calculation leading to \eqref{eq:realprojection} applies to the torsion-free connection $D$, with drift $\cB_D(X)=(D_{JX}J)X-(D_XJ)JX$.
In particular, we have
\begin{align*}
 |\cB_D(X)|&\le 2\|DJ\|\,|JX|\,|X|\le 2L^2|X|^2,\\
 A_\varphi(X,X)-(1-\eps)A_v(X,X)
 &=\eps g(X,X)+\tfrac12\big[D^2w_0(X,X)+D^2w_0(JX,JX)
       +Dw_0(\cB_D(X))\big].
\end{align*}
The choice of $a$ allows us to absorb both the quadratic correction and the drift.
Indeed, substituting $D^2w_0=S-2a\eps\Id$ and using $(1-\eps)A_v\ge0$, we find
\begin{align*}
 \tfrac12|Dw_0(\cB_D(X))|
 &\le\tfrac12\cdot\tfrac52a\eps\cdot2L^2|X|^2
   =\tfrac52a\eps L^2|X|^2,\\
 A_\varphi(X,X)-Q(X,X)
 &\ge\eps g(X,X)-a\eps(|X|^2+|JX|^2)+\tfrac12 Dw_0(\cB_D(X))\\
 &\ge\eps\big[k-a(1+L^2)-\tfrac52 aL^2\big]|X|^2\\
 &\ge\tfrac12 k\eps|X|^2.
\end{align*}
Since $S\ge0$, this gives $0\le Q\le A_\varphi$.

\medskip\noindent\textbf{Step 3. The volume of the contact set.}
On the contact set the Jacobian of the gradient map is the real determinant of the Hessian.
We bound it by the determinant of the Hermitian projection from Step~2.
For $\delta>0$ let $S_\delta=S+\delta\Id$ and $Q_\delta=(S_\delta+J^{\mathsf T}S_\delta J)/2$.
Since $J^2=-\Id$ implies $(\det\nolimits_\R J)^2=1$, concavity gives
\begin{align*}
 \det\nolimits_\R(J^{\mathsf T}S_\delta J)&=(\det\nolimits_\R J)^2\det\nolimits_\R S_\delta=\det\nolimits_\R S_\delta,\\
 \log\det\nolimits_\R Q_\delta&\ge\tfrac12\log\det\nolimits_\R S_\delta+
     \tfrac12\log\det\nolimits_\R(J^{\mathsf T}S_\delta J)
 =\log\det\nolimits_\R S_\delta.
\end{align*}
After exponentiating we may let $\delta\downarrow0$.
Continuity and monotonicity of the determinant on the closed positive cone, together with \eqref{eq:wedge-trace} and \eqref{eq:zero}, give
\begin{align*}
 \det\nolimits_\R D^2w
 &=\lim_{\delta\downarrow0}\det\nolimits_\R S_\delta
 \le\lim_{\delta\downarrow0}\det\nolimits_\R Q_\delta=\det\nolimits_\R Q\\
 &\le\det\nolimits_\R A_\varphi
 =(\det\nolimits_\R g)\det\nolimits_\R(g^{-1}A_\varphi)\\
 &=(\det\nolimits_\R g)\big(\det\nolimits_\C(g^{-1}A_\varphi)\big)^2
 =(\det\nolimits_\R g)f_\varphi^2\le C.
\end{align*}
Applying the area formula~\cite[Section~3.3]{EG} to the gradient map and using Step~1, we obtain
\begin{align*}
 |B_1|(a\eps/2)^{2n}
 &\le |Dw(\Sigma)|\le\int_\Sigma\det\nolimits_\R D^2w\,du\le C|\Sigma|,\\
 \int_\Sigma dV&=\int_\Sigma\sqrt{\det\nolimits_\R g}\,du
 \ge k^n|\Sigma|\ge c\eps^{2n}.
\end{align*}
At a minimum $z_*$ of $\varphi-v$ we have $\min_M w_0\le w_0(z_*)=-d+\eps v(z_*)\le-d$.
The supporting plane bound of Step~1 then gives on $\Sigma$
\begin{align*}
 \varphi-v&=w-a\eps|u|^2-\eps v
 \le-d+(C_0+a/2)\eps=-d+\frac{C_0+a/2}{C_0+a+1}\,\frac d2\le-d/2,\\
 \|\varphi-v\|_{L^1(dV)}
 &\ge \tfrac d2\int_\Sigma dV
 \ge c d\eps^{2n}
 =\frac{c\,d^{2n+1}}{[2(C_0+a+1)]^{2n}}.
\end{align*}
This proves \eqref{eq:abp}.

\medskip\noindent\textbf{Step 4. Energy estimates and equicontinuity.}
We first estimate the Dirichlet energy with respect to $g$.
Let $C_Z=2\|Z_0\|_\infty$.
By \eqref{eq:trace-drift} and $0\le\varphi+C_0\le C_0$, we have
\begin{align*}
 -\Delta_g\varphi&=n-\tr_g\omega_\varphi\le n,\\
 -\Delta_g^{\mathrm R}\varphi
 &=-2\Delta_g\varphi+2d\varphi(Z_0)\le 2n+C_Z|d\varphi|,\\
 (\varphi+C_0)(-\Delta_g^{\mathrm R}\varphi)
 &\le 2nC_0+C_0C_Z|d\varphi|
 \\&\le 2nC_0+\tfrac12(C_0C_Z)^2+\tfrac12|d\varphi|^2.
\end{align*}
The last step uses $2uv\le u^2+v^2$.
Integrating by parts on the closed manifold gives
\begin{align*}
 \int_M|d\varphi|^2\,dV
 &=\int_M\langle d(\varphi+C_0),d\varphi\rangle_g\,dV
 =\int_M(\varphi+C_0)(-\Delta_g^{\mathrm R}\varphi)\,dV,\displaybreak[2]\\
 \int_M|d\varphi|^2\,dV
 &\le\operatorname{Vol}_g(M)\big(2nC_0+\tfrac12(C_0C_Z)^2\big)
    +\tfrac12\int_M|d\varphi|^2\,dV,\\
 \tfrac12\int_M|d\varphi|^2\,dV
 &\le \operatorname{Vol}_g(M)\big(2nC_0+\tfrac12(C_0C_Z)^2\big).
\end{align*}
Together with \eqref{eq:zero}, this gives a uniform $W^{1,2}$ bound.
By Rellich's theorem~\cite[Section~5.7]{Evans} on a finite cover, every sequence has an $L^2$-Cauchy subsequence.
On this subsequence the contact estimate gives
\begin{equation*}
 \|\varphi_j-\varphi_k\|_\infty^{2n+1}
 \le C\|\varphi_j-\varphi_k\|_1
 \le C\operatorname{Vol}_g(M)^{1/2}\|\varphi_j-\varphi_k\|_2
 \longrightarrow0.
\end{equation*}
Let $m_0(r)$ be the supremum of $|\varphi(x)-\varphi(y)|$ over all solutions in the family and all pairs with $d_g(x,y)\le r$, with the convention $\sup\varnothing=0$.
Then $m_0$ is nondecreasing and $m_0(0)=0$.

If $m_0(0+)>0$, we can choose $\varphi_j,x_j,y_j$ with $d_g(x_j,y_j)\to0$ and $|\varphi_j(x_j)-\varphi_j(y_j)|\ge\delta_0>0$.
A subsequence satisfies $\varphi_j\to u$ uniformly.
The uniform continuity of $u\in C(M)$ gives the contradiction
\begin{align*}
 0<\delta_0\le|\varphi_j(x_j)-\varphi_j(y_j)|
 &\le|\varphi_j(x_j)-u(x_j)|+|u(x_j)-u(y_j)|+|u(y_j)-\varphi_j(y_j)|\\
 &\le 2\|\varphi_j-u\|_\infty+|u(x_j)-u(y_j)|\longrightarrow0.\qedhere
\end{align*}
\end{proof}

\subsection{Smooth approximation}\label{sec:smoothing}

\begin{lemma}\label{lem:smoothing}
Suppose $\|F\|_\infty\le K_F$ and $F$ has modulus $\Omega$ on $[0,r_0]$.
There exist $F_j\in C^\infty(M)$ converging uniformly to $F$, with $\|F_j\|_\infty\le K_F$ and common modulus
\begin{equation}\label{eq:approxmod}
 \widetilde\Omega(r)=C\big(\Omega(Cr)+r\big),\qquad
 0\le r\le r_1,\qquad Cr_1\le r_0.
\end{equation}
Here $C\ge1$ depends only on $g$, the fixed charts and partition of unity, and $K_F$.
One may take $r_1=r_0/C$.
The approximation preserves the Dini condition on $\Omega$ or on $\sqrt\Omega$, and preserves uniform $C^\alpha$ bounds with the same exponent.
\end{lemma}

\begin{proof}
\noindent\textbf{Step 1. Local averages.}
We localize the convolution by a smooth nonnegative partition of unity $(\eta_a)$ with $\operatorname{supp}\eta_a\Subset V_a\Subset U_a$, where $\kappa_a$ is a coordinate map on $U_a$.
For small $w\in\R^{2n}$ the translation by $-w$ in the $a$th chart takes $x$ to
\begin{equation*}
 T_a(x,w)=\kappa_a^{-1}(\kappa_a(x)-w).
\end{equation*}
We choose the radii and bounds uniformly over the cover.
\begin{enumerate}
\item We choose $0<d\le1$ so that the closed $d$-neighborhood of $\operatorname{supp}\eta_a$ lies in $V_a$ for every $a$.
\item We fix $\delta_*>0$ so that $T_a(\cdot,w)$ is defined on $\overline V_a$ for $|w|\le\delta_*$.
\item Compactness gives a common bound $A\ge1$ for $\|D_xT_a\|$ and $\|D_wT_a\|$ there.
\item With these choices we set $C=\max\{A,d^{-1},K_F\sum_a\|d\eta_a\|_\infty\}$ and $r_1=r_0/C\le d$.
\item Finally, we choose $\delta_j\downarrow0$ with $\delta_j\le\min\{\delta_*,r_0/A\}$ and $\Omega(A\delta_j)\le1/(j+1)$.
\end{enumerate}
Let $\phi_j$ be a smooth nonnegative mollifier of mass one supported in $B_{\delta_j}(0)\subset\R^{2n}$.
We define
\begin{align*}
 G_{a,j}(x)&=\int_{B_{\delta_j}(0)}\phi_j(w)F(T_a(x,w))\,dw
 \quad (x\in V_a),\\
 F_j(x)&=\sum_a\eta_a(x)G_{a,j}(x).
\end{align*}
Each local average is smooth on $V_a$ by convolution, and its product with the cutoff extends smoothly by zero.
Integrating along $s\mapsto T_a(x,sw)$ and then averaging over $B_{\delta_j}(0)$ yields
\begin{align*}
 d_g(T_a(x,w),x)&\le\int_0^1|D_wT_a(x,sw)[w]|\,ds
 \le A|w|\le r_0,\\
 |G_{a,j}(x)|&\le K_F\int\phi_j(w)\,dw=K_F,\\
 |G_{a,j}(x)-F(x)|
 &\le\int\phi_j(w)\Omega(A|w|)\,dw\le\Omega(A\delta_j),\\
 |F_j(x)|&\le K_F\sum_a\eta_a(x)=K_F,\\
 |F_j(x)-F(x)|&\le\sum_a\eta_a(x)\Omega(A\delta_j)
 =\Omega(A\delta_j)\le\frac1{j+1}\longrightarrow0.
\end{align*}

\medskip\noindent\textbf{Step 2. A common modulus.}
Let $0<r=d_g(x,y)\le r_1$.
Only the indices for which $\eta_a(x)+\eta_a(y)>0$ contribute to the difference of the two averages.
By the choice of $d$, a unit-speed minimizing geodesic $\gamma$ from $x$ to $y$ lies in every corresponding $V_a$.
Integration along the geodesic gives
\begin{align*}
 d_g(T_a(x,w),T_a(y,w))
 &\le\int_0^r|D_xT_a(\gamma(s),w)\dot\gamma(s)|\,ds
 \le Ar\le Cr\le r_0,\\
 |G_{a,j}(x)-G_{a,j}(y)|
 &\le\int\phi_j(w)\Omega(Ar)\,dw\le\Omega(Cr),\\
 |\eta_a(x)-\eta_a(y)|
 &\le\int_0^r|d\eta_a(\dot\gamma(s))|\,ds
 \le r\|d\eta_a\|_\infty.
\end{align*}
Separating the variation of the averages from that of the partition of unity gives
\begin{align*}
 F_j(x)-F_j(y)
 &=\sum_a\eta_a(x)\big(G_{a,j}(x)-G_{a,j}(y)\big)+\sum_a\big(\eta_a(x)-\eta_a(y)\big)G_{a,j}(y),\\
 |F_j(x)-F_j(y)|
 &\le\Omega(Cr)\sum_a\eta_a(x)+K_Fr\sum_a\|d\eta_a\|_\infty
 \le C\big(\Omega(Cr)+r\big).
\end{align*}

\medskip\noindent\textbf{Step 3. Dini and H\"older bounds.}
Changing variables by $t=Cr$ and using $\sqrt{a+b}\le\sqrt a+\sqrt b$ for $a,b\ge0$, we obtain
\begin{align*}
 \int_0^{r_1}\widetilde\Omega(r)\,\frac{dr}{r}
 &=C\int_0^{r_1}\Omega(Cr)\,\frac{dr}{r}+Cr_1
 =C\int_0^{r_0}\Omega(t)\,\frac{dt}{t}+Cr_1,\\
 \int_0^{r_1}\sqrt{\widetilde\Omega(r)}\,\frac{dr}{r}
 &\le\sqrt C\int_0^{r_1}\left(\sqrt{\Omega(Cr)}+\sqrt r\right)\frac{dr}{r}=\sqrt C\left(\int_0^{r_0}\sqrt{\Omega(t)}\,\frac{dt}{t}
                  +2\sqrt{r_1}\right).
\end{align*}
If $[F]_{C^\alpha}\le H$, the argument of Step~2 applies up to distance $1/C\le d$.
For distances greater than $1/C$ we use $\|F_j\|_\infty\le K_F$.
Together these bounds give
\begin{align*}
 |G_{a,j}(x)-G_{a,j}(y)|
 &\le\int\phi_j(w)H(Ar)^\alpha\,dw\le H(Cr)^\alpha &&(r\le1/C),\\
 |F_j(x)-F_j(y)|
 &\le H(Cr)^\alpha+K_Fr\sum_a\|d\eta_a\|_\infty\le(HC^\alpha+C)r^\alpha &&(r\le1/C),\\
 |F_j(x)-F_j(y)|/r^\alpha
 &\le 2K_F/r^\alpha\le 2K_F C^\alpha &&(r>1/C),\\
 [F_j]_{C^\alpha}&\le\max\{HC^\alpha+C,2K_F C^\alpha\}.\qedhere
\end{align*}
\end{proof}

\section{Auxiliary elliptic equations}\label{scale}
\begin{proposition}[Smooth a priori estimate]\label{smooth}
Under \eqref{eq:dini}, every smooth solution $u=\varphi$ of \eqref{eq:main} with $F\in\Cls$ satisfies \eqref{eq:bound} and \eqref{eq:metric} with the dependencies in Theorem~\ref{thm:modulus}.
\end{proposition}

The proof occupies Sections~\ref{scale}--\ref{comparison}.
The constants may now depend also on $r_0$ and $\Omega$.

\subsection{The scale of the largest eigenvalue}
An upper bound for the largest eigenvalue of $H_u=\nabla^2u$ controls both $|du|$ and the negative eigenvalues of $H_u$.
We use $|H_v|$ for the pointwise Hilbert--Schmidt norm and $\|H_v\|_\infty$ for the supremum of the operator norm.

For $X\in T_xM$ let $B_X=\cB_x(X)$ as in \eqref{eq:realprojection}.
If $A_v>0$ and $H_v\le Dg$ for some $D\ge0$, then for every unit vector $X$ we have
\begin{align*}
 H_v(X,X)&=2A_v(X,X)-2-H_v(JX,JX)-dv(B_X)\\
 &\ge -2-D-C|dv|,\\
 |H_v|&\le\sqrt{2n}\max\{D,2+D+C|dv|\}\le C(1+D+|dv|).
\end{align*}
For a smooth function $\psi$ we apply Taylor's formula along the unit-speed geodesic $\gamma(q)=\exp_x(qX)$.
For $s>0$ this gives
\begin{align}
 s\,d\psi_x(X)
 &=\psi(\gamma(s))-\psi(x)-\int_0^s(s-q)H_\psi(\dot\gamma,\dot\gamma)\,dq,\notag\\
 \|d\psi\|_\infty
 &\le \frac{\sup_{d_g(x,y)\le s}|\psi(x)-\psi(y)|}{s}
      +\frac{s}{2}\|H_\psi\|_\infty.\label{interp}
\end{align}
By \eqref{eq:zero}, $C_u=1+C_0$ bounds $\|u\|_\infty$ uniformly over the family.
If $H_u\le Dg$, we apply both estimates to $u$ and fix $s$ so that $Cs\le1$.
This gives
\begin{align*}
 (1-Cs/2)\|du\|_\infty
 &\le 2C_u/s+Cs(1+D)/2,\\
 \|du\|_\infty+\|H_u\|_\infty&\le C(1+D).
\end{align*}

Suppose now that the largest eigenvalue is unbounded above along a sequence of smooth solutions with data in $\Cls$.
Passing to a subsequence, we have
\begin{equation*}
 K=1+\max_M\lambda_{\max}(H_u)\longrightarrow\infty,\qquad
 P=1+\|du\|_\infty^2,\qquad r=P/K.
\end{equation*}
The maximum is nonnegative since $H_u\ge0$ at a minimum of $u$.
Let $m_0$ be the common modulus of continuity of the potentials from Lemma~\ref{lem:compact}.
For fixed $0<d<1$, we take $s=d/\sqrt K$ in \eqref{interp} and use $H_u\le(K-1)g$ to obtain
\begin{align*}
 \sqrt{P/K}
 &\le K^{-1/2}+\|du\|_\infty/\sqrt K\\
 &\le K^{-1/2}+\frac{m_0(d/\sqrt K)}d+\frac{d}{2K}\|H_u\|_\infty\\
 &\le K^{-1/2}+\frac{m_0(d/\sqrt K)}d+Cd\,\frac{K+\|du\|_\infty}{K},\\
 (1-Cd/\sqrt K)\sqrt{P/K}
 &\le K^{-1/2}+m_0(d/\sqrt K)/d+Cd,\\
 \limsup_{K\to\infty}\sqrt{P/K}&\le Cd.
\end{align*}
Letting $d\downarrow0$ gives $r\to0$.
For each member of this sequence the numbers $K,P,r$ remain fixed throughout the construction.

\subsection{Summation over dyadic scales}
For a fixed $D_0\ge1$ and an integer $N\ge1$, the successive scales are
\begin{equation*}
 t_j=2^{j-N}T,\qquad T=D_0r,\qquad 1\le j\le N.
\end{equation*}
We smooth the log density at radius $\sqrt{t_j}$.
By \eqref{eq:wedge-trace} and \eqref{eq:fmod}, the log density $\ell$ satisfies
\begin{align*}
 \ell&=\log f_u=\log\det\nolimits_{\C} A_u=F+b-G_0,\\
 |\ell(x)-\ell(y)|&\le\Omega(d_g(x,y))+\|dG_0\|_\infty d_g(x,y)
                          \qquad(d_g(x,y)\le r_0).
\end{align*}
Let $\omega_*(s)$ be the supremum of $|\ell(x)-\ell(y)|$ over the sequence and over pairs with $d_g(x,y)\le s$.
Subdivision of minimizing geodesics shows that $\omega_*$ is subadditive.
Moreover, $\omega_*(s)\le\Omega(s)+Cs$ for $s\le r_0$.

The error in smoothing $\ell$ is controlled by $\mu(t)=\omega_*(\sqrt t)+t^{1/4}$.
The gradient estimate in \eqref{boot} and the comparison in \eqref{iteration} involve, respectively,
\begin{equation*}
 E(t)=\sqrt{t\mu(t)/r},\qquad
 \beta(t)=\mu(t)+(t\mu(t)/r)^{1/3}.
\end{equation*}
For small $r$ we have $\mu(2t)\le2\mu(t)$ and $E(t)\le\beta(t)$ on $(0,T]$.
By subadditivity and $2^{1/4}\le2$,
\begin{align*}
 \omega_*(\sqrt{2t})&\le2\omega_*(\sqrt t),&
 \frac{t\mu(t)}r&\le D_0\mu(T)\le1,\\
 E(t)&\le(t\mu(t)/r)^{1/3}\le\beta(t),&
 \mu(t_j)\log2&\le\int_{t_j}^{t_{j+1}}\mu(s)\,\frac{ds}{s}\quad(j<N).
\end{align*}
Since $t_j/r=D_0 2^{j-N}$,
\begin{align*}
 \sum_{j=1}^N(t_j\mu(t_j)/r)^{1/3}
 &\le(D_0\mu(T))^{1/3}\sum_{k=0}^{N-1}2^{-k/3}
 \le\frac{(D_0\mu(T))^{1/3}}{1-2^{-1/3}}.
\end{align*}
Adding the two sums and substituting $s=\rho^2$ in the integral gives
\begin{align}
 \sum_{j=1}^N\beta(t_j)
 &\le\mu(T)+\frac1{\log2}\int_0^T\mu(s)\,\frac{\dd s}{s}
        +\frac{(D_0\mu(T))^{1/3}}{1-2^{-1/3}}=o(1),\label{sum}\\
 \int_0^T\mu(s)\,\frac{\dd s}{s}
 &=2\int_0^{\sqrt T}\omega_*(\rho)\,\frac{d\rho}{\rho}+4T^{1/4}.\notag
\end{align}
The convergence as $r\to0$ is uniform in $N$.
Only the term involving $\omega_*$ requires the Dini condition.

\subsection{Regularization and comparison with the original solution}
We use the charts and partition of unity $\{\eta_a\}$ of Lemma~\ref{lem:smoothing}.
Let $\rho$ be a smooth nonnegative kernel of integral one supported in the unit ball of $\R^{2n}$ and put $\rho_s(y)=s^{-2n}\rho(y/s)$.
For $s=\sqrt t$ and $\ell_a=\ell\circ\kappa_a^{-1}$, define
\begin{align*}
 \ell_{a,t}(x)&=(\rho_s*\ell_a)(\kappa_a(x)),&
 \ell_t(x)&=\sum_a\eta_a(x) \ell_{a,t}(x).
\end{align*}
For small $t$ the integrals are defined on neighborhoods of the supports of $\eta_a$.
At $y=\kappa_a(x)$ and for $1\le|\alpha|\le2$ we have
\begin{align*}
 |\ell_{a,t}(x)-\ell(x)|&\le\omega_*(Cs)\le\lceil C\rceil\omega_*(s),\\
 \partial^\alpha(\rho_s*\ell_a)(y)
 &=\int \partial^\alpha\rho_s(y-z)\big(\ell_a(z)-\ell_a(y)\big)\,dz,\\
 |\partial^\alpha(\rho_s*\ell_a)(y)|
 &\le s^{-|\alpha|}\|\partial^\alpha\rho\|_{L^1}\omega_*(Cs).
\end{align*}
Using $\sum_a d\eta_a=0$ and $\sum_a H_{\eta_a}=0$ at $x$ gives
\begin{align*}
 d\ell_t&=\sum_a\big((\ell_{a,t}-\ell)d\eta_a+\eta_a\,d\ell_{a,t}\big),\\
 H_{\ell_t}&=\sum_a\big((\ell_{a,t}-\ell)H_{\eta_a}
 +d\eta_a\otimes d\ell_{a,t}+d\ell_{a,t}\otimes d\eta_a+\eta_a H_{\ell_{a,t}}\big).
\end{align*}
The coordinate changes and connection coefficients are bounded on this cover, so
\begin{equation}\label{reg}
 \|\ell_t-\ell\|_\infty+\sqrt t\,\|\dd \ell_t\|_\infty+t\|\nabla^2 \ell_t\|_\infty
 \le C_{\rm reg}\mu(t).
\end{equation}

Starting with $v_0=u$, we seek smooth $v_j$ with $\omega_{v_j}>0$ satisfying
\begin{equation}\label{steps}
 \log\frac{\omega_{v_j}^n}{\omega_g^n}
 =\ell_{t_j}+\frac{v_j-v_{j-1}}{t_j},\qquad 1\le j\le N.
\end{equation}
For a single step we denote the unknown by $v$, the preceding potential by $w$ and the scale by $t$.
Thus
\begin{equation*}
 \log\det\nolimits_{\C} A_v=\ell_t+\frac{v-w}{t}.
\end{equation*}
Along the continuity paths in Section~\ref{paths}, $w$ may be a convex combination of two preceding potentials.
At the first scale $\ell_t$ may also denote the interpolation between $\ell$ and $\ell_{t_1}$.

At a maximum $x_+$ of $v-u$ the differentials agree, and \eqref{eq:realprojection} gives $A_v(x_+)\le A_u(x_+)$.
At a minimum $x_-$ the inequality reverses.
Subtracting $\log\det\nolimits_{\C} A_u=\ell$ gives
\begin{align*}
 (v-u)(x_+)&\le (w-u)(x_+)+t(\ell-\ell_t)(x_+),\\
 (v-u)(x_-)&\ge (w-u)(x_-)+t(\ell-\ell_t)(x_-),\\
 \|v-u\|_\infty&\le\|w-u\|_\infty+C_{\rm reg}t\mu(t).
\end{align*}
Since $v_0=u$, iteration at the endpoints gives
\begin{align*}
 \|v_j-u\|_\infty
 &\le \|v_{j-1}-u\|_\infty+C_{\rm reg}t_j\mu(t_j)\\
 &\le C_{\rm reg}\sum_{i=1}^jt_i\mu(t_i)
 \le C_{\rm reg}\mu(t_j)\sum_{i=1}^jt_i
 \le 2C_{\rm reg}t_j\mu(t_j).
\end{align*}
For $j\ge2$ the path joining two endpoints has $t_{j-1}\le t\le t_j$ and $w=(1-s)v_{j-2}+sv_{j-1}$.
By convexity,
\begin{align*}
 \|w-u\|_\infty
 &\le\max\{\|v_{j-2}-u\|_\infty,\|v_{j-1}-u\|_\infty\}
 \le2C_{\rm reg}t\mu(t),\\
 \|v-u\|_\infty&\le3C_{\rm reg}t\mu(t).
\end{align*}
The same bounds hold on the first path, where $w=u$.
The triangle inequality and the equation now give, for all sufficiently small $r$,
\begin{equation}\label{near}
 \|v-u\|_\infty+\|v-w\|_\infty\le Ct\mu(t),\quad
 \|v\|_\infty\le C_u,\quad \|\log f_v-\ell\|_\infty\le C\mu(t).
\end{equation}

For a fixed $C_*\ge1$ suppose temporarily that $H_v\le C_*Kg$ and that the same bound holds at earlier steps.
With $s=K^{-1/2}$, inequality~\eqref{interp} gives
\begin{align*}
 \|dv\|_\infty
 &\le 2C_u\sqrt K+\tfrac12 K^{-1/2}C(1+C_*K+\|dv\|_\infty),\\
 (1-CK^{-1/2})\|dv\|_\infty&\le C\sqrt K,\\
 \|H_v\|_\infty+\|H_u\|_\infty&\le C(1+C_*K+\sqrt K)\le CK.
\end{align*}
Here $C$ may depend on $C_*$.
For $s=\sqrt{t\mu(t)/K}$, \eqref{near} gives
\begin{align}
 \|dv-du\|_\infty
 &\le 2\|v-u\|_\infty/s+s\|H_{v-u}\|_\infty/2\notag\\
 &\le C(t\mu(t)/s+sK)\le C\sqrt{Kt\mu(t)}=C\sqrt P\,E(t),\notag\\
 \|dv\|_\infty&\le\sqrt P(1+CE(T))\le2\sqrt P,\qquad
 \|H_v\|_\infty+\|H_u\|_\infty\le CK.\label{boot}
\end{align}
Here we have taken $r$ small enough that $CE(T)\le1$.
The estimates for $w$ follow by convexity, since the coefficients of its defining combination are constant on $M$.

\section{The largest eigenvalue and the continuity method}\label{local}

We fix a smooth solution $v$ of
\begin{equation*}
 \log\det\nolimits_{\C} A_v=\ell_t+\frac{v-w}{t},\qquad A_v>0.
\end{equation*}
As in Section~\ref{scale}, we assume temporarily that $H_v\le C_*Kg$ and that the same bound holds at the preceding steps.
Thus \eqref{near} and \eqref{boot} apply.

At the point of calculation we choose a unitary frame $e_i=(X_i-\ii JX_i)/\sqrt2$ in which $A_v$ is diagonal with eigenvalues $\gamma_i$.
A constant unitary rotation of a fixed local frame suffices, so the derivatives of the frame remain bounded.
With $a_i=\gamma_i^{-1}$ and $D_i=B_{X_i}/2$, the linearization of the left-hand side is
\begin{equation*}
 L\psi=\sum_i a_i\big(\nabla^2\psi(e_i,\bar e_i)+\dd\psi(D_i)\big).
\end{equation*}
The corresponding trace and weighted norm are
\begin{equation*}
 \F=\tr_{\C}(A_v^{-1})=\sum_i a_i,\qquad
 |\partial\psi|_a^2=\sum_i a_i|e_i\psi|^2.
\end{equation*}
In particular, \eqref{eq:realprojection} gives $Lv=\sum_i a_i(\gamma_i-1)=n-\F$.

\subsection{The largest eigenvalue}
Let $\lambda$ be the largest eigenvalue of $H=H_v=\nabla^2v$.
For $0<\kappa\le1$, $A\ge1$ and $p>1$, we set
\begin{equation*}
 h=e^{A(C_u-v)},\qquad
 \phi_v=\kappa\,\frac{|\dd v|^2}{P}+h,\qquad
 Y_v=\left(e^{\phi_v}\frac{\lambda_+}{K}\right)^p.
\end{equation*}
The parameters $\kappa,A,p$ and the constants $K,P$ are the same at every step.
Since the largest eigenvalue need not be simple, we differentiate a smooth function touching it from below.

\begin{lemma}\label{lem:log-largest}
Fix $0<\eps_0<1/10$ and put $\eps=\eps_0/h$.
Suppose that $r$ is sufficiently small and $Y_v(x)\ge1/8$.
For each unit eigenvector $V$ of $H(x)$ with eigenvalue $\lambda(x)$, there is a smooth lower support $\widetilde\lambda$ for $\lambda$ at $x$ such that
\begin{align}
 L\log\widetilde\lambda
 &\ge -4\eps|\partial\log\widetilde\lambda|_a^2
       -\lambda^{-1}\sum_i|e_i\log\widetilde\lambda|^2-C\eps^{-1}\F\notag\\
 &\quad+\frac{1-H_w(V,V)/\lambda-C\mu(t)/\lambda}{t}.\label{eq:log-high}
\end{align}
The constant $C$ is independent of $C_*$ and $D_0$.
\end{lemma}

\begin{proof}
By \eqref{near}--\eqref{boot}, $\|v\|_\infty\le C_u$ and $|\dd v|\le2\sqrt P$.
Hence
\begin{align*}
 1\le h&\le e^{2AC_u}=:h_*,\\
 \phi_v&\le\kappa\,\frac{4P}{P}+h_*\le4+h_*.
\end{align*}
The lower bound for $Y_v(x)$ gives
\begin{equation*}
 \frac{\lambda}{K}=e^{-\phi_v}Y_v^{1/p}
 \ge e^{-4-h_*}8^{-1/p}\ge\frac{e^{-4-h_*}}8=:c_A.
\end{equation*}
For $2r\le c_A$ we have $1+\sqrt P\le2P\le\lambda$.
By \eqref{eq:realprojection} and the lower bound for $H$ in Section~\ref{scale},
\begin{equation}\label{high}
 \lambda\ge c_AK,\qquad P/\lambda\le r/c_A,\qquad
 |H|+\tr_\C A_v\le C\lambda,
\end{equation}
where $C$ depends only on the geometry.
We choose an orthonormal eigenbasis $V=V_1,V_2,\ldots,V_{2n}$ of $H(x)$ with eigenvalues $\lambda=\lambda_1\ge\cdots\ge\lambda_{2n}$.
We extend $V$ by radial parallel transport and consider $\widetilde H=H-g+V^\flat\otimes V^\flat$.
For every $X$ we have
\begin{align*}
 \widetilde H(X,X)-H(X,X)&=-|X|^2+\langle V,X\rangle^2\le0,\\
 \widetilde H(V,V)&=H(V,V).
\end{align*}
At $x$ the eigenvalues of $\widetilde H$ are $\lambda$ and $\lambda_b-1$ for $b>1$.
In particular the largest eigenvalue is simple.
It therefore defines a smooth function $\widetilde\lambda$ near $x$ with $\widetilde\lambda\le\lambda$ and $\widetilde\lambda(x)=\lambda(x)$.

\medskip\noindent\textbf{Step 1. The second derivative of the support.}
We extend tensors complex linearly in each argument, with $|Z|^2=g(Z,\bar Z)$ for complex tangent vectors.
We place the differentiating vectors first, so that
\begin{align*}
 \nabla^3v(X,Y,Z)&=(\nabla_X H)(Y,Z),\\
 \nabla^4v(X,Y,Z,W)&=(\nabla^2_{X,Y}H)(Z,W)\\
 &=\big(\nabla_X(\nabla_YH)-\nabla_{\nabla_XY}H\big)(Z,W).
\end{align*}
Along the geodesic with initial velocity $X$, the perturbation $\widetilde H-H$ is parallel.
Let $\mathcal V(s)$ be a smooth unit eigenvector of $\widetilde H$ for $\widetilde\lambda$, with $\mathcal V(0)=V$.
Differentiating the eigenvector equation in a parallel frame and evaluating at $s=0$, we obtain
\begin{align*}
 \widetilde H'V+\widetilde H\mathcal V'&=\widetilde\lambda' V+\lambda\mathcal V',
 \qquad \langle\mathcal V',V\rangle=0,\\
 \widetilde\lambda'&=\langle\widetilde H'V,V\rangle=\nabla^3v(X,V,V),\\
 (\lambda-\lambda_b+1)\langle\mathcal V',V_b\rangle
 &=\langle\widetilde H'V,V_b\rangle=\nabla^3v(X,V,V_b)\qquad(b>1),\\
 \widetilde\lambda''&=\langle\widetilde H''V,V\rangle+2\langle\widetilde H'V,\mathcal V'\rangle\\
 &=(\nabla^2_{X,X}H)(V,V)
   +2\sum_{b>1}\frac{|\nabla^3v(X,V,V_b)|^2}{\lambda-\lambda_b+1},\\
 (\log\widetilde\lambda)''&=\widetilde\lambda''/\lambda-(\widetilde\lambda')^2/\lambda^2.
\end{align*}
For the directions $X_i,JX_i$ we use the components
\begin{equation*}
 \xi_i=e_i\widetilde\lambda=\nabla^3v(e_i,V,V),\qquad
 d_{ib}=\nabla^3v(e_i,V,V_b)\quad(b>1).
\end{equation*}
Since $2|d_{ib}|^2=|\nabla^3v(X_i,V,V_b)|^2+|\nabla^3v(JX_i,V,V_b)|^2$, averaging $(\log\widetilde\lambda)''$ over these two directions gives the quadratic terms $U_i-W_i$, where
\begin{equation*}
 U_i=\sum_{b>1}\frac{2|d_{ib}|^2}{\lambda(\lambda-\lambda_b+1)},\qquad
 W_i=\frac{|\xi_i|^2}{\lambda^2}=|e_i\log\widetilde\lambda|^2.
\end{equation*}
Adding the drift term and summing with weights $a_i$ gives
\begin{equation}\label{eig0}
 L\log\widetilde\lambda
 =\sum_i a_i\left[
 \lambda^{-1}\big(\nabla^2_{(e_i,\bar e_i)}H+\nabla_{D_i}H\big)(V,V)+U_i-W_i\right],
\end{equation}
where the parentheses around $e_i,\bar e_i$ denote symmetrization.

\medskip\noindent\textbf{Step 2. The moving frame and the drift.}
For complex tangent vectors $Z,W$ we set
\begin{equation*}
 \mathcal J(Z,W)=\tfrac{\ii}{2}\big((\nabla_ZJ)W-(\nabla_WJ)Z\big).
\end{equation*}
For $Z=e_i$ and $W=\bar e_j$ we have $JZ=\ii Z$ and $JW=-\ii W$.
Polarizing \eqref{eq:realprojection} gives
\begin{align*}
 2\cB^{\rm pol}(Z,W)
 &=(\nabla_{JZ}J)W+(\nabla_{JW}J)Z-(\nabla_ZJ)JW-(\nabla_WJ)JZ\\
 &=2\ii\big((\nabla_ZJ)W-(\nabla_WJ)Z\big),\\
 D_{i\bar j}&:=\tfrac12\cB^{\rm pol}(e_i,\bar e_j)
 =\mathcal J(e_i,\bar e_j),\qquad D_{i\bar i}=D_i,\\
 (A_v)_{i\bar j}&=\delta_{ij}+H(e_i,\bar e_j)+\dd v(D_{i\bar j}).
\end{align*}
Here $\cB^{\rm pol}(e_i,\bar e_i)=(B_{X_i}+B_{JX_i})/2=B_{X_i}$.

Along the geodesic with initial velocity $V$, we denote covariant derivatives by dots.
Differentiating $\sqrt2\,e_i=X_i-\ii JX_i$ gives
\begin{align*}
 \sqrt2\,\dot e_i
 &=\dot X_i-\ii\big((\nabla_VJ)X_i+J\dot X_i\big),\\
 \sqrt2\,\ddot e_i
 &=\ddot X_i-\ii\big((\nabla^2_{V,V}J)X_i+2(\nabla_VJ)\dot X_i+J\ddot X_i\big).
\end{align*}
For the derivatives of $D_{i\bar j}$ we obtain
\begin{align*}
 \dot D_{i\bar j}
 &=\dot{\mathcal J}(e_i,\bar e_j)
  +\mathcal J(\dot e_i,\bar e_j)+\mathcal J(e_i,\dot{\bar e}_j),\\
 \ddot D_{i\bar j}
 &=\ddot{\mathcal J}(e_i,\bar e_j)
   +2\dot{\mathcal J}(\dot e_i,\bar e_j)+2\dot{\mathcal J}(e_i,\dot{\bar e}_j)\\
 &\quad+\mathcal J(\ddot e_i,\bar e_j)+2\mathcal J(\dot e_i,\dot{\bar e}_j)
       +\mathcal J(e_i,\ddot{\bar e}_j).
\end{align*}
The rotation of the local frame is constant, so $|\dot X_i|+|\ddot X_i|\le C$.
Since $|\nabla^k\mathcal J|\le C|\nabla^{k+1}J|$ for $0\le k\le2$, it follows that
\begin{align*}
 |\dot e_i|+|\ddot e_i|&\le C(1+|\nabla J|+|\nabla^2J|)\le C,\\
 |D_{i\bar j}|+|\dot D_{i\bar j}|+|\ddot D_{i\bar j}|
 &\le C\big(|\nabla J|+|\nabla^2J|+|\nabla^3J|\big)\le C.
\end{align*}
For the matrix entries, we differentiate the scalar functions $(A_v)_{i\bar j}$ in the moving frame.
In particular, $\dot A_{i\bar j}=V((A_v)_{i\bar j})$ at $x$, and differentiating the diagonal entries gives
\begin{align*}
 \dot A_{i\bar i}
 &=\nabla^3v(V,e_i,\bar e_i)+2\operatorname{Re}H(\dot e_i,\bar e_i)
   +H(V,D_i)+\dd v(\dot D_i),\\
 \ddot A_{i\bar i}
 &= (\nabla^2_{V,V}H)(e_i,\bar e_i)
   +4\operatorname{Re}\nabla^3v(V,\dot e_i,\bar e_i)\\
 &\quad+2\operatorname{Re}H(\ddot e_i,\bar e_i)+2H(\dot e_i,\dot{\bar e}_i)\\
 &\quad+\nabla^3v(V,V,D_i)+2H(V,\dot D_i)+\dd v(\ddot D_i).
\end{align*}

\medskip\noindent\textbf{Step 3. Commuting the derivatives.}
For the Levi--Civita connection we use the convention
\begin{equation*}
 \mathrm{Rm}(X,Y)Z
 =\nabla_X\nabla_Y Z-\nabla_Y\nabla_X Z-\nabla_{[X,Y]}Z.
\end{equation*}
The curvature action on $\dd v$ gives
\begin{equation*}
 \nabla^3v(X,Y,Z)-\nabla^3v(Y,X,Z)
 =-\dd v(\mathrm{Rm}(X,Y)Z).
\end{equation*}
Differentiating this tensor identity and then commuting the derivatives of $H$ by the Ricci identity, we obtain
\begin{align*}
 \nabla^4v(X,Y,Z,W)-\nabla^4v(X,Z,Y,W)
 &=-H(X,\mathrm{Rm}(Y,Z)W)-\dd v((\nabla_X\mathrm{Rm})(Y,Z)W),\\
 \nabla^4v(X,Y,Z,W)-\nabla^4v(Y,X,Z,W)
 &=-H(\mathrm{Rm}(X,Y)Z,W)-H(Z,\mathrm{Rm}(X,Y)W).
\end{align*}
For a real unit vector $X$, symmetry in the last two slots gives
\begin{align*}
 \nabla^4v(V,V,X,X)
 &=\nabla^4v(V,X,V,X)-H(V,\mathrm{Rm}(V,X)X)-\dd v((\nabla_V\mathrm{Rm})(V,X)X),\\
 \nabla^4v(V,X,V,X)
 &=\nabla^4v(X,V,X,V)-H(\mathrm{Rm}(V,X)V,X)-H(V,\mathrm{Rm}(V,X)X),\\
 \nabla^4v(X,V,X,V)
 &=\nabla^4v(X,X,V,V)-H(X,\mathrm{Rm}(V,X)V)-\dd v((\nabla_X\mathrm{Rm})(V,X)V).
\end{align*}
Hence the curvature contribution in direction $X$ is
\begin{align*}
 \mathcal R(X)&:=\nabla^4v(V,V,X,X)-\nabla^4v(X,X,V,V)\\
 &=-2H(V,\mathrm{Rm}(V,X)X)-2H(X,\mathrm{Rm}(V,X)V)\\
 &\quad-\dd v\big((\nabla_V\mathrm{Rm})(V,X)X+(\nabla_X\mathrm{Rm})(V,X)V\big),\\
 |\mathcal R(X)|&\le4|\mathrm{Rm}|\,|H|+2|\nabla\mathrm{Rm}|\,|\dd v|
 \le C\lambda,
\end{align*}
where the last bound follows from \eqref{high} and $|\dd v|\le2\sqrt P\le\lambda$.
Averaging over $X_i,JX_i$ in the fourth derivatives and commuting the third derivatives, we obtain
\begin{align*}
 (\nabla^2_{V,V}H)(e_i,\bar e_i)
 &=(\nabla^2_{(e_i,\bar e_i)}H)(V,V)
    +\tfrac12\big(\mathcal R(X_i)+\mathcal R(JX_i)\big),\\
 \nabla^3v(V,\dot e_i,\bar e_i)
 &=\nabla^3v(\bar e_i,V,\dot e_i)-\dd v(\mathrm{Rm}(V,\bar e_i)\dot e_i),\\
 \nabla^3v(V,V,D_i)
 &=\nabla^3v(D_i,V,V)-\dd v(\mathrm{Rm}(V,D_i)V).
\end{align*}
Thus the drift enters with the same sign as in $L$.
Substituting these identities into the formula for $\ddot A_{i\bar i}$ in Step~2 gives
\begin{align*}
 \ddot A_{i\bar i}
 &=\big(\nabla^2_{(e_i,\bar e_i)}H+\nabla_{D_i}H\big)(V,V)+\mathcal E_i,\\
 \mathcal E_i
 &=\tfrac12\big(\mathcal R(X_i)+\mathcal R(JX_i)\big)
 -\dd v(\mathrm{Rm}(V,D_i)V)\\
 &\quad+4\operatorname{Re}\big(\nabla^3v(\bar e_i,V,\dot e_i)
                     -\dd v(\mathrm{Rm}(V,\bar e_i)\dot e_i)\big)\\
 &\quad+2\operatorname{Re}H(\ddot e_i,\bar e_i)+2H(\dot e_i,\dot{\bar e}_i)
     +2H(V,\dot D_i)+\dd v(\ddot D_i).
\end{align*}
By Step~2 and \eqref{high}, every term in $\mathcal E_i$ except the one involving $\nabla^3v$ is bounded by $C\lambda$.
We expand $\dot e_i=\sum_b c_b V_b$, where $\sum_b|c_b|^2\le C$.
The symmetry of $\nabla^3v$ in its last two slots and the bound $|H|\le C\lambda$ give
\begin{align*}
 \nabla^3v(\bar e_i,V,\dot e_i)
 &=c_1\bar\xi_i+\sum_{b>1}c_b\overline{d_{ib}},\\
 \sum_{b>1}|d_{ib}|^2
 &=\sum_{b>1}\frac{\lambda(\lambda-\lambda_b+1)}2
       \frac{2|d_{ib}|^2}{\lambda(\lambda-\lambda_b+1)}
 \le C\lambda^2 U_i,\\
 |\nabla^3v(\bar e_i,V,\dot e_i)|
 &\le |c_1|\,|\xi_i|
   +\Big(\sum_{b>1}|c_b|^2\Big)^{1/2}\Big(\sum_{b>1}|d_{ib}|^2\Big)^{1/2}\\
 &\le C\lambda(\sqrt{W_i}+\sqrt{U_i}).
\end{align*}
Young's inequality now gives
\begin{align*}
 |\mathcal E_i|/\lambda
 &\le C(1+\sqrt{W_i}+\sqrt{U_i})\\
 &\le C+\eps W_i+C^2/(4\eps)+\eps U_i+C^2/(4\eps)
 \le\eps(W_i+U_i)+C/\eps.
\end{align*}

\medskip\noindent\textbf{Step 4. Concavity of the log determinant.}
The matrix $\dot A=(\dot A_{i\bar j})$ is Hermitian, since $A_v$ is Hermitian along the geodesic.
To express the contribution of the second derivative of $\log\det_\C$ as a sum over $i$, let
\begin{equation*}
 G_i=\sum_j\frac{2|\dot A_{i\bar j}|^2}{\lambda(\gamma_i+\gamma_j)}.
\end{equation*}
Since $|\dot A_{i\bar j}|=|\dot A_{j\bar i}|$, averaging over the two orders of the indices gives
\begin{align*}
 \frac{a_i+a_j}{\gamma_i+\gamma_j}
 &=\frac{\gamma_i+\gamma_j}{\gamma_i\gamma_j(\gamma_i+\gamma_j)}
   =a_i a_j,\\
 \sum_i a_i G_i
 &=\frac1\lambda\sum_{i,j}
   \frac{a_i+a_j}{\gamma_i+\gamma_j}|\dot A_{i\bar j}|^2\\
 &=\frac1\lambda\sum_{i,j}a_i a_j|\dot A_{i\bar j}|^2
   =-\lambda^{-1}D^2(\log\det_\C)_{A_v}[\dot A,\dot A].
\end{align*}
Differentiating the equation twice along the geodesic, we obtain
\begin{align*}
 H_{\ell_t}(V,V)+(\lambda-H_w(V,V))/t
 &=\sum_i a_i\ddot A_{i\bar i}+D^2(\log\det_\C)_{A_v}[\dot A,\dot A],\\
 \sum_i a_i\ddot A_{i\bar i}
 &=\lambda\sum_i a_iG_i+H_{\ell_t}(V,V)+(\lambda-H_w(V,V))/t.
\end{align*}
By \eqref{reg}, $H_{\ell_t}(V,V)\ge-C\mu(t)/t$.
Thus \eqref{eig0} and the bound for $\mathcal E_i$ imply
\begin{align}
 L\log\widetilde\lambda
 &=\lambda^{-1}\sum_i a_i\big(\ddot A_{i\bar i}-\mathcal E_i\big)
    +\sum_i a_i(U_i-W_i)\notag\\
 &\ge\sum_i a_i\big((1-\eps)U_i+G_i-(1+\eps)W_i\big)
       -C\eps^{-1}\F\notag\\
 &\quad+\frac{1-H_w(V,V)/\lambda-C\mu(t)/\lambda}{t}.\label{logeig}
\end{align}

\medskip\noindent\textbf{Step 5. Controlling $W_i$ by $U_i+G_i$.}
In the two eigenbases we have
\begin{equation*}
 JV=\sum_{b>1}\zeta_b V_b,\qquad
 \frac{V-\ii JV}{\sqrt2}=\sum_j\nu_j e_j.
\end{equation*}
Differentiating the entries of $A_v$ and using the first commutation identity of Step~3, we obtain
\begin{align*}
 \dot A_{i\bar j}
 &=\nabla^3v(V,e_i,\bar e_j)+H(\dot e_i,\bar e_j)+H(e_i,\dot{\bar e}_j)
       +H(V,D_{i\bar j})+\dd v(\dot D_{i\bar j}),\\
 \dot A_{i\bar j}-\nabla^3v(e_i,V,\bar e_j)
 &=-\dd v(\mathrm{Rm}(V,e_i)\bar e_j)+H(\dot e_i,\bar e_j)
       +H(e_i,\dot{\bar e}_j)\\
 &\quad+H(V,D_{i\bar j})+\dd v(\dot D_{i\bar j}),\\
 \big|\dot A_{i\bar j}-\nabla^3v(e_i,V,\bar e_j)\big|
 &\le C\big(|\dd v|+|H|\big)\le C\lambda.
\end{align*}
Since $V=-\ii JV+\sqrt2\sum_j\bar\nu_j\bar e_j$, substitution in the last argument of $\nabla^3v(e_i,V,V)$ gives
\begin{align*}
 \xi_i&=-\ii\sum_{b>1}\zeta_b d_{ib}
       +\sqrt2\sum_j\bar\nu_j\nabla^3v(e_i,V,\bar e_j)\\
 &=-\ii\sum_{b>1}\zeta_b d_{ib}
       +\sqrt2\sum_j\bar\nu_j \dot A_{i\bar j}+O(\lambda).
\end{align*}
Let $\widehat\xi_i$ denote the sum of the first two terms in the last line, so that $|\xi_i-\widehat\xi_i|\le C\lambda$.
Applying Cauchy--Schwarz to the two sums together gives
\begin{align*}
 |\widehat\xi_i|^2/\lambda^2
 &\le\left(\sum_{b>1}\frac{2|d_{ib}|^2}{\lambda(\lambda-\lambda_b+1)}
   +\sum_j\frac{2|\dot A_{i\bar j}|^2}{\lambda(\gamma_i+\gamma_j)}\right)b_i
 =(U_i+G_i)b_i,\\
 b_i&=\sum_{b>1}\frac{\zeta_b^2(\lambda-\lambda_b+1)}{2\lambda}
       +\sum_j\frac{|\nu_j|^2(\gamma_i+\gamma_j)}{\lambda}.
\end{align*}
Both $JV$ and $(V-\ii JV)/\sqrt2$ have unit length, so $\sum_{b>1}\zeta_b^2=\sum_j|\nu_j|^2=1$.
By \eqref{eq:realprojection},
\begin{align*}
 \sum_{b>1}\zeta_b^2\lambda_b&=H(JV,JV),\\
 \sum_j|\nu_j|^2\gamma_j&=A_v(V,V)
  =1+\tfrac12\big(\lambda+H(JV,JV)+\dd v(B_V)\big).
\end{align*}
Thus the terms involving $H(JV,JV)$ cancel in $b_i$, giving
\begin{align*}
 b_i&=\frac{\lambda-H(JV,JV)+1}{2\lambda}
 +\frac{\gamma_i+\sum_j|\nu_j|^2\gamma_j}{\lambda}\\
 &=\frac{\lambda-H(JV,JV)+1+2\gamma_i+2+\lambda+H(JV,JV)+\dd v(B_V)}{2\lambda}\\
 &=1+\frac{\gamma_i+3/2+\dd v(B_V)/2}{\lambda}.
\end{align*}
For sufficiently small $r$ we have
\begin{equation*}
 b_i-1-\gamma_i/\lambda\le C(1+\sqrt P)/\lambda\le 2Cr/c_A\le\eps_0/h_*\le\eps.
\end{equation*}
By Young's inequality,
\begin{align*}
 |\widehat\xi_i|^2&=|\xi_i-(\xi_i-\widehat\xi_i)|^2
 \ge |\xi_i|^2-2|\xi_i||\xi_i-\widehat\xi_i|\\
 &\ge(1-\eps)|\xi_i|^2-\eps^{-1}|\xi_i-\widehat\xi_i|^2
 \ge(1-\eps)|\xi_i|^2-C\lambda^2/\eps,\\
 (1-\eps)W_i-C/\eps
 &\le (1+\eps+\gamma_i/\lambda)(U_i+G_i).
\end{align*}
To combine the three squares in \eqref{logeig}, we put $s_i=\gamma_i/\lambda$ and use
\begin{align*}
 (1-\eps)(U_i+G_i)
 &\ge \frac{(1-\eps)^2}{1+\eps+s_i}W_i-C/\eps,\\
 \frac{(1-\eps)^2}{1+\eps+s_i}-(1+\eps)
 &=-\frac{4\eps+(1+\eps)s_i}{1+\eps+s_i}\ge-4\eps-s_i,\qquad
 a_i s_i=\lambda^{-1},\\
 (1-\eps)U_i+G_i-(1+\eps)W_i
 &\ge (1-\eps)(U_i+G_i)-(1+\eps)W_i\\
 &\ge -4\eps W_i-(\gamma_i/\lambda)W_i-C/\eps.
\end{align*}
Multiplying by $a_i$ and summing gives
\begin{equation*}
 \sum_i a_i\big((1-\eps)U_i+G_i-(1+\eps)W_i\big)
 \ge-4\eps\sum_i a_i W_i-\lambda^{-1}\sum_i W_i-C\eps^{-1}\F.
\end{equation*}

Since $W_i=|e_i\log\widetilde\lambda|^2$, substitution in \eqref{logeig} gives \eqref{eq:log-high}.
\end{proof}

\subsection{The weighted eigenvalue}

Let $U=\nabla v$, and choose a real orthonormal basis $V_1,\dots,V_{2n}$ at the point of calculation.
In the unitary frame diagonalizing $A_v$, we set
\begin{equation*}
 m_i^2=\sum_{b=1}^{2n}|H(e_i,V_b)|^2,\qquad
 S=\sum_i a_i m_i^2.
\end{equation*}

\begin{gradineq}[Gradient inequality]
Under \eqref{near}--\eqref{boot}, the function $Q=|\dd v|^2$ satisfies
\begin{align*}
 LQ&\ge S-CP\F-2|\dd \ell_t(U)|-2t^{-1}|(\dd v-\dd w)(U)|,\\
 |e_i Q|^2&\le16P m_i^2.
\end{align*}
The constant multiplying $P\F$ depends only on the background geometry.
\end{gradineq}

\begin{proof}
Metric compatibility gives $\langle\nabla_X U,Y\rangle=H(X,Y)$.
Differentiating $Q$ twice and subtracting the connection term, we obtain
\begin{align*}
 \tfrac12\dd Q(Y)&=H(Y,U),\\
 \tfrac12 H_Q(X,Y)
 &=X\big(H(Y,U)\big)-H(\nabla_XY,U)\\
 &=\nabla^3v(X,Y,U)+H(Y,\nabla_XU)\\
 &=\nabla^3v(X,Y,U)+\sum_b H(X,V_b)H(Y,V_b).
\end{align*}
With $X=e_i$ and $Y=\bar e_i$, the sum in the last line equals $m_i^2$.
Thus
\begin{align*}
 \tfrac12 LQ
 &= S+\sum_i a_i\big(\operatorname{Re}\nabla^3v(e_i,\bar e_i,U)+H(D_i,U)\big),\\
 |e_iQ|^2
 &=4\left|\sum_b H(e_i,V_b)\langle U,V_b\rangle\right|^2
 \le4m_i^2|U|^2\le16P m_i^2.
\end{align*}

We differentiate the equation in the direction $U$, keeping the same moving frame.
At the point where $A_v$ is diagonal, we obtain
\begin{align*}
 \dd \ell_t(U)+t^{-1}(\dd v-\dd w)(U)
 &=\sum_i a_i\,U((A_v)_{i\bar i}),\\
 U((A_v)_{i\bar i})
 &=\nabla^3v(U,e_i,\bar e_i)+2\operatorname{Re}H(\nabla_Ue_i,\bar e_i)\\
 &\quad+H(U,D_i)+\dd v(\nabla_UD_i).
\end{align*}
By symmetry in the last two slots of $\nabla^3v$ and the curvature identity for $\dd v$,
\begin{align*}
 \nabla^3v(e_i,\bar e_i,U)
 &=\nabla^3v(e_i,U,\bar e_i)\\
 &=\nabla^3v(U,e_i,\bar e_i)-\dd v\big(\mathrm{Rm}(e_i,U)\bar e_i\big).
\end{align*}
The terms $H(D_i,U)$ and $H(U,D_i)$ cancel on subtraction.
Hence
\begin{align*}
 \tfrac12 LQ
 &=S+\dd \ell_t(U)+t^{-1}(\dd v-\dd w)(U)\\
 &\quad-\sum_i a_i\operatorname{Re}\dd v\big(\mathrm{Rm}(e_i,U)\bar e_i\big)\\
 &\quad-\sum_i a_i\big(2\operatorname{Re}H(\nabla_Ue_i,\bar e_i)
                           +\dd v(\nabla_UD_i)\big).
\end{align*}

To bound the last two sums, we differentiate the frame and the drift in the direction $U$.
With $\mathcal J$ as in the proof of Lemma~\ref{lem:log-largest}, we have
\begin{align*}
 \sqrt2\,\nabla_U e_i
 &=\nabla_U X_i-\ii J\nabla_U X_i-\ii(\nabla_UJ)X_i,\\
 \nabla_UD_i
 &=(\nabla_U\mathcal J)(e_i,\bar e_i)
   +\mathcal J(\nabla_Ue_i,\bar e_i)+\mathcal J(e_i,\nabla_U\bar e_i),\\
 |\nabla_Ue_i|&\le C(1+|\nabla J|)|U|,\\
 |\nabla_UD_i|&\le C|\nabla^2J|\,|U|+C|\nabla J|\,|\nabla_Ue_i|\le C|U|.
\end{align*}
By \eqref{boot}, $|U|\le2\sqrt P$.
The curvature and drift terms satisfy
\begin{align*}
 |\dd v(\mathrm{Rm}(e_i,U)\bar e_i)|+|\dd v(\nabla_UD_i)|
 &\le (\|\mathrm{Rm}\|_\infty+C)|U|^2\le CP,\\
 |H(\nabla_Ue_i,\bar e_i)|
 &\le\left(\sum_b |H(V_b,\bar e_i)|^2\right)^{1/2}|\nabla_Ue_i|
 \le C\sqrt P\,m_i.
\end{align*}
We apply Young's inequality to the last sum to obtain
\begin{align*}
 \tfrac12 LQ
 &\ge S+\dd \ell_t(U)+t^{-1}(\dd v-\dd w)(U)-CP\F-C\sqrt P\sum_i a_i m_i,\\
 C\sqrt P\sum_i a_i m_i
 &\le \sum_i a_i\big(\tfrac12m_i^2+\tfrac12 C^2P\big)
 =\tfrac12S+\tfrac12C^2P\F,\\
 LQ&\ge S-CP\F-2|\dd \ell_t(U)|-2t^{-1}|(\dd v-\dd w)(U)|.\qedhere
\end{align*}
\end{proof}

We now compare the weighted maximum for $v$ with those for the preceding potentials.
For each $v$ we set
\begin{equation*}
 M_v=\max\{1/4,\max_M Y_v\},\qquad
 \BB_v=\F+|\partial v|_a^2.
\end{equation*}
If $w=\sum_\alpha\theta_\alpha\psi_\alpha$ is a convex combination of preceding potentials, we let $M^-=\sum_\alpha\theta_\alpha M_{\psi_\alpha}$.

\begin{lemma}\label{differential}
There exist $\kappa>0$, $A>0$ and an integer $p>1$, chosen independently of $C_*$ and $D_0$, with the following properties.
Assume the temporary Hessian bound and \eqref{near}--\eqref{boot}.
For sufficiently small $r$, at each point where $Y_v\ge1/8$ there is a smooth lower support $\widetilde Y_v$ touching $Y_v$ and satisfying
\begin{equation}\label{diff}
 L\widetilde Y_v\ge cY_v(\BB_v+\lambda/P)
       +\frac{Y_v-M^--C(\mu(t)+E(t))}{t}.
\end{equation}
Here $c>0$ is independent of $C_*,D_0$.
On all of $M$ the weight $\phi_v$ satisfies
\begin{equation}\label{recip}
 -L\phi_v+2|\partial\phi_v|_a^2
 \le C(1+\BB_v)+C(\mu(t)+E(t))/t.
\end{equation}
\end{lemma}

\begin{proof}
\textbf{Step 1. The two weights.}
Each potential $\psi_\alpha\ne u$ in the convex combination defining $w$ was constructed at a scale at most $t$.
Since $E$ is nondecreasing, \eqref{near} and \eqref{boot} give
\begin{align*}
 \|\psi_\alpha-u\|_\infty&\le Ct\mu(t),&
 \|\dd \psi_\alpha-\dd u\|_\infty&\le C\sqrt P\,E(t).
\end{align*}
Both differences vanish for $\psi_\alpha=u$.
By convexity and the triangle inequality,
\begin{align*}
 \|\dd v-\dd w\|_\infty
 &\le\|\dd v-\dd u\|_\infty+
       \sum_\alpha\theta_\alpha\|\dd \psi_\alpha-\dd u\|_\infty
 \le C\sqrt P\,E(t).
\end{align*}
Since $t\le T\le1\le P$ for small $r$, \eqref{reg} gives
\begin{align*}
 \frac{|\dd \ell_t(U)|}{P}+\frac{|(\dd v-\dd w)(U)|}{tP}
 &\le\frac{2}{\sqrt P}
       \left(\|\dd \ell_t\|_\infty+\frac{\|\dd v-\dd w\|_\infty}{t}\right)\\
 &\le\frac{C\mu(t)}{\sqrt{tP}}+\frac{CE(t)}t
 \le\frac{C(\mu(t)+E(t))}t.
\end{align*}
For $h=e^{A(C_u-v)}$, the chain rule gives
\begin{align*}
 \dd h&=-Ah\,\dd v,&
 H_h&=-AhH+A^2h\,\dd v\otimes\dd v,\\
 Lh&=-AhLv+A^2h|\partial v|_a^2,&
 Lv&=n-\F.
\end{align*}
Together with the gradient inequality this yields
\begin{align}
 LQ/P&\ge S/P-C\F-C(\mu(t)+E(t))/t,\notag\\
 Lh&=Ah(\F-n)+A^2h|\partial v|_a^2.\label{weights}
\end{align}
Since $\phi_v=\kappa Q/P+h$ and $1\le h\le h_*=e^{2AC_u}$, we obtain
\begin{align*}
 2|\partial\phi_v|_a^2
 &=2\sum_i a_i\big|(\kappa/P)e_iQ-Ah\,e_iv\big|^2\\
 &\le4\kappa^2P^{-2}\sum_i a_i|e_iQ|^2+4A^2h^2|\partial v|_a^2\\
 &\le64\kappa^2 S/P+4A^2h^2|\partial v|_a^2,\\
 -L\phi_v+2|\partial\phi_v|_a^2
 &\le(64\kappa^2-\kappa)S/P+C\kappa\F+nAh-Ah\F\\
 &\quad +(4h-1)A^2h|\partial v|_a^2+C\kappa(\mu(t)+E(t))/t.
\end{align*}
For $64\kappa\le1$ the first term is nonpositive, proving \eqref{recip}.

\medskip\noindent\textbf{Step 2. Absorption at a large eigenvalue.}
At a point where $Y_v\ge1/8$, we choose $V_1=V$ to be a unit eigenvector for $\lambda$ and take the corresponding lower support $\widetilde\lambda$ from Lemma~\ref{lem:log-largest}.
Since $\widetilde\lambda$ is positive near the contact point, the functions
\begin{equation*}
 Z_v=e^{\phi_v}\frac{\widetilde\lambda}{K},\qquad
 \widetilde Y_v=Z_v^p
\end{equation*}
are smooth there, and $\widetilde Y_v$ touches $Y_v$ from below.
By \eqref{high}, in the real frame $X_i,JX_i$ we have
\begin{align*}
 \sum_i m_i^2
 &=\tfrac12\sum_i\big(|H(X_i,\cdot)|^2+|H(JX_i,\cdot)|^2\big)
   =\tfrac12|H|^2,\\
 \gamma_i&\le\tr_\C A_v\le C\lambda,\qquad
 \lambda^{-1}\le C a_i,\\
 S&\ge\frac{\sum_i m_i^2}{\tr_\C A_v}
   =\frac{|H|^2}{2\tr_\C A_v}\ge c\lambda.
\end{align*}
To estimate the two negative squares in \eqref{eq:log-high}, recall that $\eps=\eps_0/h$, $\xi_i=e_i\widetilde\lambda$ and $W_i=|\xi_i|^2/\lambda^2$.
Differentiating $\log Z_v$ at the contact point gives
\begin{align*}
 \xi_i/\lambda
 &= e_i\log Z_v-(\kappa/P)e_iQ+Ah\,e_iv,\\
 W_i&\le 3|e_i\log Z_v|^2+3\kappa^2 P^{-2}|e_iQ|^2
                 +3A^2h^2|e_iv|^2,\\
 \sum_i a_i |e_iQ|^2&\le16P S,\qquad
 \sum_i |e_iv|^2=\tfrac12|\dd v|^2\le 2P.
\end{align*}
Since $\eps h=\eps_0$ and $\lambda^{-1}\le Ca_i$, we obtain
\begin{align*}
 \eps\sum_i a_i W_i
 &\le 3\eps|\partial\log Z_v|_a^2
        +48\eps\kappa^2 S/P+3\eps_0 A^2h|\partial v|_a^2,\\
 \lambda^{-1}\sum_i W_i
 &\le \frac3\lambda\sum_i |e_i\log Z_v|^2
       +\frac{3\kappa^2}{\lambda P^2}\sum_i|e_iQ|^2
       +\frac{3A^2h^2}{\lambda}\sum_i|e_iv|^2\\
 &\le C|\partial\log Z_v|_a^2+C\kappa^2 S/P+CA^2h^2P/\lambda.
\end{align*}
We use the unweighted sum in the last term to retain the factor $P/\lambda$.
Adding \eqref{eq:log-high} to $\kappa LQ/P+Lh$ from \eqref{weights} gives
\begin{align*}
 L\log Z_v
 &\ge -4\eps\sum_i a_iW_i-\lambda^{-1}\sum_i W_i-C\eps^{-1}\F\\
 &\quad+\kappa S/P-C\kappa\F+Ah(\F-n)+A^2h|\partial v|_a^2\\
 &\quad+t^{-1}\big(1-H_w(V,V)/\lambda-C\mu(t)/\lambda
                        -C\kappa(\mu(t)+E(t))\big)\\
 &\ge -C|\partial\log Z_v|_a^2+
      (Ah-Ch/\eps_0-C\kappa)\F+(1-C\eps_0)A^2h|\partial v|_a^2\\
 &\quad +(\kappa-C\kappa^2)S/P-nAh-CA^2h^2 P/\lambda\\
 &\quad +t^{-1}\big(1-H_w(V,V)/\lambda-C(\mu(t)+E(t))\big).
\end{align*}
The constants in the coefficients of $\F$, $S/P$, $|\partial v|_a^2$ and $|\partial\log Z_v|_a^2$ depend only on the geometry.
The constant in the error term divided by $t$ may depend on $C_*$.
\begin{enumerate}
\item We fix $0<\kappa\le1/64$ so that $C\kappa^2\le\kappa/4$ and \eqref{recip} holds.
\item We choose $0<\eps_0<1/10$ with $C\eps_0\le1/2$.
\item We fix $A\ge1$ with $C/\eps_0+C\kappa\le A/2$.
\item For the coefficient $C$ of $-|\partial\log Z_v|_a^2$, we choose an integer $p>C+1$.
\end{enumerate}
For small $r$ the remaining negative terms satisfy
\begin{equation*}
 \frac{nAh+CA^2h^2 P/\lambda}{S/P}
 \le C_A\big(P/\lambda+(P/\lambda)^2\big)
 \le C_A\big(r/c_A+(r/c_A)^2\big)\le\kappa/2.
\end{equation*}

\medskip\noindent\textbf{Step 3. Comparison with the preceding solutions.}
With these choices we have
\begin{align*}
 Ah-Ch/\eps_0-C\kappa&\ge Ah/2,\qquad (1-C\eps_0)A^2h\ge1/2,\\
 (\kappa-C\kappa^2)S/P-nAh-CA^2h^2P/\lambda&\ge(\kappa/4)S/P\ge c\lambda/P.
\end{align*}
At the contact point $\widetilde Y_v=Y_v$, so the chain rule gives
\begin{align*}
 L\widetilde Y_v&=pY_v L\log Z_v+p^2Y_v|\partial\log Z_v|_a^2\\
 &\ge p(p-C)Y_v|\partial\log Z_v|_a^2+cY_v(\BB_v+\lambda/P)\\
 &\quad+\frac{pY_v}{t}\big(1-H_w(V,V)/\lambda-C(\mu(t)+E(t))\big).
\end{align*}
The first term is nonnegative even away from a maximum of $Y_v$.
For each $\psi_\alpha$ in the convex combination defining $w$, we have
\begin{align*}
 |\phi_v-\phi_{\psi_\alpha}|
 &\le\frac\kappa P\big(|\dd v|+|\dd \psi_\alpha|\big)|\dd v-\dd \psi_\alpha|
          +Ah_*|v-\psi_\alpha|\\
 &\le 4\kappa\|\dd v-\dd \psi_\alpha\|_\infty/\sqrt P
      +Ah_*\|v-\psi_\alpha\|_\infty\le C(E(t)+t\mu(t)),\\
 \max\{Y_v,M_{\psi_\alpha}\}&\le e^{p(4+h_*)}C_*^p.
\end{align*}
For $q=H_w(V,V)/\lambda$, the tangent line to $(q_+)^p$ at $q=1$ and Jensen's inequality give
\begin{align*}
 1+p(q-1)&\le(q_+)^p,\\
 (H_w(V,V)_+)^p
 &\le\sum_\alpha\theta_\alpha (H_{\psi_\alpha}(V,V)_+)^p\\
 &\le K^p\sum_\alpha\theta_\alpha e^{-p\phi_{\psi_\alpha}}M_{\psi_\alpha},\\
 e^{p(\phi_v-\phi_{\psi_\alpha})}-1
 &\le p e^{p|\phi_v-\phi_{\psi_\alpha}|}|\phi_v-\phi_{\psi_\alpha}|
 \le C(E(t)+t\mu(t)).
\end{align*}
Multiplying the first inequality by $Y_v$ yields
\begin{align*}
 pY_v(1-H_w(V,V)/\lambda)
 &\ge Y_v-e^{p\phi_v}(H_w(V,V)_+/K)^p\\
 &\ge Y_v-\sum_\alpha\theta_\alpha e^{p(\phi_v-\phi_{\psi_\alpha})}M_{\psi_\alpha}\\
 &\ge Y_v-M^--C(E(t)+t\mu(t)).
\end{align*}
Since $t\le1$ and $Y_v$ is uniformly bounded, substitution in the estimate for $L\widetilde Y_v$ gives
\begin{align*}
 L\widetilde Y_v
 &\ge cY_v(\BB_v+\lambda/P)
    +t^{-1}\big(Y_v-M^--C(E(t)+t\mu(t))-CpY_v(\mu(t)+E(t))\big)\\
 &\ge cY_v(\BB_v+\lambda/P)
    +t^{-1}\big(Y_v-M^--C(\mu(t)+E(t))\big).
\end{align*}
This proves \eqref{diff}.
\end{proof}

\subsection{Decrease of the weighted maximum}
For the solutions of \eqref{steps} we set $M_j=M_{v_j}$, including $M_0=M_u$.
If $M_v>1/4$, we choose a point where $Y_v=M_v$ and apply the maximum principle to the lower support $\widetilde Y_v$ at that point.
By \eqref{high} and \eqref{diff},
\begin{align*}
 0&\ge tL\widetilde Y_v
 \ge ct M_v(\BB_v+\lambda/P)+M_v-M^--C\big(\mu(t)+E(t)\big),\\
 ct M_v\lambda/P&\ge (cc_A/4)tK/P=(cc_A/4)t/r.
\end{align*}
With $c_1=cc_A/4$ we obtain
\begin{align}
 M_v+c_1t/r&\le M^-+C\big(\mu(t)+E(t)\big) &&(M_v>1/4),\label{decrease}\\
 M_v&\le M^-+C\big(\mu(t)+E(t)\big) &&\text{in all cases}.\notag
\end{align}
The second line uses $M^-\ge1/4$.
We choose the weights first, then the Hessian bound and the scales.
\begin{enumerate}
\item We use the weights of Lemma~\ref{differential}.
At a point where the largest eigenvalue of $H_u$ equals $K-1$, we have $M_0\ge(e(1-K^{-1}))^p\ge1$ for large $K$.
Also $M_0\le C_{\rm init}$ by the definition of $P$ and the bound on $u$.
\item We choose $C_*>2(C_{\rm init}+1)^{1/p}+2$.
Then $M_v\le M_0+1$ implies $H_v\le(C_*K/2)g$.
\item With $c_1$ and $C_{\rm init}$ fixed, we choose $D_0$ so that $c_1D_0>C_{\rm init}+3$.
\item Finally, $\mu(t)+E(t)\le2\beta(t)$, so \eqref{sum} allows us to take $r$ small enough to meet the preceding restrictions and ensure that
\begin{equation*}
 C\sum_{j=1}^N\big(\mu(t_j)+E(t_j)\big)<1/2
 \qquad\text{for every }N.
\end{equation*}
\end{enumerate}

\subsection{Solvability at each scale}\label{paths}
For fixed smooth $u$ we may take $N$ so large that
\begin{equation*}
 t_1^{1/4}\|d\ell\|_\infty+t_1^{3/4}\|H_\ell\|_\infty\le1.
\end{equation*}
At the first scale we take $w=u$, $t=t_1$ and
\begin{equation*}
 \ell^{(s)}=(1-s)\ell+s\ell_{t_1},\qquad 0\le s\le1.
\end{equation*}
The path starts at $u$, and the choice of $N$ gives
\begin{align*}
 \|\ell^{(s)}-\ell\|_\infty+\sqrt{t_1}\|d\ell^{(s)}\|_\infty+t_1\|H_{\ell^{(s)}}\|_\infty
 &\le s C\mu(t_1)+(1-s)t_1^{1/4}\\
 &\le (C+1)\mu(t_1).
\end{align*}
For $j\ge2$ we join adjacent equations along the path
\begin{equation*}
 t=(1+s)t_{j-1},\qquad w=(1-s)v_{j-2}+sv_{j-1},\qquad
 \log\det\nolimits_\C A_v=\ell_t+(v-w)/t.
\end{equation*}
At $s=0$ this is the equation for $v_{j-1}$.
At $s=1$ it is the equation for $v_j$.
Along this path $M^-=(1-s)M_{j-2}+sM_{j-1}$, so \eqref{decrease} and the monotonicity of $\mu$ and $E$ give inductively
\begin{align*}
 M_v&\le\max(M_{j-2},M_{j-1})+C\big(\mu(t_j)+E(t_j)\big)\\
 &\le M_0+C\sum_{i=1}^j\big(\mu(t_i)+E(t_i)\big)<M_0+1.
\end{align*}
On the first path the same estimate follows from $M^-=M_0$.
Thus $H_v\le (C_*K/2)g$, which strictly improves the temporary bound.

For each path we consider the set of parameters admitting a smooth solution with $A_v>0$ and $H_v<C_*Kg$.
Its initial point belongs to the set.
At a solution, the derivative of $v\mapsto\log\det\nolimits_\C A_v-\ell_t-(v-w)/t$ in the direction $\psi$ is $L\psi-t^{-1}\psi$.
For $0\le q\le1$ let $L_q=(1-q)\Delta_g^{\rm R}+qL-t^{-1}$.
Evaluating $L_q\psi$ at a maximum $x_+$ and a minimum $x_-$ of $\psi$ and applying the Schauder estimate, we obtain
\begin{align*}
 L_q \psi(x_+)&\le-t^{-1}\psi(x_+),&
 L_q \psi(x_-)&\ge-t^{-1}\psi(x_-),\\
 \|\psi\|_\infty&\le t\|L_q \psi\|_\infty,&
 \|\psi\|_{C^{2,\sigma}}&\le C\big(\|L_q \psi\|_{C^\sigma}+\|\psi\|_\infty\big).
\end{align*}
For a fixed solution the coefficients are smooth, and the ellipticity and Schauder constants are uniform in $q$.
The spectral theorem and elliptic regularity give the invertibility of $\Delta_g^{\rm R}-t^{-1}$.
The method of continuity therefore gives invertibility of $L-t^{-1}$ from $C^{2,\sigma}$ to $C^\sigma$ for $0<\sigma<1$.
The implicit function theorem and elliptic regularity give openness.

For closedness we fix the original smooth solution and $N$.
By \eqref{near}--\eqref{boot}, the eigenvalues along the path satisfy
\begin{align*}
 \gamma_i&\le C(1+C_*K+\sqrt P)\le CK,\\
 \det_\C A_v&\ge c,\qquad
 \gamma_i=\det_\C A_v\Big/\prod_{k\ne i}\gamma_k\ge c(CK)^{1-n}.
\end{align*}
The lower bound may tend to zero as $K\to\infty$.
In a local unitary frame, $A_v=\Theta_v(x)+\mathcal P_x(D^2v)$ with $\Theta_v(x)=\Id+\mathcal L_x(Dv)$, as in Section~\ref{sec:frozen-operator}.
For fixed $u$ and $N$, the gradient and covariant Hessian bounds in \eqref{boot} control $Dv$ and $D^2v$ in these coordinates.
Hence $\Theta_v$ is uniformly bounded and Lipschitz along the path.
The projections $\mathcal P_x$ are linear with smooth coefficients, so for every real symmetric matrix $N'$ we have
\begin{equation*}
 \|(\mathcal P_x-\mathcal P_y)(N')\|\le C|x-y|\,\|N'\|.
\end{equation*}
For $N'\ge0$ the Hermitian projection in this frame satisfies
\begin{equation*}
 \mathcal P_x(N')\ge0,\qquad
 \tr_\C \mathcal P_x(N')=\tfrac12\tr_\R(g^{-1}N'),\qquad
 c\|N'\|\le\|\mathcal P_x(N')\|\le C\|N'\|.
\end{equation*}

We apply the local estimate of Tosatti, Wang, Weinkove and Yang~\cite[Theorem~1.2]{TWWY}.
Identifying Hermitian matrices with their real symmetric representatives, we have
\begin{equation*}
 \log\det\nolimits_\C A_v=\tfrac12\log\det\nolimits_\R A_v,\qquad
 c(CK)^{1-n}\Id\le \Theta_v(x)+\mathcal P_x(D^2v)\le CK\Id.
\end{equation*}
The second relation is the range condition~\cite[(1.10)]{TWWY}.
Hypothesis~H1 of that theorem requires concavity and uniform ellipticity only on this compact convex interval of real symmetric matrices.
To define the operator on the whole space, we multiply $\tfrac12\log\det_\R$ by a smooth cutoff supported in a compact subset of the positive definite cone and equal to one near the interval, and extend the product by zero.

For $B$ in the interval and any real symmetric $P'$, we have
\begin{align*}
 \left.\frac{d}{ds}\right|_{s=0}\tfrac12\log\det\nolimits_\R(B+sP')
 &=\tfrac12\tr_\R(B^{-1}P'),\\
 \left.\frac{d^2}{ds^2}\right|_{s=0}\tfrac12\log\det\nolimits_\R(B+sP')
 &=-\tfrac12\tr_\R\big((B^{-1/2}P'B^{-1/2})^2\big)\le0.
\end{align*}
If $P'\ge0$, then
\begin{equation*}
 \frac{\tr_\R P'}{2CK}
 \le\tfrac12\tr_\R(B^{-1}P')
 \le\frac{(CK)^{n-1}}{2c}\tr_\R P'.
\end{equation*}
The operator is independent of $x$ and bounded on the interval.
This verifies H1, and the bounds for $\mathcal P_x$ and $\Theta_v$ verify H2 and H3, respectively.

Since $t\ge t_1>0$, \eqref{reg}, the bound for $\ell^{(s)}$ and \eqref{boot} give
\begin{align*}
 \|\dd(\ell_t+(v-w)/t)\|_\infty
 &\le\|\dd \ell_t\|_\infty+t_1^{-1}\big(\|\dd v\|_\infty+\|\dd w\|_\infty\big)\\
 &\le C\mu(T)/\sqrt{t_1}+4\sqrt P/t_1.
\end{align*}
By \eqref{near} and \eqref{eq:zero}, $\ell_t+(v-w)/t=\log f_v$ is also uniformly bounded.
We may thus take both input exponents in \cite[Theorem~1.2]{TWWY} equal to $1/2$.
A finite cover gives a $C^{2,\gamma}$ bound for some $\gamma>0$, uniform in the path parameter for fixed $u$ and $N$.

Along a convergent sequence of parameters, a subsequence of solutions converges in $C^{2,\gamma'}$ for $0<\gamma'<\gamma$.
The data vary continuously along the path, so the limit solves the equation at the limiting parameter and satisfies $A_v>0$ and $H_v\le C_*K g/2$.
Schauder estimates for the linearized equation and bootstrapping give smoothness.
This proves closedness.
The compactness constants do not enter \eqref{decrease}.

If $M_N>1/4$, the first line of \eqref{decrease} at $t=T$ gives
\begin{equation*}
 M_N+c_1D_0\le M_{N-1}+C\big(\mu(T)+E(T)\big)\le C_{\rm init}+2,
\end{equation*}
contrary to the choice of $D_0$.
We conclude that
\begin{equation}\label{ends}
 M_0\ge1,\qquad M_j\le C_{\rm init}+1,\qquad M_N=1/4.
\end{equation}

\section{The comparison of two consecutive solutions}\label{comparison}
Let $d_i=(M_i-M_{i+1})_+$ for $0\le i<N$.
We prove the estimate
\begin{equation}\label{iteration}
 d_j\le\tfrac12 d_{j-1}+C\beta(t_j),\qquad 1\le j<N.
\end{equation}
For a fixed $j$ in this range, let $v^-=v_{j-1}$, $v=v_j$, $v^+=v_{j+1}$ and $t=t_j$.
The equations at $t$ and $2t$ are
\begin{equation*}
 \log f_v=\ell_t+\frac{v-v^-}{t},\qquad
 \log f_{v^+}=\ell_{2t}+\frac{v^+-v}{2t},
\end{equation*}
where $\log f_\psi=\log\det\nolimits_{\C} A_\psi$ for a potential $\psi$ with $A_\psi>0$.
We apply Lemma~\ref{differential} to $v$ with $w=v^-$.
We suppress the argument $t$ in $\mu,E,\beta$ unless a different scale is indicated.

\subsection{The comparison on the tangent bundle}
We compare $v^+$ at $y=\exp_x z$ with the first Taylor polynomial of $v$ at $x$.
For $z\in T_xM$ of small norm let
\begin{equation*}
 B^0(x,z)=v^+(y)-v(x)-\dd v_x(z).
\end{equation*}
Let $\Pi_\xi$ denote Levi--Civita parallel transport from $x$ to $\exp_x\xi$ along the radial geodesic.
We use the coordinates
\begin{equation*}
 (x',z')=(\exp_x\xi,\Pi_\xi\zeta),\qquad
 \mathcal E(\xi,\zeta)=\exp_{x'}z'.
\end{equation*}
Derivatives in $(\xi,\zeta)$ are ordinary derivatives at $(0,z)$, and we identify tensors at $y$ with tensors at $x$ by $\Pi_z$.
For $X,U\in T_xM$ the corrected horizontal and vertical directions are
\begin{equation*}
 X^{\mathrm h}=(X,R_zX),\qquad U^{\mathrm v}=(0,U),\qquad
 R_z=-\tfrac12(\nabla_zJ)J.
\end{equation*}
With this choice of $R_z$, $\dd\mathcal E(X^{\mathrm h})$ agrees to first order in $z$ with the unitary transport of $X$ in Step~3.

In the frame diagonalizing $A_v(x)$, let $\mathcal X_i=\{X_i,JX_i\}$ and recall that $a_i=\gamma_i^{-1}$.
We lift the linearization $L$ of Section~\ref{local} to the tangent bundle by setting
\begin{equation*}
 \widetilde L\psi=\tfrac12\sum_i a_i\left(
 \sum_{X\in\mathcal X_i}D^2\psi[X^{\mathrm h},X^{\mathrm h}]
 +\dd\psi[(B_{X_i})^{\mathrm h}]\right).
\end{equation*}
We hold the directions fixed in each evaluation of $D^2\psi$.
In these normal coordinates $\widetilde L$ agrees with $L$ on functions of the base point alone.
We claim that for real unit vectors $X,U$,
\begin{align}
 \widetilde L B^0
 &\ge \log f_{v^+}(y)-\log f_v(x)-\dd(\log f_v)_x(z)\notag\\
 &\quad-C\F\big(K|z|^2+|z|\,|\dd v^+_y-\dd v_x|\big),\label{lift}\\
 D^2B^0[X^{\mathrm h},U^{\mathrm v}]&=(H_{v^+}(y)-H_v(x))(X,U)+O(K|z|),\label{mix}\\
 D^2B^0[U^{\mathrm v},U^{\mathrm v}]&=H_{v^+}(y)(U,U)+O(K|z|).\label{vert}
\end{align}

\medskip\noindent\textbf{Step 1. The differential of the exponential map.}
For arbitrary $X,U$ we vary the base point and the initial velocity by setting
\begin{equation*}
 \Gamma(a,s)=\exp_{\exp_x(aX)}\big(s\Pi_{aX}(z+aU)\big),
 \qquad Z=\partial_s\Gamma,\quad W=\partial_a\Gamma.
\end{equation*}
Since $\nabla_sZ=0$ and $\nabla_a Z=\nabla_s W$, the Jacobi equation~\cite[Chapter~10]{LeeR} and its initial conditions are
\begin{align*}
 0&=\nabla_a\nabla_s Z
   =\nabla_s^2W+\mathrm{Rm}(W,Z)Z,\\
 W(0,0)&=X,\qquad
 \nabla_sW(a,0)=\nabla_a\big(\Pi_{aX}(z+aU)\big)=\Pi_{aX}U.
\end{align*}
Along $a=0$ we use the parallel frame and suppress the first argument.
For $\mathcal R_s V=\Pi_{sz}^{-1}\mathrm{Rm}(\Pi_{sz}V,Z)Z$ we have $\|\mathcal R_s\|\le C|z|^2$.
Integrating twice gives
\begin{align*}
 W'(s)&=U-\int_0^s\mathcal R_qW(q)\,\dd q,\\
 W(s)&=X+sU-\int_0^s(s-q)\mathcal R_q W(q)\,\dd q,\\
 \|W\|_\infty&\le |X|+|U|+C|z|^2\|W\|_\infty\le2(|X|+|U|),\\
 \|W'-U\|_\infty&\le C|z|^2(|X|+|U|),\\
 \Pi_z^{-1}\dd\mathcal E(X,U)&=W(1)=X+U+O(|z|^2)(|X|+|U|).
\end{align*}
The norms are taken on $[0,1]$, with $|z|$ small enough that $C|z|^2\le1/2$.

\medskip\noindent\textbf{Step 2. The acceleration and the mixed derivatives.}
Let $S_z=(\nabla\dd\mathcal E)_{(0,z)}$, with the flat connection on the parameter space.
For $Y=\nabla_aW$ we have $Y(0,1)=S_z((X,U),(X,U))$.
The initial curve is a geodesic and $\nabla_s W(a,0)=\Pi_{aX}U$ is parallel along it, so at $a=s=0$ we have
\begin{align*}
 Y&=0,\qquad
 \nabla_sY=\nabla_a\nabla_sW-\mathrm{Rm}(W,Z)W
          =-\mathrm{Rm}(X,z)X.
\end{align*}
Commuting $\nabla_a$ past the two derivatives in the Jacobi equation gives
\begin{align*}
 \nabla_a\nabla_s^2 W
 &=\nabla_s^2Y+\nabla_s\big(\mathrm{Rm}(W,Z)W\big)
     +\mathrm{Rm}(W,Z)\nabla_sW,\\
 \nabla_a\big(\mathrm{Rm}(W,Z)Z\big)
 &=(\nabla_W\mathrm{Rm})(W,Z)Z+\mathrm{Rm}(Y,Z)Z\\
 &\quad+\mathrm{Rm}(W,\nabla_sW)Z+\mathrm{Rm}(W,Z)\nabla_sW.
\end{align*}
Since $\nabla_s Z=0$, the remaining derivative is
\begin{align*}
 \nabla_s\big(\mathrm{Rm}(W,Z)W\big)
 &=(\nabla_Z\mathrm{Rm})(W,Z)W+\mathrm{Rm}(\nabla_s W,Z)W\\
 &\quad+\mathrm{Rm}(W,Z)\nabla_sW.
\end{align*}
By the first Bianchi identity,
\begin{equation*}
 \mathrm{Rm}(\nabla_sW,Z)W+\mathrm{Rm}(W,\nabla_sW)Z
 =\mathrm{Rm}(W,Z)\nabla_sW.
\end{equation*}
Substituting this identity into the differentiated Jacobi equation gives
\begin{align*}
 \nabla_s^2Y+\mathrm{Rm}(Y,Z)Z
 &=-(\nabla_Z\mathrm{Rm})(W,Z)W-(\nabla_W\mathrm{Rm})(W,Z)Z\\
 &\quad-4\mathrm{Rm}(W,Z)\nabla_sW.
\end{align*}
In the parallel frame at $a=0$, the bounds on $\mathrm{Rm}$ and $\nabla\mathrm{Rm}$ give
\begin{align*}
 \|Y''\|_\infty
 &\le C|z|^2\big(\|Y\|_\infty+\|W\|_\infty^2\big)
     +C|z|\|W\|_\infty\|W'\|_\infty,\\
 \|Y\|_\infty
 &\le C|z||X|^2+\tfrac12\|Y''\|_\infty
 \le C|z|(|X|+|U|)^2+C|z|^2\|Y\|_\infty.
\end{align*}
For $C|z|^2\le1/2$ we can absorb the last term.
Both connections are torsion free, so $S_z$ is symmetric.
With the product norm on $T_xM\oplus T_xM$ we obtain
\begin{align*}
 |S_z(\eta,\eta)|&\le C|z|\,|\eta|^2,\\
 4S_z(\eta,\eta')&=S_z(\eta+\eta',\eta+\eta')-S_z(\eta-\eta',\eta-\eta'),\\
 4|S_z(\eta,\eta')|&\le C|z|\big(|\eta+\eta'|^2+|\eta-\eta'|^2\big)
 =4C|z|\quad (|\eta|=|\eta'|=1).
\end{align*}
It follows that $\|S_z\|\le C|z|$.
For $U=R_zX$ we have $\|W'\|_\infty\le C|z||X|$, so
\begin{align*}
 \|Y''\|_\infty&\le C|z|^2|X|^2,\\
 \Pi_z^{-1} S_z(X^{\mathrm h},X^{\mathrm h})
 &=-\mathrm{Rm}(X,z)X+\int_0^1(1-s)Y''(s)\,\dd s\\
 &=-\mathrm{Rm}(X,z)X+O(|z|^2)|X|^2.
\end{align*}

For unit vectors $X,U$, Step~1 gives
\begin{equation*}
 \Pi_z^{-1}\dd\mathcal E(X^{\mathrm h})=X+O(|z|),\qquad
 \Pi_z^{-1}\dd\mathcal E(U^{\mathrm v})=U+O(|z|^2).
\end{equation*}
Since $|H_{v^+}|\le CK$ and $|\dd v^+|\le2\sqrt P\le CK$ by \eqref{boot}, the chain rule gives
\begin{align*}
 D^2(v^+\circ\mathcal E)[X^{\mathrm h},U^{\mathrm v}]
 &=H_{v^+}(y)(\dd\mathcal E(X^{\mathrm h}),\dd\mathcal E(U^{\mathrm v}))
   +\dd v^+_y(S_z(X^{\mathrm h},U^{\mathrm v}))\\
 &=H_{v^+}(y)(X,U)+O(K|z|),\\
 D^2(v^+\circ\mathcal E)[U^{\mathrm v},U^{\mathrm v}]
 &=H_{v^+}(y)(\dd\mathcal E(U^{\mathrm v}),\dd\mathcal E(U^{\mathrm v}))
   +\dd v^+_y(S_z(U^{\mathrm v},U^{\mathrm v}))\\
 &=H_{v^+}(y)(U,U)+O(K|z|).
\end{align*}
The function $v(x')+\dd v_{x'}(z')$ is affine in $\zeta$, so its vertical second derivative vanishes.
Its mixed derivative is
\begin{align*}
 D^2\big(v(x')+\dd v_{x'}(z')\big)[X^{\mathrm h},U^{\mathrm v}]
 &=\left.\frac{\dd}{\dd a}\right|_{a=0}
    \dd v_{\exp_x(aX)}(\Pi_{aX}U)=H_v(x)(X,U).
\end{align*}
Subtracting gives \eqref{mix} and \eqref{vert}.

\medskip\noindent\textbf{Step 3. Unitary transport.}
Differentiating $J^2=-\Id$ and $J^*=-J$ yields
\begin{align*}
 (\nabla_XJ)J&=-J(\nabla_XJ),\qquad (\nabla_XJ)^*= -\nabla_XJ,\\
 \big((\nabla_XJ)J\big)^*&=J(\nabla_XJ)=-(\nabla_XJ)J,\\
 \big[\tfrac12(\nabla_XJ)J,J\big]
 &=-\tfrac12\nabla_XJ-\tfrac12J(\nabla_XJ)J=-\nabla_XJ.
\end{align*}
Thus $\widehat\nabla_X=\nabla_X+\frac12(\nabla_XJ)J=\nabla_X-R_X$ preserves $g$ and $J$.
Let $\widehat\Pi_{sz}$ denote its transport along $\gamma(s)=\exp_x(sz)$.
To compare the two transports, let $T(s)=\Pi_{sz}^{-1}\widehat\Pi_{sz}$.
Since $\nabla_s\widehat\Pi_{sz}=R_{\dot\gamma}\widehat\Pi_{sz}$ and $\nabla_s\dot\gamma=0$, we have
\begin{align*}
 -2\nabla_s R_{\dot\gamma}&=(\nabla^2_{\dot\gamma,\dot\gamma}J)J+(\nabla_{\dot\gamma}J)^2,\\
 T'(s)&=\Pi_{sz}^{-1}R_{\dot\gamma}\widehat\Pi_{sz},\qquad T(0)=\Id,\qquad T'(0)=R_z,\\
 T''(s)&=\Pi_{sz}^{-1}(R_{\dot\gamma}^2+\nabla_s R_{\dot\gamma})\widehat\Pi_{sz},\\
 |T''(s)|&\le C\big(\|\nabla^2J\|_\infty+\|\nabla J\|_\infty^2\big)|z|^2.
\end{align*}
Taylor's formula and Step~1 now give
\begin{align*}
 \Pi_z^{-1}\widehat\Pi_z&=\Id+R_z+\int_0^1(1-s)T''(s)\,\dd s
             =\Id+R_z+O(|z|^2),\\
 \Pi_z^{-1}\dd\mathcal E(X^{\mathrm h})&=X+R_zX+O(|z|^2)|X|,\\
 \dd\mathcal E(X^{\mathrm h})-\widehat\Pi_zX&=O(|z|^2)|X|,\qquad \widehat\Pi_zJ_x=J_y\widehat\Pi_z.
\end{align*}

\medskip\noindent\textbf{Step 4. The drift.}
We pull $A_\psi(y)$ back to $T_xM$ by unitary transport and take its trace with respect to $A_v(x)$.
More precisely, let
\begin{equation*}
 \mathcal A_\psi(z)=\widehat\Pi_z^*A_\psi(y)\widehat\Pi_z,\qquad
 \tau(C)=\tr_\C\big(A_v(x)^{-1}C\big).
\end{equation*}
By \eqref{eq:realprojection} and the chain rule,
\begin{align*}
 \tau(\mathcal A_\psi(z)-\Id)
 &=\tfrac12\sum_i a_i\Big(
 \sum_{X\in\mathcal X_i} H_\psi(y)(\widehat\Pi_zX,\widehat\Pi_zX)+\dd\psi_y(B_{\widehat\Pi_zX_i}(y))\Big),\\
 \widetilde L(\psi\circ\mathcal E)
 &=\tfrac12\sum_i a_i\sum_{X\in\mathcal X_i}
 H_\psi(y)(\dd\mathcal E(X^{\mathrm h}),\dd\mathcal E(X^{\mathrm h}))\\
 &\quad+\tfrac12\sum_i a_i\sum_{X\in\mathcal X_i}\dd\psi_y(S_z(X^{\mathrm h},X^{\mathrm h}))
 +\tfrac12\sum_i a_i\dd\psi_y(\dd\mathcal E((B_{X_i})^{\mathrm h}))\\
 &=\tau(\mathcal A_\psi(z)-\Id)+C_1(z)[\dd\psi_y]+C_2(z)[H_\psi(y)],
\end{align*}
where the two coefficients act on covectors $q$ and symmetric forms $H$ by
\begin{align*}
 C_1(z)[q]&=\tfrac12\sum_i a_i q\left(
 \sum_{X\in\mathcal X_i} S_z(X^{\mathrm h},X^{\mathrm h})+\dd\mathcal E((B_{X_i})^{\mathrm h})-B_{\widehat\Pi_zX_i}(y)\right),\\
 C_2(z)[H]&=\tfrac12\sum_i a_i\sum_{X\in\mathcal X_i}
 \left(H(\dd\mathcal E(X^{\mathrm h}),\dd\mathcal E(X^{\mathrm h}))-H(\widehat\Pi_zX,\widehat\Pi_zX)\right).
\end{align*}
By Step~3 the change in each argument of $H$ is $O(|z|^2)$, so $\|C_2(z)\|\le C\F|z|^2$.

For the first-order term, let $(\nabla_z\cB)_x(X)$ denote $(\nabla_z\cB^{\rm pol})_x(X,X)$.
Differentiating \eqref{eq:realprojection} with $X$ parallel gives
\begin{align*}
 (\nabla_z\cB)_x(X)
 &=(\nabla^2_{z,JX}J)X+(\nabla_{(\nabla_zJ)X}J)X\\
 &\quad-(\nabla^2_{z,X}J)JX-(\nabla_XJ)(\nabla_zJ)X.
\end{align*}
For unit $X$, expansion in the parallel frame gives
\begin{align*}
 \Pi_z^{-1}B_{\widehat\Pi_zX}(y)
 &=B_X+(\nabla_z\cB)_x(X)+2\cB_x^{\rm pol}(X,R_zX)+O(|z|^2),\\
 \Pi_z^{-1}\dd\mathcal E((B_X)^{\mathrm h})
 &=B_X+R_zB_X+O(|z|^2).
\end{align*}
The remainders are uniform by smoothness on a fixed compact disk bundle.
Identifying the fibers by $\Pi_z$, we cancel the constant terms and use Step~2 to obtain
\begin{align*}
 \dd_z C_1(0)[z][q]
 &=\tfrac12\sum_i a_i q\Big(
 -\sum_{X\in\mathcal X_i}\mathrm{Rm}(X,z)X+R_zB_{X_i}\\
 &\hspace{39mm}-(\nabla_z\cB)_x(X_i)-2\cB_x^{\rm pol}(X_i,R_zX_i)\Big),\\
 \|C_1(z)\|&\le C\F|z|,\qquad
 \|C_1(z)-\dd_z C_1(0)[z]\|\le C\F|z|^2.
\end{align*}
Here the coefficients in the parallel frame have $C^2$ norms in $z$ bounded by $C\F$.
Only the fixed geometry is differentiated, since the $a_i$ are frozen at $x$.

\medskip\noindent\textbf{Step 5. Subtraction of the linear terms.}
For a smooth function $b(\xi,\zeta)$ let
\begin{equation*}
 \mathcal T_1 b(\xi,\zeta)=b(\xi,0)+\dd_\zeta b(\xi,0)[\zeta].
\end{equation*}
We keep $x$, the frame, the $a_i$ and $B_{X_i}$ fixed as $\zeta$ varies.
With $X^{\mathrm h}=(X,R_\zeta X)$ and $R_\zeta=-\tfrac12(\nabla_\zeta J)J$, the two types of terms in $\widetilde L$ are
\begin{align*}
 D^2b[X^{\mathrm h},X^{\mathrm h}]
 &=D^2_{\xi\xi}b[X,X]+2D^2_{\xi\zeta}b[X,R_\zeta X]
    +D^2_{\zeta\zeta}b[R_\zeta X,R_\zeta X],\\
 \dd b[(B_{X_i})^{\mathrm h}]&=\dd_\xi b[B_{X_i}]+\dd_\zeta b[R_\zeta B_{X_i}].
\end{align*}
Each term has the form
\begin{equation*}
 c_m(\zeta)\partial_\xi^\alpha\partial_\zeta^\delta b,\qquad
 |\delta|=m,\qquad c_m(s\zeta)=s^m c_m(\zeta),\qquad m=0,1,2.
\end{equation*}
It sends an affine function of $\zeta$ to an affine function.
For the Taylor remainder, smoothness gives
\begin{align*}
 \partial_\xi^\alpha\partial_\zeta^\delta(b-\mathcal T_1 b)
 &=O(|\zeta|^{2-m}),\\
 c_m(\zeta)\partial_\xi^\alpha\partial_\zeta^\delta(b-\mathcal T_1 b)
 &=O(|\zeta|^2).
\end{align*}
Thus $\mathcal T_1\widetilde L b=\widetilde L\mathcal T_1 b$ at $\xi=0$.

Since $\widehat\Pi_z$ is unitary, $\log\det\nolimits_{\C}\mathcal A_v(z)=\log f_v(\exp_xz)$.
At the zero section we have
\begin{align*}
 \mathcal T_1(v\circ\mathcal E)&=v(x')+\dd v_{x'}(z'),\\
 C_1(0)&=0,\qquad C_2(0)=0,\qquad \dd_z C_2(0)=0,\\
 \tau(\dd_z\mathcal A_v(0)[z])
 &=\dd_z(\log\det\nolimits_{\C}\mathcal A_v)(0)[z]=\dd(\log f_v)_x(z).
\end{align*}
Applying $\mathcal T_1$ to the identity in Step~4 with $\psi=v$ and subtracting from the same identity with $\psi=v^+$ gives
\begin{align*}
 \widetilde L\mathcal T_1(v\circ\mathcal E)
 &=\tau(A_v(x)-\Id)+\dd(\log f_v)_x(z)+\dd_z C_1(0)[z][\dd v_x],\\
 \widetilde L B^0
 &=\tau(\mathcal A_{v^+}(z)-A_v(x))-\dd(\log f_v)_x(z)+\mathcal R,\\
 \mathcal R
 &=C_1(z)[\dd v^+_y-\dd v_x]
 +(C_1(z)-\dd_z C_1(0)[z])[\dd v_x]+C_2(z)[H_{v^+}(y)].
\end{align*}
By Step~4 and \eqref{boot},
\begin{align*}
 |\mathcal R|
 &\le C\F\big(|z|\,|\dd v^+_y-\dd v_x|+|z|^2(|\dd v_x|+|H_{v^+}(y)|)\big)\\
 &\le C\F\big(|z|\,|\dd v^+_y-\dd v_x|+K|z|^2\big).
\end{align*}
Finally, concavity of the logarithmic determinant gives
\begin{align*}
 \tau(\mathcal A_{v^+}(z)-A_v(x))
 &\ge\log\det\nolimits_{\C}\mathcal A_{v^+}(z)-\log\det\nolimits_{\C} A_v(x)\\
 &=\log f_{v^+}(y)-\log f_v(x).
\end{align*}
This proves \eqref{lift}.

\subsection{An interior maximum and a one-sided bound}
When $M_j=1/4$ we have $d_j=0$.
Assume $M_j>1/4$ and let
\begin{equation*}
 \rho=\left(\frac{t\mu}{K\beta}\right)^{1/2},\qquad
 K\beta\rho^2=t\mu,\qquad K\rho^2\le t,\qquad
 \frac{K\rho}{\sqrt P}=\sqrt{\frac{t\mu}{r\beta}}\le\beta.
\end{equation*}
The last inequality uses $\beta^3\ge t\mu/r$.
We have $E(2t)\le2E(t)$ since $\mu(2t)\le2\mu$.
For each $\psi\in\{v^-,v,v^+\}$, differentiation of the weight gives
\begin{equation*}
 |\dd\phi_\psi|\le(2\kappa/P)|H_\psi|\,|\dd\psi|+Ah_*|\dd\psi|
 \le C(K/\sqrt P+\sqrt P)\le C'K/\sqrt P.
\end{equation*}
Combining this with \eqref{near}--\eqref{boot}, we obtain, for $d_g(x,y')\le\rho$,
\begin{align}
 \|\psi-v\|_\infty&\le Ct\mu,\qquad
 \|\dd\psi-\dd v\|_\infty\le C\sqrt{Kt\mu},\qquad
 \|\dd\phi_\psi\|_\infty\le CK/\sqrt P,\notag\\
 |\phi_\psi(y')-\phi_v(x)|&\le C(E+t\mu+K\rho/\sqrt P)\le C\beta.\label{close}
\end{align}

Since $M_j=\max_M Y_v$, the function $m_v=M_j^{1/p}e^{-\phi_v}$ satisfies
\begin{equation*}
 \frac{\lambda_+}{K}=e^{-\phi_v}Y_v^{1/p}\le m_v,\qquad H_v\le K m_v g.
\end{equation*}
For a large constant $\Lambda$ we maximize $\Phi$ on $|z|\le\rho/\Lambda$, where
\begin{equation}\label{test}
 \begin{aligned}
 \Phi(x,z)&=Y_v(x)+\frac{\Lambda}{t}\left(B^0(x,z)-\frac K2\Psi(x,z)\right),\\
 \Psi(x,z)&=\big(m_v(x)+\Lambda^3\beta\big)|z|^2.
 \end{aligned}
\end{equation}
After fixing $\Lambda$ we take $r$ small so that $\Lambda^3\beta(T)\le1$.
Unsubscripted constants in this comparison are independent of $\Lambda$.

Along $\gamma(s)=\exp_x(sz)$, $0\le s\le1$, the bound \eqref{close} gives
\begin{equation*}
 H_v(\dot\gamma,\dot\gamma)\le K m_v(\gamma(s))|z|^2
 \le K\big(m_v(x)+C\beta\big)|z|^2.
\end{equation*}
Integrating twice and using $\|v^+-v\|_\infty\le Ct\mu$, we obtain
\begin{align*}
 B^0(x,z)
 &=(v^+-v)(y)+\int_0^1(1-s)H_v(\dot\gamma,\dot\gamma)\,\dd s\\
 &\le Ct\mu+\tfrac K2\big(m_v(x)+C\beta\big)|z|^2,\\
 B^0(x,z)-\tfrac K2\Psi(x,z)
 &\le Ct\mu-\tfrac K2(\Lambda^3-C)\beta |z|^2,\\
 B^0(x,0)&\ge-Ct\mu.
\end{align*}
On $|z|=\rho/\Lambda$ the subtracted term equals $(\Lambda^3-C)t\mu/(2\Lambda^2)$.
For large $\Lambda$ this exceeds $2Ct\mu$, so $\Phi(x,z)<\Phi(x,0)$ on the boundary.
Let $(x,z)$ be a maximizer and choose $x_0$ with $Y_v(x_0)=M_j$.
Comparing $\Phi(x,z)$ with $\Phi(x_0,0)$ gives
\begin{align*}
 M_j-C\Lambda\mu
 &\le\Phi(x_0,0)\le\Phi(x,z)\le Y_v(x)+C\Lambda\mu,\\
 Y_v(x)&\ge M_j-C'\Lambda\mu(T)\ge1/8
\end{align*}
once $C'\Lambda\mu(T)\le1/8$.
In particular, the largest eigenvalue $\lambda$ of $H_v(x)$ is positive.
Since $s^{1/p}$ has bounded derivative on $[1/8,C_{\rm init}+1]$, we have
\begin{align*}
 m_v(x)-\lambda/K
 &=e^{-\phi_v(x)}\big(M_j^{1/p}-Y_v(x)^{1/p}\big)
 \le C(M_j-Y_v(x)).
\end{align*}
Consequently
\begin{equation}\label{touch}
 0\le M_j-Y_v(x)\le C\Lambda\mu,\qquad Y_v(x)\ge1/8,\qquad
 0\le m_v(x)-\lambda/K\le C\Lambda\mu.
\end{equation}
At this maximum let $y=\exp_x z$.
Comparing $\Phi(x,z)$ with $\Phi(x,0)$ in the same fiber yields
\begin{equation*}
 v^+(y)-v^+(x)\ge\dd v_x(z)+\tfrac K2\big(m_v(x)+\Lambda^3\beta\big)|z|^2.
\end{equation*}
For the reverse estimate we replace $v^+$ at both endpoints by $v^-$.
Along the same geodesic, $M_{j-1}^{1/p}\le M_j^{1/p}+Cd_{j-1}$ and \eqref{close} give
\begin{align*}
 H_{v^-}(\dot\gamma,\dot\gamma)
 &\le K M_{j-1}^{1/p}e^{-\phi_{v^-}(\gamma(s))}|z|^2\\
 &\le K\big(m_v(x)+Cd_{j-1}+C\beta\big)|z|^2,\\
 v^+(y)-v^+(x)
 &\le v^-(y)-v^-(x)+2\|v^+-v^-\|_\infty\\
 &\le\dd v^-_x(z)+\tfrac K2\big(m_v(x)+Cd_{j-1}+C\beta\big)|z|^2+Ct\mu.
\end{align*}
It follows that
\begin{align}
 \frac{(\dd v_x-\dd v^-_x)(z)}{t}
 &\le C\mu+\frac{K|z|^2}{2t}\big(Cd_{j-1}+(C-\Lambda^3)\beta\big)
 \le C\mu+C\Lambda^{-2}d_{j-1}.\label{oneside}
\end{align}
Here $K|z|^2/t\le\mu/(\Lambda^2\beta)\le\Lambda^{-2}$.
In \eqref{lift} this derivative enters through $-\dd(\log f_v)_x(z)$, so the upper bound in \eqref{oneside} suffices.

\subsection{The horizontal estimate}
By \eqref{touch} we may replace $Y_v$ in \eqref{test} by the smooth lower support $\widetilde Y_v$ of Lemma~\ref{differential}.
We retain the notation $\Phi$ for the resulting function, which has a local maximum at the same point.
At $(0,z)$ in the coordinates $(\xi,\zeta)$ we therefore have
\begin{equation*}
 \dd\Phi=0,\qquad \QQ=-\frac{t}{\Lambda K}D^2\Phi\ge0.
\end{equation*}
For every unit vector $X$ we claim that
\begin{equation}\label{horizontal}
 -\frac{t}{\Lambda K}\widetilde L\Phi=\tfrac12\sum_i a_i\sum_{U\in\mathcal X_i}\QQ(U^{\mathrm h},U^{\mathrm h}),
 \qquad \QQ(X^{\mathrm h},X^{\mathrm h})\le \frac{Ct}{\Lambda}(-\widetilde L\Phi).
\end{equation}
The drift vanishes at the maximum, giving the identity.
For the inequality, $X\mapsto X^{\mathrm h}$ is linear at the contact point, and $a_i=\gamma_i^{-1}\ge c/K$ by \eqref{eq:realprojection} and \eqref{boot}.
Bounding the quadratic form $X\mapsto\QQ(X^{\mathrm h},X^{\mathrm h})$ by its trace gives
\begin{align*}
 \QQ(X^{\mathrm h},X^{\mathrm h})
 &\le\sum_i\sum_{U\in\mathcal X_i}\QQ(U^{\mathrm h},U^{\mathrm h})\\
 &\le C K\sum_i a_i\sum_{U\in\mathcal X_i}\QQ(U^{\mathrm h},U^{\mathrm h})
 \le \frac{Ct}{\Lambda}(-\widetilde L\Phi).
\end{align*}

Parallel transport preserves length, so in our coordinates the penalty in \eqref{test} is
\begin{equation*}
 \Psi(\exp_x\xi,\Pi_\xi\zeta)=\big(m_v(\exp_x\xi)+\Lambda^3\beta\big)|\zeta|^2.
\end{equation*}
At $(0,z)$ we have, for $|X|=1$,
\begin{align*}
 \dd(|\zeta|^2)[X^{\mathrm h}]&=2\langle z,R_zX\rangle=O(|z|^2),\\
 \widetilde L(|\zeta|^2)&=\sum_i a_i\big(|R_zX_i|^2+|R_zJX_i|^2
                  +\langle z,R_zB_{X_i}\rangle\big)=O(\F|z|^2).
\end{align*}
Since $\dd m_v=-m_v\,\dd\phi_v$, the cross term in the product rule satisfies
\begin{align*}
 \Big|\sum_i a_i\sum_{U\in\mathcal X_i}\dd m_v(U)\,\dd(|\zeta|^2)[U^{\mathrm h}]\Big|
 &\le C m_v |z|^2\sqrt{\F}\,|\partial\phi_v|_a\\
 &\le m_v |z|^2\big(|\partial\phi_v|_a^2+C\F\big).
\end{align*}
By \eqref{ends} we have $m_v+\Lambda^3\beta\le m_v+1\le(C_{\rm init}+1)^{1/p}+1$.
Using $Lm_v=m_v(-L\phi_v+|\partial\phi_v|_a^2)$ and \eqref{recip}, we obtain
\begin{align}
 \widetilde L\Psi
 &=|z|^2 Lm_v+(m_v+\Lambda^3\beta)\widetilde L(|\zeta|^2)\notag\\
 &\quad+\sum_i a_i\sum_{U\in\mathcal X_i}\dd m_v(U)\,\dd(|\zeta|^2)[U^{\mathrm h}]\notag\\
 &\le |z|^2m_v\big(-L\phi_v+2|\partial\phi_v|_a^2\big)+C\F|z|^2\notag\\
 &\le C|z|^2\big(1+\BB_v+(\mu+E)/t\big).\label{penalty}
\end{align}

We next estimate $\widetilde L B^0$ using \eqref{lift}.
Since $|z|\le\sqrt t$, \eqref{near} and the modulus of $\ell$ give
\begin{align*}
 |\log f_{v^+}(y)-\log f_v(x)|
 &\le C\mu(2t)+|\ell(y)-\ell(x)|+C\mu(t)\le C\mu.
\end{align*}
By \eqref{reg}, \eqref{close} and $|z|\le\rho/\Lambda$, we have
\begin{align*}
 \frac{\Lambda K}{t}|z|^2&\le\frac{\mu}{\Lambda\beta}\le\Lambda^{-1},\qquad
 |(\dd \ell_t)_x(z)|\le C\mu |z|/\sqrt t\le C\mu,\\
 |\dd v^+_y-\dd v_x|&\le\|H_{v^+}\|_\infty|z|+|\dd v^+_x-\dd v_x|
 \le CK|z|+C\sqrt{Kt\mu}.
\end{align*}
Substituting the equation at scale $t$ and using \eqref{oneside}, we obtain
\begin{align*}
 \dd(\log f_v)_x(z)
 &=(\dd \ell_t)_x(z)+\frac{(\dd v_x-\dd v^-_x)(z)}{t}
 \le C\mu+C\Lambda^{-2}d_{j-1},\\
 \log f_{v^+}(y)-\log f_v(x)-\dd(\log f_v)_x(z)
 &\ge-C\mu-C\Lambda^{-2}d_{j-1}.
\end{align*}
For the geometric error, $K|z|^2\le t/\Lambda^2$ yields
\begin{align*}
 K|z|^2+|z|\,|\dd v^+_y-\dd v_x|
 &\le C(K|z|^2+|z|\sqrt{Kt\mu})\\
 &\le Ct(\Lambda^{-2}+\Lambda^{-1}\sqrt\mu).
\end{align*}

At this step $M^-=M_{j-1}$ in \eqref{diff}.
By \eqref{touch} we have $Y_v(x)\ge1/8$ and
\begin{equation*}
 M_{j-1}-Y_v(x)\le d_{j-1}+M_j-Y_v(x)\le d_{j-1}+C\Lambda\mu.
\end{equation*}
Substituting \eqref{diff}, \eqref{lift} and \eqref{penalty} into the expression for $-\widetilde L\Phi$, we find
\begin{align*}
 0\le-\widetilde L\Phi
 &=-L\widetilde Y_v-\frac{\Lambda}{t}\widetilde L B^0+\frac{\Lambda K}{2t}\widetilde L\Psi\\
 &\le -c'\BB_v+\frac{d_{j-1}+C_\Lambda\beta}{t}
 +\frac{C\Lambda}{t}(\mu+\Lambda^{-2}d_{j-1})\\
 &\quad+C(\Lambda^{-1}+\sqrt\mu)\F
      +C\Lambda^{-1}(1+\BB_v+(\mu+E)/t)\\
 &\le (-c'+C/\Lambda+C\sqrt\mu)\BB_v+
     t^{-1}\big((1+C/\Lambda)d_{j-1}+C_\Lambda\beta\big).
\end{align*}
Here $c'>0$ comes from the lower bound on $Y_v$, and we used $\F\le\BB_v$, $t\le\mu\le\beta$ and $E\le\beta$.
We first require $C/\Lambda\le c'/4$ and then $C\sqrt{\mu(T)}\le c'/4$.
The term with $\BB_v$ is now nonpositive.
It follows from \eqref{horizontal} that
\begin{align*}
 \QQ(X^{\mathrm h},X^{\mathrm h})
 &\le\frac{Ct}{\Lambda}(-\widetilde L\Phi)\\
 &\le\frac{C}{\Lambda}\big((1+C/\Lambda)d_{j-1}+C_\Lambda\beta\big).
\end{align*}
Thus every unit vector $X$ satisfies
\begin{equation}\label{hor}
 0\le\QQ(X^{\mathrm h},X^{\mathrm h})\le \frac C\Lambda d_{j-1}+C_\Lambda\beta.
\end{equation}

\subsection{The mixed variation in a top eigendirection}
At the maximum point $(x,z)$ in \eqref{test}, let $V$ be a unit eigenvector of $H_v(x)$ for $\lambda$.
We use $V$ also for its parallel translate to $y=\exp_xz$.
The quantity to estimate is the drop in the second derivative along $V$,
\begin{equation*}
 \Delta_V=\frac{H_v(x)(V,V)-H_{v^+}(y)(V,V)}{K}
          =\frac{\lambda-H_{v^+}(y)(V,V)}{K}.
\end{equation*}
We evaluate the nonnegative form $\QQ=-tD^2\Phi/(\Lambda K)$ on the two directions
\begin{equation*}
 V^{\mathrm h}=(V,R_zV),\qquad V^{\mathrm v}=(0,V).
\end{equation*}

Differentiating $\Psi$ at $(0,z)$ and using $R_z^*=-R_z$ and $\dd m_v=-m_v\,\dd\phi_v$, we obtain
\begin{align*}
 \tfrac12 D^2\Psi[V^{\mathrm h},V^{\mathrm v}]
 &=V(m_v)\langle z,V\rangle+(m_v+\Lambda^3\beta)\langle R_zV,V\rangle\\
 &=-m_v\,\dd\phi_v(V)\langle z,V\rangle,\\
 \big|m_v\,\dd\phi_v(V)\langle z,V\rangle\big|
 &\le CK|z|/\sqrt P\le C\beta,\\
 \tfrac12 D^2\Psi[V^{\mathrm v},V^{\mathrm v}]&=m_v(x)+\Lambda^3\beta.
\end{align*}
The mixed and vertical second derivatives of $\widetilde Y_v$ vanish since it depends only on $x$.
By \eqref{mix}--\eqref{vert} and $|z|\le\rho\le\beta\sqrt P/K\le\beta$,
\begin{align*}
 \QQ(V^{\mathrm h},V^{\mathrm v})
 &=-K^{-1}D^2B^0[V^{\mathrm h},V^{\mathrm v}]
    +\tfrac12D^2\Psi[V^{\mathrm h},V^{\mathrm v}]\\
 &=\Delta_V+O(|z|)+O(\beta)=\Delta_V+O(\beta),\\
 \QQ(V^{\mathrm v},V^{\mathrm v})
 &=-K^{-1}D^2B^0[V^{\mathrm v},V^{\mathrm v}]+m_v(x)+\Lambda^3\beta\\
 &=-K^{-1}H_{v^+}(y)(V,V)+m_v(x)+\Lambda^3\beta+O(|z|)\\
 &=\Delta_V+m_v(x)+\Lambda^3\beta-\lambda/K+O(|z|).
\end{align*}
By \eqref{touch} and $\mu\le\beta$,
\begin{align*}
 m_v(x)+\Lambda^3\beta-\lambda/K
 &=\big(m_v(x)-\lambda/K\big)+\Lambda^3\beta\\
 &\le C\Lambda\mu+\Lambda^3\beta\le C_\Lambda\beta,\\
 \QQ(V^{\mathrm v},V^{\mathrm v})&\le\Delta_V+C_\Lambda\beta.
\end{align*}
Since $\Delta_V$ has coefficient one in both variations, testing $\QQ$ on $V^{\mathrm h}-V^{\mathrm v}$ gives
\begin{align}
 0&\le\QQ(V^{\mathrm h}-V^{\mathrm v},V^{\mathrm h}-V^{\mathrm v})\notag\\
  &=\QQ(V^{\mathrm h},V^{\mathrm h})-2\QQ(V^{\mathrm h},V^{\mathrm v})+\QQ(V^{\mathrm v},V^{\mathrm v})\notag\\
  &\le\QQ(V^{\mathrm h},V^{\mathrm h})-2\Delta_V+\Delta_V+C_\Lambda\beta\notag\\
  &=\QQ(V^{\mathrm h},V^{\mathrm h})-\Delta_V+C_\Lambda\beta.\label{linear}
\end{align}
Combining \eqref{hor} and \eqref{linear}, we conclude that
\begin{equation*}
 (\Delta_V)_+\le\frac C\Lambda d_{j-1}+C_\Lambda\beta.
\end{equation*}

To compare the weighted maxima, let $s=\lambda/K$ and $s'=H_{v^+}(y)(V,V)/K$, so that $s-s'=\Delta_V$.
The upper Hessian bounds give $s_+,s'_+\le C_*$, and both weights $\phi_v(x),\phi_{v^+}(y)$ are at most $4+h_*$.
Since $p$ is an integer and $M_{j+1}\ge Y_{v^+}(y)\ge e^{p\phi_{v^+}(y)}(s'_+)^p$, we have
\begin{align*}
 (s_+)^p-(s'_+)^p
 &=(s_+-s'_+)\sum_{a=0}^{p-1}(s_+)^a(s'_+)^{p-1-a}
 \le pC_*^{p-1}(s-s')_+,\\
 e^{p\phi_v(x)}-e^{p\phi_{v^+}(y)}&\le p e^{p(4+h_*)}|\phi_v(x)-\phi_{v^+}(y)|,\\
 Y_v(x)-M_{j+1}
 &\le e^{p\phi_v(x)}\big((s_+)^p-(s'_+)^p\big)\\
 &\quad+(s'_+)^p\big(e^{p\phi_v(x)}-e^{p\phi_{v^+}(y)}\big)\\
 &\le p e^{p(4+h_*)}\big(C_*^{p-1}(\Delta_V)_++C_*^p|\phi_v(x)-\phi_{v^+}(y)|\big).
\end{align*}
Consequently \eqref{close} and \eqref{touch} imply
\begin{align*}
 d_j
 &\le M_j-Y_v(x)+(Y_v(x)-M_{j+1})_+\\
 &\le C\Lambda\mu+C\big((\Delta_V)_++|\phi_v(x)-\phi_{v^+}(y)|\big)
 \le (C/\Lambda)d_{j-1}+C_\Lambda\beta.
\end{align*}
All lower bounds on $\Lambda$ are independent of $r$.
We fix $\Lambda$ large enough for the boundary comparison, the absorption above and $C/\Lambda\le1/2$.
With $\Lambda$ fixed, we decrease $r$ so that
\begin{equation*}
 \Lambda^3\beta(T)\le1,\qquad C'\Lambda\mu(T)\le1/8,\qquad
 C\sqrt{\mu(T)}\le c'/4.
\end{equation*}
This proves \eqref{iteration} uniformly in $N$ and in the original smooth solution.

\subsection{The two limits}
\begin{proof}[Proof of Proposition~\ref{smooth}]
\textbf{Step 1. Summing the losses.}
For $N\ge2$ let $D_N=\sum_{j=0}^{N-1}d_j$.
By \eqref{iteration} and \eqref{ends},
\begin{align}
 D_N-d_0&\le \tfrac12(D_N-d_{N-1})+C\sum_{j=1}^{N-1}\beta(t_j),\notag\\
 \tfrac34&\le M_0-M_N=\sum_{j=0}^{N-1}(M_j-M_{j+1})
 \le D_N\le2d_0+2C\sum_{j=1}^{N}\beta(t_j).\label{finish}
\end{align}

\medskip\noindent\textbf{Step 2. The first loss for a fixed solution.}
We fix the smooth solution $u$, hence $K,P,r$, and let $N\to\infty$.
Then $t_1\to0$ and $v_1\to u$ in $C^1$ by \eqref{near}--\eqref{boot}.
If $d_0\ge\delta>0$ on a subsequence, then $H_{v_1}\le K(M_0-\delta)^{1/p}e^{-\phi_{v_1}}g$.
The right side converges uniformly.
For a smooth local vector field $X$ and a nonnegative test function $\zeta$ compactly supported in its domain, integration by parts gives
\begin{align*}
 \int_M\zeta H_{v_1}(X,X)\,dV
 &=\int_M\zeta\big(X(dv_1(X))-dv_1(\nabla_X X)\big)\,dV\\
 &=-\int_M\big(\operatorname{div}(\zeta X)\,dv_1(X)
                   +\zeta\,dv_1(\nabla_X X)\big)\,dV\\
 &\longrightarrow\int_M\zeta H_u(X,X)\,dV.
\end{align*}
Thus for every such $\zeta$ we have
\begin{align*}
 \int_M\zeta H_u(X,X)\,dV
 &\le K(M_0-\delta)^{1/p}\int_M\zeta e^{-\phi_u}|X|^2\,dV,\\
 H_u(X,X)&\le K(M_0-\delta)^{1/p}e^{-\phi_u}|X|^2.
\end{align*}
The second inequality holds pointwise by continuity.
At a maximum of $Y_u$ we have $Y_u=M_0$ by \eqref{ends}.
Evaluating the last inequality on a unit top eigenvector gives $M_0\le M_0-\delta$.
Hence $d_0\to0$.

\medskip\noindent\textbf{Step 3. The uniform estimate.}
Now let $r\to0$ along the original sequence.
The uniform upper bound in \eqref{sum} tends to zero, contradicting \eqref{finish}.
This bounds $K$, hence $\|u\|_{C^2}$ by \eqref{interp}.
For constants $c,C_1$ depending only on the prescribed data we obtain
\begin{align*}
 A_u(X,X)&\le1+\|H_u\|_\infty+C\|\dd u\|_\infty
      \le C_1\qquad (|X|=1),\\
 \tr_\chi\omega_u&\le C_1\tr_\chi\omega_g,\qquad
 c\le e^\ell=\prod_{i=1}^n\gamma_i\le C_1^{n-1}\gamma_j\qquad(1\le j\le n).
\end{align*}
Taking $\kappa_0=\min\{1/2,C_1^{-1},cC_1^{1-n}\}$ gives
\begin{equation}\label{eq:ellipticity}
 \kappa_0\Id\le A_u\le\kappa_0^{-1}\Id.
\end{equation}
By equivalence of the fixed metrics this proves \eqref{eq:bound} and \eqref{eq:metric} for smooth solutions.
\end{proof}

\begin{remark}[Comparison for a single potential]\label{rem:displacements}
A two-point comparison gives a gradient bound under \eqref{eq:dini}.
For the real Hessian one can instead compare a single potential $u$ at several points, following the three-point argument of Hung, Liu and Trudinger~\cite[Sections~2--3]{HLT}.
The cancellation comes from choosing displacements $h_\tau\in T_xM$ with $\mathbb E h_\tau=0$.
For $\gamma_\tau(s)=\exp_x(sh_\tau)$ we have $\mathbb E[\dd u_x(h_\tau)]=0$, so
\begin{align*}
 \mathbb E[u(\gamma_\tau(1))]-u(x)
 &=\mathbb E\big[u(\gamma_\tau(1))-u(x)-\dd u_x(h_\tau)\big]\\
 &=\mathbb E\int_0^1(1-s)H_u(\dot\gamma_\tau(s),\dot\gamma_\tau(s))\,\dd s.
\end{align*}
At a maximum of the quotient of this increment by a weighted displacement cost, mixed variations of $x$ and $h$ control the mean square oscillation of $D^2(u\circ\exp_x)(h_\tau)$.
This argument gives a real Hessian bound when $\int_0^{r_0}\sqrt{\Omega(s)}\,\dd s/s<\infty$.
Comparing consecutive solutions as in \eqref{iteration} allows us to sum the losses under \eqref{eq:dini} alone.
\end{remark}

\section{A prescribed trace bound and the Dini condition}\label{sec:example}

\subsection{The frozen operator}\label{sec:frozen-operator}

A bound on the complex trace and a positive lower bound on the density give uniform ellipticity.
We use Wang's method of quadratic approximation~\cite[Section~3.1]{Wang} to estimate the real Hessian under the Dini condition.
For a local estimate in $\C^n$ with positive Dini continuous density and locally bounded Laplacian, see~\cite[Lemma~6.3]{HS}.

We fix a nonempty family of solutions as in Theorem~\ref{thm:trace}(1), with $\Omega$ Dini.
In particular, $T_0>0$.
Since $H_x=\nabla^2\varphi(x)$ is symmetric,
\begin{align*}
 M_2(\varphi)&:=\|\nabla^2\varphi\|_\infty
     =\sup_{x\in M,\,|X|_g=1}|H_x(X,X)|,\\
 \|H_x\|&\le |H_x|_{\HS}\le\sqrt{2n}\,\|H_x\|.
\end{align*}
The constants below may depend on the background geometry, $K_F,r_0,\Omega,T_0$ and the fixed charts.

\medskip\noindent\textbf{The spectral bounds.}
Let $\gamma_j$ be the eigenvalues of $\omega_\varphi$ relative to $\omega_g$.
The trace bound, \eqref{eq:wedge-trace} and \eqref{eq:zero} give
\begin{align*}
 0<\omega_\varphi&\le(\tr_\chi\omega_\varphi)\chi\le T_0\chi,\\
 0<\gamma_j&\le\tr_g\omega_\varphi\le T_0\sup_M\tr_g\chi=:U,\\
 c_0&\le f_\varphi=\gamma_j\prod_{k\ne j}\gamma_k
       \le\gamma_j U^{n-1},\qquad c_0U^{1-n}\le\gamma_j\le U.
\end{align*}
Thus, if $\kappa=\min\{1/2,U^{-1},c_0U^{1-n}\}$, we have in every unitary frame
\begin{equation*}
 A_\varphi(x)\in\mathcal K
 :=\{T\in\C^{n\times n}\colon T=T^*,\ \kappa\Id\le T\le\kappa^{-1}\Id\}.
\end{equation*}

The trace bound also controls the gradient.
By \eqref{eq:trace-drift},
\begin{align*}
 \Delta_g^{\rm R}\varphi+2d\varphi(Z_0)
 &=2(\tr_g\omega_\varphi-n),\\
 \|\Delta_g^{\rm R}\varphi+2d\varphi(Z_0)\|_\infty&\le 2(n+U).
\end{align*}
The operator on the left is uniformly elliptic with fixed smooth coefficients.
Taking $p=4n>2n$, we apply the interior $W^{2,p}$ estimate~\cite[Theorem~9.11]{GT} on a finite cover and use \eqref{eq:zero} and Sobolev embedding to obtain
\begin{align*}
 \|d\varphi\|_\infty
 &\le C\|\varphi\|_{W^{2,p}(M,g)}\\
 &\le C\big(\|\Delta_g^{\rm R}\varphi+2d\varphi(Z_0)\|_{L^p(M,g)}
                +\|\varphi\|_{L^p(M,g)}\big)\\
 &\le C\operatorname{Vol}_g(M)^{1/p}\big(2(n+U)+C_0\big).
\end{align*}
Thus the gradient bound depends only on the background geometry, $K_F$ and $T_0$.

\medskip\noindent\textbf{The coordinate bounds.}
We choose finitely many pairs of coordinate balls $V\Subset V'$ such that the smaller balls cover $M$.
A smooth $g$-unitary frame near each $\overline{V'}$ allows us to compare matrices at different points of $V'$.
For matrices, $\|\cdot\|$ denotes the operator norm, Euclidean in coordinates and Hermitian in the chosen frame.
We choose the constants uniformly over the cover.
\begin{enumerate}
\item We choose $c_g>1$ so that $c_g^{-2}\Id\le g^{-1}\le c_g^2\Id$ on every $\overline{V'}$.
\item We then choose $0<s_*\le\min\{1,r_0/c_g\}$ so that $\overline B_{s_*}(x_0)\subset V'$ for every $x_0\in V$.
\item By the gradient bound above, we may fix $G$ such that $\|D\varphi\|_\infty\le c_g\|d\varphi\|_\infty\le G$ on every $V'$.
\end{enumerate}
In coordinates the covariant Hessian satisfies
\begin{align*}
 H_x(X,X)&=D^2\varphi(x)(X,X)-D\varphi(x)\Gamma_x(X,X),\\
 \Gamma_x(X,X)^k&=\Gamma^k_{ij}(x)X^iX^j.
\end{align*}
Substituting in \eqref{eq:realprojection}, we obtain
\begin{align*}
 2\mathcal P_x(N)(X,X)&=N(X,X)+N(JX,JX),\\
 2\mathcal L_x(\zeta)(X,X)
 &=\zeta\big(\cB_x(X)-\Gamma_x(X,X)-\Gamma_x(JX,JX)\big),\\
 \Theta_\varphi(x)&=\Id+\mathcal L_x(D\varphi(x)),\\
 A_\varphi(x)&=\Theta_\varphi(x)+\mathcal P_x(D^2\varphi(x)).
\end{align*}
Here $N$ is a real symmetric form and $\zeta$ is a covector.
The Hermitian forms are expressed in the chosen frame.
The Hessian enters the estimate when we differentiate $\Theta_\varphi$.
For a Euclidean unit vector $v$, we have
\begin{align*}
 \|D^2\varphi\|_\infty
 &\le c_g^2 M_2(\varphi)+G\|\Gamma\|_\infty,\qquad
 \|\Theta_\varphi-\Id\|_\infty\le G\|\mathcal L\|_\infty,\\
 D_v\Theta_\varphi
 &=(D_v\mathcal L)(D\varphi)+\mathcal L(D^2\varphi(v,\cdot)),\\
 \|D_v\Theta_\varphi\|_\infty
 &\le G\|D\mathcal L\|_\infty+
 \|\mathcal L\|_\infty\big(c_g^2 M_2(\varphi)+G\|\Gamma\|_\infty\big).
\end{align*}
Since the coefficients are smooth, we can choose $B\ge1$ uniformly over the cover so that
\begin{align*}
 \max\{\|\Theta_\varphi-\Id\|_\infty,\|D\mathcal P\|_\infty,
         c_g\|dG_0\|_\infty\}&\le B,\\
 \max\{\|D^2\varphi\|_\infty,\|D\Theta_\varphi\|_\infty\}
 &\le B(1+M_2(\varphi)).
\end{align*}

\begin{lemma}\label{lem:frozen-operator}
For each solution $\varphi$ in the family and each $x\in V'$ there is a concave Lipschitz operator $\mathcal F_x$ on the real symmetric matrices with $\mathcal F_x(D^2\varphi(x))=\log f_\varphi(x)$.
For $N\ge0$ and arbitrary $P$, we have
\begin{equation}\label{eq:freeze-ell}
 \lambda_0\tr_\R N\le\mathcal F_x(P+N)-\mathcal F_x(P)
                   \le\Lambda_0\tr_\R N,\qquad
 \lambda_0=\frac{\kappa}{2c_g^2},\quad \Lambda_0=\frac{c_g^2}{2\kappa}.
\end{equation}
In coordinates centered at $x_0\in V$, put $\mathcal F_0=\mathcal F_{x_0}$ and $\ell_0=\log f_\varphi(x_0)$.
There is a uniform constant $C_{\rm fr}$ such that, for $0<s\le s_*$,
\begin{equation}\label{eq:frozen}
 \sup_{B_s}|\mathcal F_0(D^2\varphi)-\ell_0|
 \le C_{\rm fr}\big[\Omega(c_gs)+(1+M_2(\varphi))s\big].
\end{equation}
\end{lemma}

\begin{proof}
\textbf{Step 1. Extension by supporting planes.}
We extend $\log\det_\C$ from $\mathcal K$ to all Hermitian matrices by taking the minimum of its tangent planes at $T\in\mathcal K$.
Composing with the coordinate formula for $A_\varphi$, we obtain
\begin{align*}
 q_T(A)&=\log\det\nolimits_\C T+\tr_\C[T^{-1}(A-T)],\\
 \mathcal E(A)&=\min_{T\in\mathcal K}q_T(A),\\
 \mathcal F_x(P)&=\mathcal E\big(\Theta_\varphi(x)+\mathcal P_x(P)\big).
\end{align*}
Compactness and continuity ensure that the minimum is attained.
For Hermitian matrices $A,D$ and $0\le t\le1$, we have
\begin{align*}
 q_T(tA+(1-t)D)
 &=tq_T(A)+(1-t)q_T(D)\ge t\mathcal E(A)+(1-t)\mathcal E(D).
\end{align*}
Minimizing proves the concavity of $\mathcal E$ and hence of $\mathcal F_x$.
For $A\in\mathcal K$, the supporting inequality in Section~\ref{sec:projection} gives
\begin{align*}
 \log\det\nolimits_\C A&\le\min_T q_T(A)\le q_A(A)=\log\det\nolimits_\C A,\\
 \mathcal F_x(D^2\varphi(x))&=\mathcal E(A_\varphi(x))
   =\log\det\nolimits_\C A_\varphi(x)=\log f_\varphi(x).
\end{align*}

\medskip\noindent\textbf{Step 2. Uniform ellipticity.}
For $N\ge0$, we compare its trace with that of $R=\mathcal P_x(N)$.
In the frame $X_j,JX_j$, we have
\begin{align*}
 R(X,X)&=\tfrac12[N(X,X)+N(JX,JX)]\ge0,\\
 \tr_\C R
 &=\tfrac12\sum_j[N(X_j,X_j)+N(JX_j,JX_j)]
   =\tfrac12\tr_\R(N^{1/2}g^{-1}N^{1/2}),\\
 c_g^{-2}N&\le N^{1/2}g^{-1}N^{1/2}\le c_g^2 N,\\
 \frac{1}{2c_g^2}\tr_\R N&\le\tr_\C R\le\frac{c_g^2}{2}\tr_\R N.
\end{align*}
Since $\kappa\Id\le T^{-1}\le\kappa^{-1}\Id$, we obtain
\begin{align*}
 \kappa R&\le R^{1/2}T^{-1}R^{1/2}\le\kappa^{-1}R,\\
 q_T(A+R)-q_T(A)&=\tr_\C(T^{-1}R)=\tr_\C(R^{1/2}T^{-1}R^{1/2}),\\
 q_T(A)+\frac{\kappa}{2c_g^2}\tr_\R N
 &\le q_T(A+R)\le q_T(A)+\frac{c_g^2}{2\kappa}\tr_\R N.
\end{align*}
These bounds hold for every supporting plane.
For $A=\Theta_\varphi(x)+\mathcal P_x(P)$, minimization gives \eqref{eq:freeze-ell} in the form
\begin{align*}
 \mathcal F_x(P)+\lambda_0\tr_\R N
 &=\min_T\big(q_T(A)+\lambda_0\tr_\R N\big)
 \le\min_T q_T(A+R)=\mathcal F_x(P+N)\\
 &\le\min_T\big(q_T(A)+\Lambda_0\tr_\R N\big)
 =\mathcal F_x(P)+\Lambda_0\tr_\R N.
\end{align*}
For the Lipschitz estimate we express a symmetric increment $D$ as the difference $D_+-D_-$ of its positive and negative parts.
The common base point $P'=P-D_-$ gives $P+D=P'+D_+$ and $P=P'+D_-$.
Consequently,
\begin{align*}
 |\mathcal F_x(P+D)-\mathcal F_x(P)|
 &\le\sum_{\sigma=\pm}\big[\mathcal F_x(P'+D_\sigma)-\mathcal F_x(P')\big]\\
 &\le\Lambda_0\tr_\R(D_++D_-)\le2n\Lambda_0\|D\|.
\end{align*}

\medskip\noindent\textbf{Step 3. The error from freezing the coefficients.}
We first estimate the Lipschitz constant of $\mathcal E$.
Let $T_A,T_D$ attain the minima for Hermitian $A,D$, respectively.
Then
\begin{align*}
 q_{T_A}(A)-q_{T_A}(D)
 &\le\mathcal E(A)-\mathcal E(D)\le q_{T_D}(A)-q_{T_D}(D),\\
 |q_T(A)-q_T(D)|&=|\tr_\C(T^{-1}(A-D))|
 \le n\|T^{-1}\|\|A-D\|\le n\kappa^{-1}\|A-D\|,\\
 |\mathcal E(A)-\mathcal E(D)|
 &\le\max_T|q_T(A)-q_T(D)|\le n\kappa^{-1}\|A-D\|,\\
 |\mathcal F_x(0)|&=|\mathcal E(\Theta_\varphi(x))-\mathcal E(\Id)|
 \le n\kappa^{-1}\|\Theta_\varphi(x)-\Id\|.
\end{align*}
Here $\mathcal E(\Id)=\log\det\nolimits_\C\Id=0$ since $\Id\in\mathcal K$.
For $Z=\Theta_\varphi,\mathcal P$ and $x,y\in V'$, integration along the segment joining the two points gives
\begin{align*}
 Z(x)-Z(y)&=\int_0^1 DZ(y+t(x-y))[x-y]\,dt,\\
 \|Z(x)-Z(y)\|&\le\|DZ\|_\infty|x-y|.
\end{align*}
By the coordinate bounds, for every real symmetric $N$ we have
\begin{align*}
 |\mathcal F_x(N)-\mathcal F_y(N)|
 &\le n\kappa^{-1}\big(\|\Theta_\varphi(x)-\Theta_\varphi(y)\|
                   +\|\mathcal P_x-\mathcal P_y\|\|N\|\big)\\
 &\le n\kappa^{-1}B\big(1+M_2(\varphi)+\|N\|\big)|x-y|.
\end{align*}
For $x\in B_s(x_0)$, we bound the distance by the length of the coordinate segment.
Combining the preceding estimate with \eqref{eq:fmod} gives
\begin{align*}
 d_g(x,x_0)&\le c_g|x-x_0|\le c_gs\le r_0,\\
 |\log f_\varphi(x)-\ell_0|
 &\le\Omega(c_gs)+c_g\|dG_0\|_\infty s\le\Omega(c_gs)+Bs,\\
 |(\mathcal F_0-\mathcal F_x)(D^2\varphi(x))|
 &\le n\kappa^{-1}B\big(1+M_2(\varphi)+B(1+M_2(\varphi))\big)s\\
 &=n\kappa^{-1}(B+B^2)(1+M_2(\varphi))s,\\
 |\mathcal F_0(D^2\varphi(x))-\ell_0|
 &\le |(\mathcal F_0-\mathcal F_x)(D^2\varphi(x))|
             +|\log f_\varphi(x)-\ell_0|\\
 &\le\Omega(c_gs)+Bs+n\kappa^{-1}(B+B^2)(1+M_2(\varphi))s\\
 &\le\Omega(c_gs)+\big[B+n\kappa^{-1}(B+B^2)\big](1+M_2(\varphi))s.
\end{align*}
This proves \eqref{eq:frozen} with $C_{\rm fr}=B+n\kappa^{-1}(B+B^2)\ge1$.
\end{proof}

\subsection{Quadratic approximation}\label{sec:quadratic-step}

We use the operator $\mathcal F_0$ of Lemma~\ref{lem:frozen-operator} on concentric balls of radii $s_i=s_0\vartheta^i$.
For $0<s_0\le s_*$ and $0<\vartheta<1/4$ the error at scale $s_i$ is bounded by
\begin{equation*}
 \mu_i=C_{\rm fr}\big[\Omega(c_gs_i)+(1+M_2(\varphi))s_i\big].
\end{equation*}
At each scale we construct a polynomial $P_i$ of degree at most two and a number $\eps_i\ge0$ such that
\begin{equation}\label{eq:freeze-approx}
 \mathcal F_0(D^2P_i)=\ell_0,\qquad
 \|\varphi-P_i\|_{L^\infty(B_{s_i})}\le\eps_i s_i^2.
\end{equation}

\medskip\noindent\textbf{Step 1. The initial polynomial.}
For the first approximation, we take the Hessian to be a scalar multiple of the identity.
Applying \eqref{eq:freeze-ell} to $(a-b)\Id$ for $a>b$, we find
\begin{align*}
 2n\lambda_0(a-b)&\le\mathcal F_0(a\Id)-\mathcal F_0(b\Id)
                  \le 2n\Lambda_0(a-b),\\
 \mathcal F_0(-a\Id)&\le\mathcal F_0(0)-2n\lambda_0 a
   \le\mathcal F_0(0)+2n\lambda_0 a\le\mathcal F_0(a\Id)
   \qquad(a>0).
\end{align*}
Thus $t\mapsto\mathcal F_0(t\Id)$ is continuous, strictly increasing and onto.
For the unique $t$ with $\mathcal F_0(t\Id)=\ell_0$, the bound preceding \eqref{eq:zero} and Lemma~\ref{lem:frozen-operator} give
\begin{align*}
 2n\lambda_0 |t|
 &\le |\mathcal F_0(t\Id)-\mathcal F_0(0)|
 \le |\ell_0|+|\mathcal F_0(0)|\\
 &\le |\ell_0|+n\kappa^{-1}\|\Theta_\varphi(x_0)-\Id\|\\
 &\le 2(K_F+\|G_0\|_\infty)+n\kappa^{-1}B=:2n\lambda_0 C_t.
\end{align*}
We match the value and first derivatives at the center by taking
\begin{equation*}
 P_0(x)=\varphi(0)+D\varphi(0)\cdot x+\tfrac12 t|x|^2.
\end{equation*}
Then $D^2P_0=t\Id$ and the gradient bound gives, for $|x|\le s_0\le1$,
\begin{align*}
 \varphi(x)-P_0(x)
 &=\int_0^1\big(D\varphi(rx)-D\varphi(0)\big)\cdot x\,dr
    -\tfrac12 t|x|^2,\\
 |\varphi(x)-P_0(x)|
 &\le 2G s_0+\tfrac12 C_t s_0^2
 \le (2G+C_t/2)s_0.
\end{align*}
Thus we may take $\eps_0=(2G+C_t/2)/s_0$.

\medskip\noindent\textbf{Step 2. Rescaling.}
Suppose that \eqref{eq:freeze-approx} holds at scale $s_i$.
Rescaling the error and translating the frozen operator, we set
\begin{equation*}
 w_i(y)=s_i^{-2}(\varphi-P_i)(s_i y),\qquad
 \mathcal G_i(N)=\mathcal F_0(D^2P_i+N)-\ell_0.
\end{equation*}
The translated operator remains continuous and concave, with $\mathcal G_i(0)=0$.
For $N\ge0$, the ellipticity bounds are unchanged, since \eqref{eq:freeze-ell} gives
\begin{align*}
 \lambda_0\tr_\R N
 &\le\mathcal F_0(D^2P_i+P+N)-\mathcal F_0(D^2P_i+P)\\
 &=\mathcal G_i(P+N)-\mathcal G_i(P)\le\Lambda_0\tr_\R N.
\end{align*}
By continuity the bound $|w_i|\le\eps_i$ extends to $\overline B_1$.
The quadratic scaling cancels the two factors of $s_i$ from differentiation, so \eqref{eq:frozen} gives
\begin{align*}
 Dw_i(y)&=s_i^{-1}D(\varphi-P_i)(s_i y),\\
 D^2w_i(y)&=s_i^{-1}s_i D^2(\varphi-P_i)(s_i y)
            =D^2\varphi(s_i y)-D^2P_i,\\
 |\mathcal G_i(D^2w_i(y))|
 &=|\mathcal F_0(D^2P_i+D^2\varphi(s_i y)-D^2P_i)-\ell_0|\\
 &=|\mathcal F_0(D^2\varphi(s_i y))-\ell_0|\le\mu_i.
\end{align*}

\medskip\noindent\textbf{Step 3. Comparison on the unit ball.}
To compare $w_i$ with a solution of the homogeneous equation, we use the barrier $\Upsilon_i(y)=\mu_i(1-|y|^2)/(4n\lambda_0)$.
By uniform ellipticity,
\begin{align*}
 -D^2\Upsilon_i&=\frac{2\mu_i}{4n\lambda_0}\Id\ge0,\qquad
 \lambda_0\tr_\R(-D^2\Upsilon_i)
 =\lambda_0\,\frac{2\mu_i}{4n\lambda_0}\,2n=\mu_i,\\
 \mathcal G_i(D^2(w_i+\Upsilon_i))
 &\le\mathcal G_i(D^2w_i)-\mu_i\le\mu_i-\mu_i=0,\\
 \mathcal G_i(D^2(w_i-\Upsilon_i))
 &\ge\mathcal G_i(D^2w_i)+\mu_i\ge-\mu_i+\mu_i=0.
\end{align*}
Thus $w_i-\Upsilon_i$ and $w_i+\Upsilon_i$ are a subsolution and a supersolution with the same boundary values.
By Perron's method and the comparison principle~\cite{Cabre}, as in the proof of~\cite[Theorem~3.4]{TWWY}, there is a unique continuous viscosity solution of
\begin{equation*}
 \mathcal G_i(D^2v_i)=0\quad\text{in }B_1,\qquad
 v_i=w_i\quad\text{on }\partial B_1.
\end{equation*}
Comparison with the two barriers and with the constant solutions $\pm\eps_i$ gives, on $\overline B_1$,
\begin{align*}
 w_i-\Upsilon_i\le v_i\le w_i+\Upsilon_i
 &\quad\Longrightarrow\quad |v_i-w_i|\le\Upsilon_i\le\frac{\mu_i}{4n\lambda_0},\\
 -\eps_i\le v_i\le\eps_i
 &\quad\Longrightarrow\quad \|v_i\|_{L^\infty(B_1)}\le\eps_i.
\end{align*}

\medskip\noindent\textbf{Step 4. The interior estimate.}
If $\eps_i=0$, the preceding bound gives $v_i=0$.
For $\eps_i>0$, the normalized function $v_i/\eps_i$ has supremum norm at most one.
It solves the equation with operator
\begin{equation*}
 \widehat{\mathcal G}_i(P)=\eps_i^{-1}\mathcal G_i(\eps_i P).
\end{equation*}
Multiplying a test function for $v_i/\eps_i$ by $\eps_i$ gives one for $v_i$, so $\widehat{\mathcal G}_i(D^2(v_i/\eps_i))=0$ in the viscosity sense.
The normalized operator is concave and vanishes at zero.
For $N\ge0$, the ellipticity bounds in the operator norm follow from
\begin{align*}
 \lambda_0\|N\|
 &\le\eps_i^{-1}\lambda_0\tr_\R(\eps_iN)\\
 &\le\frac{\mathcal G_i(\eps_iP+\eps_iN)-\mathcal G_i(\eps_iP)}{\eps_i}
 =\widehat{\mathcal G}_i(P+N)-\widehat{\mathcal G}_i(P)\\
 &\le\eps_i^{-1}\Lambda_0\tr_\R(\eps_iN)
 \le 2n\Lambda_0\|N\|.
\end{align*}
The viscosity Evans--Krylov estimate~\cite[Theorem~3.1]{TWWY} gives $C_E\ge1$ and $0<\nu<1$ depending only on $2n,\lambda_0,2n\Lambda_0$.
We use the operator norm for the Hessian and its H\"older seminorm, enlarging $C_E$ by a dimensional factor if necessary.
For $\eps_i>0$, scaling back gives
\begin{align*}
 \|v_i\|_{C^{2,\nu}(B_{1/2})}
 &=\eps_i\|v_i/\eps_i\|_{C^{2,\nu}(B_{1/2})}\le C_E\eps_i,\\
 \|D^2v_i(y)-D^2v_i(0)\|
 &\le [D^2v_i]_{C^\nu(B_{1/2})}|y|^\nu
 \le C_E\eps_i|y|^\nu\qquad (|y|<1/2).
\end{align*}
Both bounds also hold for $\eps_i=0$.
To bound the rescaled Taylor remainder by $\eps_i/2$, we choose the ratio of successive radii so that
\begin{equation*}
 \vartheta=\min\{1/8,(2C_E)^{-1/\nu}\},\qquad C_E\vartheta^\nu\le1/2.
\end{equation*}

\medskip\noindent\textbf{Step 5. The polynomial at the next scale.}
We correct $P_i$ using the quadratic Taylor polynomial of $v_i$ at the origin,
\begin{equation*}
 Q_i(y)=v_i(0)+Dv_i(0)\cdot y+\tfrac12D^2v_i(0)[y,y].
\end{equation*}
For $|y|\le\vartheta$, integrating twice along the segment $ry$ gives
\begin{align*}
 v_i(y)-Q_i(y)
 &=\int_0^1\!\int_0^t
   \big(D^2v_i(ry)-D^2v_i(0)\big)[y,y]\,dr\,dt\\
 &=\int_0^1(1-r)\big(D^2v_i(ry)-D^2v_i(0)\big)[y,y]\,dr,\\
 |v_i(y)-Q_i(y)|
 &\le C_E\eps_i |y|^{2+\nu}\int_0^1(1-r)r^\nu\,dr\\
 &=C_E\eps_i |y|^{2+\nu}
 \left(\frac1{1+\nu}-\frac1{2+\nu}\right)
 \le C_E\eps_i\vartheta^{2+\nu}.
\end{align*}
Since $v_i$ is $C^2$ near the origin, $\mathcal G_i(D^2v_i(0))=0$.
Hence the correction preserves the frozen equation, as we see from
\begin{align*}
 P_{i+1}(x)
 &:=P_i(x)+s_i^2Q_i(x/s_i)\\
 &=P_i(x)+s_i^2 v_i(0)+s_iDv_i(0)\cdot x+\tfrac12 D^2v_i(0)[x,x],\\
 D^2P_{i+1}&=D^2P_i+D^2v_i(0),\\
 \mathcal F_0(D^2P_{i+1})-\ell_0
 &=\mathcal F_0(D^2P_i+D^2v_i(0))-\ell_0
 =\mathcal G_i(D^2v_i(0))=0.
\end{align*}
For $x=s_i y$, the comparison estimate and the Taylor remainder give
\begin{align*}
 (\varphi-P_{i+1})(s_i y)
 &=(\varphi-P_i)(s_i y)-s_i^2 Q_i(y)=s_i^2(w_i-Q_i)(y),\\
 \frac{\|\varphi-P_{i+1}\|_{L^\infty(B_{s_{i+1}})}}{s_{i+1}^2}
 &=\frac{s_i^2}{(s_i\vartheta)^2}\|w_i-Q_i\|_{L^\infty(B_\vartheta)}\\
 &\le\vartheta^{-2}\big(\|w_i-v_i\|_{L^\infty(B_1)}
           +\|v_i-Q_i\|_{L^\infty(B_\vartheta)}\big)\\
 &\le\frac{\mu_i}{4n\lambda_0\vartheta^2}
          +C_E\vartheta^\nu\eps_i
 \le \frac{\mu_i}{4n\lambda_0\vartheta^2}+\tfrac12\eps_i.
\end{align*}
Using $\|D^2v_i(0)\|\le C_E\eps_i$, we conclude that \eqref{eq:freeze-approx} holds at the next scale with
\begin{equation}\label{eq:rec}
 \eps_{i+1}=\tfrac12\eps_i+\frac{\mu_i}{4n\lambda_0\vartheta^2},\qquad
 \|D^2P_{i+1}-D^2P_i\|\le C_E\eps_i.
\end{equation}

\subsection{Summation and the global Hessian bound}\label{sec:trace-absorption}

We first sum the errors at a fixed center, leaving $s_0\in(0,s_*]$ free.
The Dini condition controls the sum of the terms involving $\Omega$, while the coefficient of $M_2(\varphi)$ is proportional to $s_0$.
For $i\ge1$, monotonicity of the modulus gives
\begin{align*}
 |\log\vartheta|\,\Omega(c_gs_i)
 &=\int_{c_gs_i}^{c_gs_{i-1}}\Omega(c_gs_i)\,\frac{dt}{t}
 \le\int_{c_gs_i}^{c_gs_{i-1}}\Omega(t)\,\frac{dt}{t},\\
 \sum_{i=0}^k\Omega(c_gs_i)
 &\le\Omega(c_gs_0)+\frac{1}{|\log\vartheta|}
                \int_{c_gs_k}^{c_gs_0}\Omega(t)\,\frac{dt}{t}\\
 &\le\Omega(c_gs_0)+\frac{1}{|\log\vartheta|}
                \int_0^{c_gs_0}\Omega(t)\,\frac{dt}{t}
 =:I_\Omega(s_0).
\end{align*}
Since $\sum_{i=0}^k s_i=s_0(1-\vartheta^{k+1})/(1-\vartheta)$, \eqref{eq:frozen} yields
\begin{equation}\label{eq:freeze-sum}
 \begin{aligned}
 \sum_{i\ge0}\mu_i
 &=C_{\rm fr}\left[\sum_{i\ge0}\Omega(c_gs_i)
                    +(1+M_2(\varphi))\sum_{i\ge0}s_i\right]\\
 &\le C_{\rm fr}\left[I_\Omega(s_0)
            +\frac{s_0(1+M_2(\varphi))}{1-\vartheta}\right].
 \end{aligned}
\end{equation}
Summing \eqref{eq:rec} over $0\le i<k$ gives
\begin{align*}
 \sum_{i=0}^k\eps_i-\eps_0
 &=\tfrac12\left(\sum_{i=0}^k\eps_i-\eps_k\right)
    +\frac{1}{4n\lambda_0\vartheta^2}\sum_{i=0}^{k-1}\mu_i,\\
 \sum_{i=0}^k\eps_i
 &=2\eps_0-\eps_k+\frac{1}{2n\lambda_0\vartheta^2}\sum_{i=0}^{k-1}\mu_i\\
 &\le 2\eps_0+\frac{1}{2n\lambda_0\vartheta^2}\sum_{i\ge0}\mu_i.
\end{align*}
Passing to the limit and using \eqref{eq:freeze-sum}, we find for each smooth solution
\begin{equation}\label{eq:trace-series}
 \sum_{i\ge0}\eps_i
 \le \frac{4G+C_t}{s_0}
 +\frac{C_{\rm fr}}{2n\lambda_0\vartheta^2}\left[I_\Omega(s_0)
       +\frac{s_0(1+M_2(\varphi))}{1-\vartheta}\right]<\infty.
\end{equation}

\medskip\noindent\textbf{Identification of the limit.}
We identify the limit of $D^2P_i$ by comparing central differences of $P_i$ and the Taylor polynomial of $\varphi$.
For a polynomial $Q$ of degree at most two and a Euclidean unit vector $e$, we have
\begin{align*}
 Q(x\pm he)&=Q(x)\pm h\,DQ(x)e+\tfrac12h^2D^2Q(e,e),\\
 Q(x+he)+Q(x-he)-2Q(x)&=h^2D^2Q(e,e).
\end{align*}
Setting $h=s/2$ and using the symmetry of the Hessian, we deduce
\begin{equation}\label{eq:freeze-poly}
 \|D^2Q\|=\sup_{|e|=1}|D^2Q(e,e)|
 \le\frac{1+1+2}{(s/2)^2}\|Q\|_{L^\infty(B_s(x))}
 =16s^{-2}\|Q\|_{L^\infty(B_s(x))}.
\end{equation}
Let $P_*$ be the quadratic Taylor polynomial of $\varphi$ at the center, now the origin.
For $|z|<s_i$, Taylor's formula gives
\begin{align*}
 \varphi(z)-P_*(z)
 &=\int_0^1(1-t)\big(D^2\varphi(tz)-D^2\varphi(0)\big)(z,z)\,dt,\\
 \|\varphi-P_*\|_{L^\infty(B_{s_i})}
 &\le\tfrac12s_i^2\sup_{B_{s_i}}\|D^2\varphi-D^2\varphi(0)\|.
\end{align*}
Combining \eqref{eq:freeze-poly} with \eqref{eq:freeze-approx}, we obtain
\begin{align*}
 \|D^2P_i-D^2\varphi(0)\|
 &\le 16s_i^{-2}\big(\|P_i-\varphi\|_{L^\infty(B_{s_i})}
                      +\|\varphi-P_*\|_{L^\infty(B_{s_i})}\big)\\
 &\le 16\eps_i+8\sup_{B_{s_i}}\|D^2\varphi-D^2\varphi(0)\|
 \longrightarrow 0.
\end{align*}
Here $\eps_i\to0$ by \eqref{eq:trace-series}, and continuity of the Hessian suffices for each individual solution.
Telescoping \eqref{eq:rec} now gives
\begin{equation}\label{eq:trace-tail}
 \begin{aligned}
 \|D^2\varphi(0)-D^2P_i\|
 &=\lim_{k\to\infty}\left\|\sum_{j=i}^{k-1}
                   (D^2P_{j+1}-D^2P_j)\right\|
 \le C_E\sum_{j\ge i}\eps_j.
 \end{aligned}
\end{equation}

\begin{lemma}[From the complex trace to the real Hessian]\label{lem:freeze}
Suppose that a family of smooth solutions of \eqref{eq:main} satisfies $\|F\|_\infty\le K_F$ and $\sup_M\tr_\chi\omega_\varphi\le T_0$, with a common Dini modulus $\Omega$ for $F$ on $[0,r_0]$.
Then
\begin{equation*}
 \|\nabla^2\varphi\|_\infty\le C(M,J,\omega_g,\chi,K_F,r_0,\Omega,T_0).
\end{equation*}
On every compact subset of a fixed chart, the coordinate Hessians have a common modulus of continuity depending only on these data, the chart and the subset.
Conversely, every smooth solution satisfies
\begin{equation*}
 \sup_M\tr_\chi\omega_\varphi
 \le C(M,J,\omega_g,\chi)\big(1+\|\nabla^2\varphi\|_\infty\big).
\end{equation*}
\end{lemma}

\begin{proof}
\textbf{Step 1. From local approximations to a global estimate.}
In coordinates, $|X|_g=1$ implies $|X|^2\le c_g^2$.
We take $\|\Gamma\|_\infty$ over the fixed cover.
By \eqref{eq:trace-tail} with $i=0$ and the bound $\|D^2P_0\|=|t|\le C_t$, we have at each center
\begin{align*}
 |H_{x_0}(X,X)|
 &\le |D^2\varphi(0)(X,X)|+|D\varphi(0)\Gamma_{x_0}(X,X)|\\
 &\le c_g^2\|D^2\varphi(0)\|+c_g^2G\|\Gamma\|_\infty\\
 &\le c_g^2\left(C_t+C_E\sum_{i\ge0}\eps_i\right)+c_g^2G\|\Gamma\|_\infty.
\end{align*}
Taking the supremum over centers and unit vectors and substituting \eqref{eq:trace-series}, we obtain
\begin{align*}
 M_2(\varphi)
 &\le c_g^2\left(G\|\Gamma\|_\infty+C_t+\frac{C_E(4G+C_t)}{s_0}\right)\\
 &\quad +\frac{c_g^2 C_E C_{\rm fr}}{2n\lambda_0\vartheta^2}
 \left[I_\Omega(s_0)+\frac{s_0}{1-\vartheta}
                   +\frac{s_0 M_2(\varphi)}{1-\vartheta}\right].
\end{align*}

\medskip\noindent\textbf{Step 2. Choice of the initial radius.}
Separating the term proportional to $M_2(\varphi)$ gives
\begin{equation*}
 M_2(\varphi)\le B_0(s_0)+C_{\rm abs}s_0 M_2(\varphi),
\end{equation*}
where
\begin{align*}
 C_{\rm abs}&=\frac{c_g^2 C_E C_{\rm fr}}{2n\lambda_0\vartheta^2(1-\vartheta)},\\
 B_0(s)&=c_g^2\left(G\|\Gamma\|_\infty+C_t+\frac{C_E(4G+C_t)}s\right)
       +C_{\rm abs}\big[(1-\vartheta)I_\Omega(s)+s\big].
\end{align*}
The coefficient $C_{\rm abs}$ is independent of $s_0$ and of the solution.
We can therefore choose a single radius for the entire family.
\begin{enumerate}
\item The fixed charts determine $c_g$ and, together with $r_0$, the radius $s_*$.
The trace and $C^0$ bounds give $G$ by the linear estimate in Section~\ref{sec:frozen-operator}.
\item The geometry and $K_F,T_0$ determine $\kappa$.
With $c_g$ fixed, this determines $\lambda_0,\Lambda_0$.
The coordinate bounds and $G$ then give $C_{\rm fr},C_t$.
\item The interior estimate determines $\nu,C_E$ in terms of $2n,\lambda_0,2n\Lambda_0$.
The choice of $\vartheta$ in Section~\ref{sec:quadratic-step} now fixes $C_{\rm abs}$.
\item Finally, we take $s_0=\min\{s_*,(1+2C_{\rm abs})^{-1}\}$.
\end{enumerate}
Since $2C_{\rm abs}s_0\le 2C_{\rm abs}/(1+2C_{\rm abs})\le1$, we have
\begin{align*}
 \tfrac12 M_2(\varphi)
 &\le (1-C_{\rm abs}s_0)M_2(\varphi)\le B_0(s_0),\\
 M_2(\varphi)&\le 2B_0(s_0)=:M_*.
\end{align*}

\medskip\noindent\textbf{Step 3. Two centers in one chart.}
We compare the polynomials at two nearby centers on a ball where both approximate $\varphi$.
We cover the prescribed compact subset of the chart by finitely many smaller balls, each with a larger ball as in Lemma~\ref{lem:frozen-operator}.
We keep the global bound $M_*$ and choose common local constants and scales for these balls.
Replacing $M_2(\varphi)$ by $M_*$ in the recurrence, we define
\begin{align*}
 \bar\mu_i&=C_{\rm fr}\big[\Omega(c_gs_i)+(1+M_*)s_i\big],\\
 \bar\eps_0&=\eps_0=(2G+C_t/2)/s_0,\qquad
 \bar\eps_{i+1}=\tfrac12\bar\eps_i+\frac{\bar\mu_i}{4n\lambda_0\vartheta^2}.
\end{align*}
Since $\bar\mu_i\ge\mu_i$, induction using
\begin{equation*}
 \bar\eps_{i+1}-\eps_{i+1}
 =\tfrac12(\bar\eps_i-\eps_i)+\frac{\bar\mu_i-\mu_i}{4n\lambda_0\vartheta^2}
\end{equation*}
gives $\eps_i\le\bar\eps_i$.
The argument of \eqref{eq:trace-series} with $M_*$ in place of $M_2(\varphi)$ gives $\sum_i\bar\eps_i<\infty$.

Let $P_{i,x}$ denote the approximating polynomial in the original chart coordinates.
Suppose $x,y$ lie in a common smaller ball and $|x-y|\le s_i/2$.
Then both approximations hold at every $z\in B_{s_i/2}(x)$, since
\begin{align*}
 |z-x|<s_i/2&\ \Longrightarrow\ |z-y|\le|z-x|+|x-y|<s_i,\\
 |P_{i,x}(z)-P_{i,y}(z)|
 &\le |P_{i,x}(z)-\varphi(z)|+|\varphi(z)-P_{i,y}(z)|
 \le 2\bar\eps_i s_i^2.
\end{align*}
Applying \eqref{eq:freeze-poly} on this ball and using \eqref{eq:trace-tail}, we obtain
\begin{align*}
 \|D^2P_{i,x}-D^2P_{i,y}\|
 &\le 16(s_i/2)^{-2}\cdot 2\bar\eps_i s_i^2=128\bar\eps_i,\\
 \|D^2\varphi(x)-D^2\varphi(y)\|
 &\le\|D^2\varphi(x)-D^2P_{i,x}\|+\|D^2P_{i,x}-D^2P_{i,y}\|\\
 &\quad+\|D^2P_{i,y}-D^2\varphi(y)\|\\
 &\le 2C_E\sum_{j\ge i}\bar\eps_j+128\bar\eps_i
 \le(2C_E+128)\sum_{j\ge i}\bar\eps_j.
\end{align*}
Let $K$ denote the prescribed compact set and let $d_*>0$ be a Lebesgue number for the cover of $K$ by smaller balls.
We define a common modulus for $t\ge0$ by
\begin{equation*}
 m_K(t)=\sup_{\varphi}\ \sup_{\substack{x,y\in K\\|x-y|\le t}}
                 \|D^2\varphi(x)-D^2\varphi(y)\|.
\end{equation*}
Here $\varphi$ ranges over all solutions with the prescribed data bounds, and we take an empty supremum to be zero.
Sufficiently close pairs lie in a common smaller ball.
Together with the coordinate bound, this gives
\begin{align*}
 0=m_K(0)&\le m_K(t)\le 2B(1+M_*),\\
 m_K\big(\min\{d_*/2,s_i/2\}\big)
 &\le(2C_E+128)\sum_{j\ge i}\bar\eps_j\longrightarrow0.
\end{align*}
As $m_K$ is nondecreasing, $m_K(0+)=0$.

\medskip\noindent\textbf{Step 4. The converse.}
To bound the drift in terms of the Hessian alone, we start at a maximum point $p$ of the potential $\varphi$, where $d\varphi_p=0$.
For $x\ne p$, let $X$ be a unit vector at $x$ and let $\gamma\colon[0,\ell]\to M$ be a unit-speed minimizing geodesic from $p$ to $x$.
We transport the vector backwards along the geodesic to obtain a parallel field $V$ with $V(\ell)=X$.
Thus
\begin{align*}
 \frac{d}{dt}\big[d\varphi_{\gamma(t)}(V(t))\big]
 &=H_{\gamma(t)}(\dot\gamma,V)+d\varphi_{\gamma(t)}(\nabla_{\dot\gamma}V)
 =H_{\gamma(t)}(\dot\gamma,V),\\
 |d\varphi_x(X)|
 &=\left|d\varphi_p(V(0))+\int_0^\ell H_{\gamma(t)}(\dot\gamma,V)\,dt\right|
 \le\ell M_2(\varphi),\\
 \|d\varphi\|_\infty&\le\operatorname{diam}_g(M)M_2(\varphi).
\end{align*}
With $\|\cB\|_\infty=\sup\{|\cB_x(X)|_g:x\in M,\ |X|_g=1\}$, equation~\eqref{eq:realprojection} gives
\begin{align*}
 A_x(X,X)&=1+\tfrac12\big[H_x(X,X)+H_x(JX,JX)+d\varphi_x(\cB_x(X))\big]\\
 &\le1+M_2(\varphi)+\tfrac12\|\cB\|_\infty\|d\varphi\|_\infty\\
 &\le1+\big(1+\tfrac12\|\cB\|_\infty\operatorname{diam}_g(M)\big)M_2(\varphi),\\
 \tr_\chi\omega_\varphi
 &\le\big[1+\big(1+\tfrac12\|\cB\|_\infty\operatorname{diam}_g(M)\big)M_2(\varphi)\big]
                  \tr_\chi\omega_g.
\end{align*}
The constant depends only on the geometry and is independent of $F$.
\end{proof}

\subsection{Sharpness on a flat product of elliptic curves}\label{sec:torus}

For the counterexamples we sum dyadic cutoffs of a harmonic quadratic polynomial in one complex variable.
At the origin all the cutoffs contribute to the same real second derivative, whereas at any given point at most one contributes to the complex Hessian.
For a related construction with continuous Laplacian and unbounded real Hessian, see Pan and Yan~\cite[Section~2]{PanYan}.

\medskip\noindent\textbf{The cutoff on one factor.}
On $M=(\C/(\mathbb Z+\ii\mathbb Z))^n$, $n\ge2$, we use local lifts $z_k=x_k+\ii y_k$ near the origin of each factor.
With our normalization we have
\begin{align*}
 \chi=\omega_g&=\ii\sum_{k=1}^n dz_k\wedge d\bar z_k
              =2\sum_{k=1}^n dx_k\wedge dy_k,\\
 g&=2\sum_{k=1}^n(dx_k^2+dy_k^2),\qquad
 e=2^{-1/2}\partial_{x_1},\qquad |e|_g=1.
\end{align*}
In the first coordinate plane let $z=z_1$ and $s=|z|$.
Here $D,\Delta$ denote the Euclidean derivative and Laplacian.
For all truncations we fix $0<R_0<\min\{r_0,1/4\}$ and set $R_i=2^{-i}R_0$ for $i\ge0$.
We use a single smooth cutoff $0\le\zeta\le1$ on $[0,\infty)$ equal to $1$ on $[0,1/2]$ and to $0$ on $[1,\infty)$.
On the covering plane, let $Q=x_1^2-y_1^2$, $V(z)=Q(z)\zeta(s)$ and $\beta=\partial_z\partial_{\bar z}V$.
Harmonicity of the quadratic polynomial eliminates the term with no derivatives of the cutoff.
For $s>0$, the product rule gives
\begin{align*}
 DQ&=(2x_1,-2y_1),\qquad \Delta Q=2-2=0,\qquad z\cdot DQ=2Q,\\
 Ds&=z/s,\qquad |Ds|^2=1,\qquad
 \Delta s=2/s-(x_1^2+y_1^2)/s^3=1/s,\\
 D\zeta(s)&=\zeta'(s)z/s,\qquad
 \Delta\zeta(s)=\zeta''(s)|Ds|^2+\zeta'(s)\Delta s
               =\zeta''(s)+\zeta'(s)/s,\\
 4\beta&=(\partial_{x_1}-\ii\partial_{y_1})
             (\partial_{x_1}+\ii\partial_{y_1})V=\Delta V\\
 &=\zeta(s)\Delta Q+2DQ\cdot D\zeta(s)+Q\Delta\zeta(s)\\
 &=4Q\zeta'(s)/s+Q\big(\zeta''(s)+\zeta'(s)/s\big)
  =Q\big(\zeta''(s)+5\zeta'(s)/s\big).
\end{align*}
On $s\le1/2$ we have $V=Q$ and hence $\beta=0$, including at $0$.
All derivatives of $V$ vanish at $s=1$.

\medskip\noindent\textbf{Disjoint annuli.}
We extend $V_i(z)=Q(z)\zeta(s/R_i)$ smoothly by zero to the first factor and pull it back to $M$.
For a continuous concave modulus $\Omega$, let $U_j=\sum_{i=0}^j\Omega(R_i)V_i$.
The homogeneity of the quadratic polynomial gives
\begin{align*}
 V_i(z)&=R_i^2 V(z/R_i),\qquad
 DV_i(z)=R_i^2 R_i^{-1}DV(z/R_i)=R_i DV(z/R_i),\\
 D^2V_i(z)&=R_iR_i^{-1}D^2V(z/R_i)=D^2V(z/R_i),\\
 \beta_i(z)&:=\partial_z\partial_{\bar z}V_i(z)
     =\tfrac14\Delta V_i(z)=\beta(z/R_i),\\
 B_j&:=\partial_z\partial_{\bar z}U_j
       =\sum_{i=0}^j\Omega(R_i)\beta_i,\qquad
 \beta_i(z)\ne0\ \Longrightarrow\ R_{i+1}<s<R_i.
\end{align*}
Since the open annuli are disjoint, $\|B_j\|_\infty\le B_*:=\Omega(R_0)\|\beta\|_\infty$.
To estimate the modulus of continuity, let $L=\max\{2\|\beta\|_\infty,\|D\beta\|_\infty/\sqrt2\}$.
For $0<d=d_g(p,q)\le r_0$, let $\gamma$ be a unit-speed minimizing geodesic from $p$ to $q$.
For each summand we have
\begin{align*}
 |\nabla\beta_i|_g&=\tfrac1{\sqrt2}|D\beta_i|
 \le\frac{\|D\beta\|_\infty}{\sqrt2 R_i},\\
 |\beta_i(p)-\beta_i(q)|&\le 2\|\beta\|_\infty\le L,\\
 |\beta_i(p)-\beta_i(q)|&\le\int_0^d
       |\nabla\beta_i(\gamma(t))|_g\,dt
 \le\frac{d}{\sqrt2 R_i}\|D\beta\|_\infty\le Ld/R_i.
\end{align*}
Using concavity below the cutoff radius and monotonicity above it, we obtain
\begin{align*}
 \Omega(d)&\ge (d/R_i)\Omega(R_i)+(1-d/R_i)\Omega(0)
           =(d/R_i)\Omega(R_i) &&(d\le R_i),\\
 \Omega(d)&\ge\Omega(R_i) &&(d\ge R_i).
\end{align*}
Let $I$ consist of the indices $0\le i\le j$ for which $\beta_i$ is nonzero at $p$ or $q$.
Each endpoint contributes at most one index, so
\begin{equation}\label{eq:torus-modulus}
 \begin{aligned}
 |B_j(p)-B_j(q)|
 &\le L\sum_{i\in I}\Omega(R_i)\min\{1,d/R_i\}\\
 &\le L\,\#I\,\Omega(d)\le 2L\Omega(d).
 \end{aligned}
\end{equation}
The inequality also holds for $p=q$ since $\Omega(0)=0$.

\begin{proposition}[Failure of a uniform real Hessian bound]\label{prop:example}
Let $\Omega$ be a nondecreasing continuous concave modulus on $[0,r_0]$ with $\Omega(0)=0$ and $\int_0^{r_0}\Omega(t)\,dt/t=\infty$.
On the fixed flat product above there are smooth normalized solutions $(\varphi_j,0)$ of \eqref{eq:main} with data $F_j$ of modulus $\Omega$ such that
\begin{align*}
 \tfrac12\omega_g&\le\omega_{\varphi_j}\le\tfrac32\omega_g,\qquad
 \sup_j\big(\|F_j\|_\infty+\|\varphi_j\|_{C^1}\big)<\infty,\\
 \|\nabla^2\varphi_j\|_\infty&\longrightarrow\infty.
\end{align*}
\end{proposition}

\begin{proof}
\textbf{Step 1. First derivatives and the second derivative at the origin.}
Each first derivative retains a factor of the cutoff radius, making the sum uniformly bounded.
On $s\le R_i$ we have $|Q|\le s^2$ and $|DQ|=2s$.
In the formula for $DV_i$, we extend the second term by zero at the origin.
Applying the product rule and summing, we obtain
\begin{align*}
 DV_i&=\zeta(s/R_i)DQ+Q\zeta'(s/R_i)\frac{z}{sR_i}\qquad(s>0),\\
 |DV_i|&\le 2R_i+R_i^2\|\zeta'\|_\infty/R_i
        =(2+\|\zeta'\|_\infty)R_i,\\
 |V_i|&\le R_i^2,\qquad |\nabla V_i|_g=|DV_i|/\sqrt2,\\
 \|U_j\|_{C^1}
 &\le\sum_{i=0}^j\Omega(R_i)
        \big(R_i^2+(2+\|\zeta'\|_\infty)R_i/\sqrt2\big)\\
 &\le\big(1+(2+\|\zeta'\|_\infty)/\sqrt2\big)
        R_0\Omega(R_0)\sum_{i=0}^j2^{-i}\\
 &\le 2\big(1+(2+\|\zeta'\|_\infty)/\sqrt2\big)R_0\Omega(R_0).
\end{align*}
On $s<R_{j+1}$ all the cutoffs equal one, and no factor of the radius remains after two differentiations.
Monotonicity of the modulus gives
\begin{align*}
 \int_{R_0}^{r_0}\Omega(t)\,\frac{dt}{t}
 &\le\Omega(r_0)\log(r_0/R_0)<\infty,\\
 \int_{R_{j+1}}^{R_0}\Omega(t)\,\frac{dt}{t}
 &=\sum_{i=0}^j\int_{R_{i+1}}^{R_i}\Omega(t)\,\frac{dt}{t}
 \le (\log 2)\sum_{i=0}^j\Omega(R_i).
\end{align*}
Since $\partial_{x_1x_1}Q=2$ and the Dini integral diverges, we conclude that
\begin{equation}\label{eq:torus-sum}
 \partial_{x_1x_1}U_j(0)=2\sum_{i=0}^j\Omega(R_i)
 \ge\frac{2}{\log 2}\int_{R_{j+1}}^{R_0}\Omega(t)\,\frac{dt}{t}
 \longrightarrow\infty.
\end{equation}

\medskip\noindent\textbf{Step 2. One amplitude for all truncations.}
Since $B_*$ and $L$ are independent of $j$, we fix
\begin{equation}\label{eq:torus-delta}
 0<\delta\le\delta_*:=\frac{1}{2(1+B_*+2L)}.
\end{equation}
We normalize the potential by setting $\varphi_j=\delta U_j-\sup_M(\delta U_j)$ and take $F_j=\log(1+\delta B_j)$.
Our choice of amplitude ensures that
\begin{align*}
 2\delta(B_*+2L)&\le\frac{B_*+2L}{1+B_*+2L}<1,\\
 \delta |B_j|&\le\delta B_*\le\tfrac12,\qquad \sup_M\varphi_j=0,\\
 \|\varphi_j\|_{C^1}&\le\delta\|U_j\|_{C^1}+\delta\|U_j\|_\infty
 \le 2\delta\|U_j\|_{C^1}\\
 &\le 4\delta\big(1+(2+\|\zeta'\|_\infty)/\sqrt2\big)R_0\Omega(R_0).
\end{align*}
For $\eta_k=\ii\,dz_k\wedge d\bar z_k$ we have $\eta_k^2=0$.
Since $U_j$ depends only on $z_1$ and $\bar z_1$, we compute
\begin{align*}
 \cH_J\varphi_j&=\ii\delta\,\partial_{z_1}\partial_{\bar z_1}U_j
             \,dz_1\wedge d\bar z_1=\delta B_j\eta_1,\\
 \omega_{\varphi_j}
 &=(1+\delta B_j)\eta_1+\sum_{k=2}^n\eta_k,\qquad
 \tfrac12\omega_g\le\omega_{\varphi_j}\le\tfrac32\omega_g,\\
 \tr_g\omega_{\varphi_j}
 &=(1+\delta B_j)+(n-1)=n+\delta B_j,\\
 \omega_{\varphi_j}^n
 &=n!(1+\delta B_j)\eta_1\wedge\cdots\wedge\eta_n
   =(1+\delta B_j)\omega_g^n=e^{F_j+0}\chi^n.
\end{align*}
Both the potential and the density are smooth.
For $|a|,|b'|\le1/2$ we have
\begin{align*}
 |\log(1+a)-\log(1+b')|
 &=\left|\int_{b'}^a\frac{dt}{1+t}\right|\le 2|a-b'|.
\end{align*}
Taking $b'=0$ or $b'=\delta B_j(q)$ and applying \eqref{eq:torus-modulus}, we obtain for $d_g(p,q)\le r_0$
\begin{align*}
 |F_j(p)|&\le2\delta|B_j(p)|\le 2\delta B_*\le1,\\
 |F_j(p)-F_j(q)|&\le2\delta |B_j(p)-B_j(q)|
 \le4\delta L\Omega(d_g(p,q))\le\Omega(d_g(p,q)).
\end{align*}

\medskip\noindent\textbf{Step 3. Blow-up in a fixed direction.}
The Christoffel symbols vanish in these coordinates.
Evaluating in the unit direction fixed above and using \eqref{eq:torus-sum}, we get
\begin{align*}
 \|\nabla^2\varphi_j\|_\infty
 &\ge\nabla^2\varphi_j(0)(e,e)=\tfrac{\delta}{2}\partial_{x_1x_1}U_j(0)
   =\delta\sum_{i=0}^j\Omega(R_i)\longrightarrow\infty.\qedhere
\end{align*}
\end{proof}

\begin{corollary}[A prescribed trace bound]\label{cor:fixedtrace}
On the standard flat product of Proposition~\ref{prop:example}, fix $K_F>0$, $T_0>n$ and a nondecreasing continuous concave modulus $\Omega$ on $[0,r_0]$ with $\Omega(0)=0$.
Among smooth normalized solutions of \eqref{eq:main} with $\|F\|_\infty\le K_F$, modulus at most $\Omega$ and $\sup_M\tr_g\omega_\varphi\le T_0$, the real Hessians are uniformly bounded if and only if $\Omega$ is Dini.
\end{corollary}
\begin{proof}
Since $\chi=\omega_g$, sufficiency follows from Lemma~\ref{lem:freeze}.
If the Dini integral diverges, we adjust the amplitude in Proposition~\ref{prop:example} to meet both prescribed bounds.
We set $a=\min\{1,K_F,T_0-n\}>0$ and choose $\delta=a\delta_*$ using \eqref{eq:torus-delta}, independently of $j$.
For $d_g(p,q)\le r_0$, the preceding estimates give
\begin{align*}
 |F_j(p)-F_j(q)|&\le 4a\delta_*L\Omega(d_g(p,q))
 \le a\Omega(d_g(p,q))\le\Omega(d_g(p,q)),\\
 \|F_j\|_\infty&\le2\delta B_* =2a\delta_*B_*\le a\le K_F,\\
 \tr_g\omega_{\varphi_j}&=n+\delta B_j
 \le n+a\delta_*B_*\le n+a/2\le n+(T_0-n)/2\le T_0,\\
 \|\nabla^2\varphi_j\|_\infty&\ge
 a\delta_*\sum_{i=0}^j\Omega(R_i)\longrightarrow\infty.
\end{align*}
The sequence therefore belongs to the prescribed class and has unbounded real Hessians.
\end{proof}

\medskip\noindent\textbf{The endpoint $T_0=n$.}
The assumption $T_0>n$ is essential for this construction.
On the flat product $\nabla J=0$, so $Z_0=0$ in \eqref{eq:trace-drift}.
At the endpoint we therefore have
\begin{equation*}
 \Delta_g^{\rm R}\varphi=2\Delta_g\varphi=2(\tr_g\omega_\varphi-n)\le0.
\end{equation*}
The strong minimum principle and $\sup_M\varphi=0$ give $\varphi=0$.

\begin{proof}[Proof of Theorem~\ref{thm:trace}]
Part~(1) follows from Lemma~\ref{lem:freeze}, and Corollary~\ref{cor:fixedtrace} proves the equivalence in part~(2).
The choice of $\delta$ in the corollary preserves both form bounds and the uniform $C^1$ estimate of Proposition~\ref{prop:example} for the same sequence.
\end{proof}

\section{Existence, uniqueness and identification of solutions}\label{sec:existence}

\subsection{Linearization and classical uniqueness}\label{sec:linearization}

For $u\in C^2(M)$, we identify $A_u=\omega_u(\cdot,J\cdot)$ with the corresponding endomorphism via $g$.
The dependence on the potential is affine, since \eqref{eq:realprojection} gives
\begin{align*}
 A_{u+s\zeta}&=A_u+s(A_\zeta-\Id),\\
 2(A_\zeta-\Id)(X,X)
 &=\nabla^2\zeta(X,X)+\nabla^2\zeta(JX,JX)+d\zeta(\cB_x(X)).
\end{align*}
When $A_u>0$, differentiating the logarithm of the determinant as in Section~\ref{sec:projection} gives
\begin{align*}
 L_u\zeta
 &:=\left.\frac{d}{ds}\right|_{s=0}\log\det A_{u+s\zeta}
   =\tr\big(A_u^{-1}(A_\zeta-\Id)\big)\\
 &=\tr\big(A_u^{-1}\mathcal P_x(D^2\zeta)\big)
   +\tr\big(A_u^{-1}\mathcal L_x(D\zeta)\big)
\end{align*}
in the coordinates of Section~\ref{sec:frozen-operator}.
The last term is of first order.
In particular, $L_u$ annihilates constants.

To compute the principal symbol at a real covector $\xi$, let $R=\mathcal P_x(\xi\otimes\xi)$.
In a $g$-orthonormal frame $X_j,JX_j$ we have
\begin{align*}
 R(X,X)&=\tfrac12\big(\xi(X)^2+\xi(JX)^2\big)\ge0,\\
 \tr R&=\tfrac12\sum_{j=1}^n\big(\xi(X_j)^2+\xi(JX_j)^2\big)
       =\tfrac12|\xi|_g^2.
\end{align*}
If $0<\kappa\Id\le A_u\le\kappa^{-1}\Id$, the principal symbol satisfies
\begin{equation}\label{eq:linear-symbol}
 \begin{aligned}
 \kappa R&\le R^{1/2}A_u^{-1}R^{1/2}\le\kappa^{-1}R,\\
 \tfrac\kappa2|\xi|_g^2
 &\le\tr(R^{1/2}A_u^{-1}R^{1/2})
   =\tr(A_u^{-1}R)=\sigma_2(L_u)(\xi)
 \le\tfrac1{2\kappa}|\xi|_g^2.
 \end{aligned}
\end{equation}

\begin{lemma}[Classical uniqueness]\label{lem:classical-unique}
For a given $F$, any two normalized admissible $C^2$ solutions of \eqref{eq:main} have the same potential and the same constant.
\end{lemma}

\begin{proof}
\textbf{Step 1. Comparison of the constants.}
Let $(\varphi,b)$ and $(v,b')$ be two solutions of \eqref{eq:main}.
We compare their equations at a maximum point $x_+$ and a minimum point $x_-$ of $w=\varphi-v$.
At both points $dw=0$, so the drift drops out and
\begin{align*}
 2(A_\varphi-A_v)(X,X)
 &=\nabla^2w(X,X)+\nabla^2w(JX,JX),\\
 \nabla^2w(x_+)\le0&\ \Longrightarrow\ 0<A_\varphi(x_+)\le A_v(x_+),\\
 \nabla^2w(x_-)\ge0&\ \Longrightarrow\ A_\varphi(x_-)\ge A_v(x_-)>0.
\end{align*}
By the monotonicity of the determinant and \eqref{eq:wedge-trace}, the two extrema give
\begin{align*}
 \frac{\det A_\varphi}{\det A_v}
 &=\frac{e^{F+b-G_0}}{e^{F+b'-G_0}}=e^{b-b'},\\
 1&\le\frac{\det A_\varphi(x_-)}{\det A_v(x_-)}
 =e^{b-b'}=\frac{\det A_\varphi(x_+)}{\det A_v(x_+)}\le1.
\end{align*}
Thus $b=b'$.

\medskip\noindent\textbf{Step 2. Comparison of the potentials.}
We join the two potentials by the segment $u_t=v+tw$, $0\le t\le1$.
Positivity at the endpoints and compactness of the manifold give
\begin{align*}
 A_{u_t}&=A_v+t(A_w-\Id)=A_v+t(A_\varphi-A_v)=(1-t)A_v+tA_\varphi,\\
 \kappa\Id&\le A_{u_t}\le\kappa^{-1}\Id\mathpunct{.}
\end{align*}
Here $\kappa>0$ depends only on this pair of solutions and the background.
We average the linearizations along this segment to obtain a uniformly elliptic equation for the difference.
For $\overline L=\int_0^1 L_{u_t}\,dt$ we have
\begin{align*}
 \overline Lw
 &=\int_0^1\tr\big(A_{u_t}^{-1}(A_\varphi-A_v)\big)\,dt
   =\int_0^1\frac{d}{dt}\log\det A_{u_t}\,dt\\
 &=\log\det A_\varphi-\log\det A_v
   =(F+b-G_0)-(F+b'-G_0)=0,\\
 \tfrac\kappa2|\xi|_g^2
 &\le\sigma_2(\overline L)(\xi)
   =\int_0^1\sigma_2(L_{u_t})(\xi)\,dt
 \le\tfrac1{2\kappa}|\xi|_g^2
\end{align*}
by \eqref{eq:linear-symbol}.
The operator acting on $w$ has continuous coefficients and satisfies $\overline L(1)=0$.
By the strong maximum principle~\cite[Theorem~3.5]{GT} applied on coordinate balls, the set where $w$ attains its maximum is open.
It is also nonempty and closed, so connectedness implies $w\equiv c$.
The normalization now gives
\begin{equation*}
 0=\sup_M\varphi=\sup_M(v+c)=\sup_M v+c=c.\qedhere
\end{equation*}
\end{proof}

\subsection{Smooth approximation and the classical limit}\label{sec:classical-limit}

\begin{proof}[Completion of the proof of Theorem~\ref{thm:modulus}]
Let $F\in\Cls$, where $\Omega$ satisfies \eqref{eq:dini}.

\medskip\noindent\textbf{Step 1. A common modulus for the smooth data.}
By Lemma~\ref{lem:smoothing}, we can choose smooth $F_j$ with $\|F_j\|_\infty\le K_F$ and $F_j\to F$ uniformly.
For the constant $C$ in \eqref{eq:approxmod}, let $r_1=r_0/C$.
The common modulus of the approximants satisfies
\begin{align*}
 \int_0^{r_1}\widetilde\Omega(r)\,\frac{dr}{r}
 &=C\int_0^{r_1}\Omega(Cr)\,\frac{dr}{r}+C\int_0^{r_1}dr\\
 &=C\int_0^{r_0}\Omega(t)\,\frac{dt}{t}+Cr_1<\infty.
\end{align*}

\medskip\noindent\textbf{Step 2. Smooth solutions and uniform bounds.}
For each $j$ we apply the existence theorem of Chu, Tosatti and Weinkove~\cite[Theorem~1.1]{CTW} with background form $\omega_g$ and smooth datum $F_j-G_0$.
Since $G_0=\log(\omega_g^n/\chi^n)$, the resulting smooth normalized solutions satisfy
\begin{align*}
 \omega_{\varphi_j}^n
 &=e^{F_j-G_0+b_j}\omega_g^n
 =e^{F_j+b_j}\frac{\chi^n}{\omega_g^n}\omega_g^n
 =e^{F_j+b_j}\chi^n,\\
 \omega_{\varphi_j}&>0,\qquad \sup_M\varphi_j=0.
\end{align*}
Applying Proposition~\ref{smooth} and \eqref{eq:ellipticity} with the common data $(r_1,\widetilde\Omega)$, we obtain
\begin{equation}\label{eq:smooth-bounds}
 \begin{aligned}
 |b_j|+\|\varphi_j\|_{C^1}+\|\nabla^2\varphi_j\|_\infty
         +\sup_M\tr_\chi\omega_{\varphi_j}&\le C,\\
 \kappa\Id\le A_{\varphi_j}&\le\kappa^{-1}\Id\mathpunct{.}
 \end{aligned}
\end{equation}
Here $C$ and $\kappa>0$ depend only on $M,J,\omega_g,\chi,K_F,r_0,\Omega$.
In particular, the same trace bound holds for all the approximating families as $F$ varies.

\medskip\noindent\textbf{Step 3. Compactness in coordinates.}
Before fixing the datum, we apply Lemma~\ref{lem:freeze} to the union of these families.
On each compact subset $K$ of a fixed chart there is thus a single modulus $m_K$ such that
\begin{equation*}
 \|D^2\varphi_j(x)-D^2\varphi_j(y)\|
 \le m_K(|x-y|),\qquad x,y\in K.
\end{equation*}
On a finite cover by smaller coordinate balls with compact closures, metric equivalence and \eqref{eq:smooth-bounds} give
\begin{align*}
 \|D\varphi_j\|_\infty&\le C\|d\varphi_j\|_\infty\le C,\\
 \|D^2\varphi_j\|_\infty
 &\le C\|\nabla^2\varphi_j\|_\infty
       +\|\Gamma\|_\infty\|D\varphi_j\|_\infty\le C.
\end{align*}
To prove equicontinuity of the lower derivatives, we integrate along line segments.
For $x,x+h$ in the same closed ball and $k=0,1$, we obtain
\begin{align*}
 D^k\varphi_j(x+h)-D^k\varphi_j(x)
 &=\int_0^1 D^{k+1}\varphi_j(x+th)[h]\,dt,\\
 \|D^k\varphi_j(x+h)-D^k\varphi_j(x)\|
 &\le\|D^{k+1}\varphi_j\|_\infty |h|\le C|h|.
\end{align*}
For fixed $F$, the Arzel\`a--Ascoli theorem and the bound on $b_j$ yield a single subsequence on which $b_j\to b$ and $D^k\varphi_j\to U_k$ uniformly on each closed ball for $0\le k\le2$.
To identify the derivatives, we pass to the limit in the integral identity for $k=0,1$ and subtract the linear term, obtaining
\begin{align*}
 U_k(x+h)-U_k(x)-U_{k+1}(x)[h]
 &=\int_0^1\big(U_{k+1}(x+th)-U_{k+1}(x)\big)[h]\,dt,\\
 \|U_k(x+h)-U_k(x)-U_{k+1}(x)[h]\|
 &\le |h|\sup_{0\le t\le1}\|U_{k+1}(x+th)-U_{k+1}(x)\|\\
 &=o(|h|).
\end{align*}
It follows that $DU_0=U_1$ and $DU_1=U_2$ in the interiors of the balls.
The limits $U_0$ agree on overlaps and define a function $\varphi\in C^2(M)$.
After relabeling the subsequence, we have
\begin{equation}\label{eq:classical-limit}
 \varphi_j\longrightarrow\varphi\quad\text{in }C^2(M),\qquad
 b_j\longrightarrow b,\qquad F_j\longrightarrow F\quad\text{in }C^0(M).
\end{equation}

\medskip\noindent\textbf{Step 4. The limiting equation and estimates.}
The coordinate formula in Section~\ref{sec:frozen-operator} gives
\begin{align*}
 A_{\varphi_j}-A_\varphi
 &=\mathcal P_x(D^2(\varphi_j-\varphi))
   +\mathcal L_x(D(\varphi_j-\varphi)),\\
 \|A_{\varphi_j}-A_\varphi\|_\infty
 &\le C\|\varphi_j-\varphi\|_{C^2}\longrightarrow0.
\end{align*}
Taking limits in \eqref{eq:smooth-bounds} and the smooth equations gives
\begin{align*}
 \kappa |X|_g^2&\le A_\varphi(X,X)
        =\lim_j A_{\varphi_j}(X,X)\le\kappa^{-1}|X|_g^2,\\
 \frac{\omega_\varphi^n}{\omega_g^n}
 &=\det A_\varphi=\lim_j\det A_{\varphi_j}
   =\lim_j e^{F_j+b_j-G_0}=e^{F+b}\frac{\chi^n}{\omega_g^n},\\
 |\sup_M\varphi|&=|\sup_M\varphi-\sup_M\varphi_j|
                \le\|\varphi-\varphi_j\|_\infty\longrightarrow0,\\
 \|\tr_\chi\omega_{\varphi_j}-\tr_\chi\omega_\varphi\|_\infty
 &\le\|\tr_\chi\omega_g\|_\infty\|A_{\varphi_j}-A_\varphi\|_\infty
 \longrightarrow0.
\end{align*}
Thus $(\varphi,b)$ solves \eqref{eq:main}.
The same convergence gives
\begin{align*}
 &|b|+\|\varphi\|_{C^1}+\|\nabla^2\varphi\|_\infty
       +\sup_M\tr_\chi\omega_\varphi\\
 &=\lim_j\big(|b_j|+\|\varphi_j\|_{C^1}+\|\nabla^2\varphi_j\|_\infty
       +\sup_M\tr_\chi\omega_{\varphi_j}\big)\le C.
\end{align*}
The form inequalities $C^{-1}\chi\le\omega_{\varphi_j}\le C\chi$ of Proposition~\ref{smooth} pass to the limit pointwise.
This proves \eqref{eq:bound} and \eqref{eq:metric}, and uniqueness follows from Lemma~\ref{lem:classical-unique}.

\medskip\noindent\textbf{Step 5. The modulus in an arbitrary chart.}
We return to the chart in which we obtained the common modulus in Step~3.
On a compact subset of an overlap, let $T$ be the transition map from that chart to a ball of the finite cover.
For $z_j=\varphi_j-\varphi$ in the target coordinates, the chain rule and \eqref{eq:classical-limit} give
\begin{align*}
 D^2(z_j\circ T)[X,Y]
 &=D^2z_j(T)[DT X,DT Y]+Dz_j(T)[D^2T(X,Y)],\\
 \|D^2(z_j\circ T)\|_\infty
 &\le\|D^2z_j\|_\infty\|DT\|_\infty^2
     +\|Dz_j\|_\infty\|D^2T\|_\infty\longrightarrow0.
\end{align*}
Since finitely many such sets cover $K$, the coordinate Hessians converge uniformly on the whole of $K$.
For $x,y\in K$, we can therefore pass to the limit in Step~3 to obtain
\begin{align*}
 \|D^2\varphi(x)-D^2\varphi(y)\|
 &=\lim_j\|D^2\varphi_j(x)-D^2\varphi_j(y)\|\le m_K(|x-y|).
\end{align*}
Since $m_K$ is independent of the particular datum, the same modulus applies to every limiting solution in the family.
\end{proof}

\begin{proof}[Proof of Corollary~\ref{thm:main}]
\textbf{Step 1. The power modulus.}
With $\Omega(t)=K_F t^\alpha$ and $r_0=1$, we compute
\begin{align*}
 \int_0^1\Omega(t)\,\frac{dt}{t}
 &=K_F\int_0^1t^{\alpha-1}\,dt
 =K_F\left[\frac{t^\alpha}{\alpha}\right]_0^1
 =\frac{K_F}{\alpha}<\infty.
\end{align*}
Theorem~\ref{thm:modulus} therefore gives a unique normalized $C^2$ pair.
For the approximants in \eqref{eq:classical-limit} and any $c\ge1$ such that $c^{-1}\chi\le\omega_g\le c\chi$, the bounds in \eqref{eq:smooth-bounds} and their limits give
\begin{align*}
 \frac{\kappa}{c}\chi
 &\le\kappa\omega_g\le\omega_\varphi
 \le\kappa^{-1}\omega_g\le\frac c\kappa\chi,\\
 n\kappa&\le\tr_g\omega_{\varphi_j}
          =\tr A_{\varphi_j}\le n\kappa^{-1}.
\end{align*}

\medskip\noindent\textbf{Step 2. The prescribed exponent on smooth solutions.}
We first estimate the logarithm of the density relative to the background volume form.
By Lemma~\ref{lem:smoothing} and \eqref{eq:smooth-bounds}, we have
\begin{align*}
 \log f_{\varphi_j}&=F_j+b_j-G_0,\\
 \|\log f_{\varphi_j}\|_{C^\alpha}
 &\le\|F_j\|_{C^\alpha}+|b_j|+\|G_0\|_{C^\alpha}\le C.
\end{align*}
With the convention of \cite[(1.8)]{TWWY}, we have $\cH_J u=\tfrac12(dJdu)^{1,1}$, where $J\eta=-\eta\circ J$ on covectors.
We apply Chu's estimate~\cite[Theorem~1.1]{Chu} to $\varphi_j$, taking both background forms in that theorem to be $\omega_g$.
By \eqref{eq:smooth-bounds} and Step~1,
\begin{align*}
 \omega_g+\cH_J\varphi_j&=\omega_{\varphi_j}>0,\\
 (\omega_g+\cH_J\varphi_j)^n&=e^{F_j+b_j-G_0}\omega_g^n,\\
 \|\varphi_j\|_\infty&\le C,\qquad
 \Delta_g\varphi_j=\tr_g\omega_{\varphi_j}-n\le n(\kappa^{-1}-1).
\end{align*}
In Chu's notation, $\alpha_0$ is the H\"older exponent of the log density $F_j+b_j-G_0$ and $\beta_0$ that of the coefficients of the background form.
The uniform $C^\alpha$ bound above and the smoothness of $\omega_g$ allow us to take $\alpha_0=\beta_0=\alpha$.
His estimate with exponent $\min\{\alpha_0,\beta_0\}=\alpha$ gives
\begin{equation*}
 \|\varphi_j\|_{C^{2,\alpha}(M,g)}\le C
\end{equation*}
with $C$ independent of $j$.

\medskip\noindent\textbf{Step 3. Passage to the limit.}
We work in a chart from Section~\ref{sec:modulus-intro}, suppressing the index $a$ on the coordinate representatives.
Let $Z_{jk}=D^2(\varphi_j-\varphi_k)$ on $D_a$.
For any real matrix $S$, the operator norm and the component norms satisfy
\begin{equation*}
 \max_{i,\ell}|S_{i\ell}|\le\|S\|\le |S|_{\HS}\le\sum_{i,\ell}|S_{i\ell}|.
\end{equation*}
For $0<\alpha'<\alpha$, let $q=\alpha'/\alpha$.
Interpolating the uniform and H\"older bounds at $x\ne y$ gives
\begin{align*}
 \|Z_{jk}(x)-Z_{jk}(y)\|
 &\le\min\big\{2\|Z_{jk}\|_\infty,2C|x-y|^\alpha\big\}\\
 &\le (2\|Z_{jk}\|_\infty)^{1-q}(2C)^q|x-y|^{\alpha'},\\
 [Z_{jk}]_{\alpha'}&\le (2\|Z_{jk}\|_\infty)^{1-q}(2C)^q
 \longrightarrow0
\end{align*}
by \eqref{eq:classical-limit}.
This proves convergence in $C^{2,\alpha'}$.
To retain the full exponent in the estimate, we fix distinct $x,y\in D_a$ and pass to the limit in \eqref{eq:classical-limit}, obtaining
\begin{align*}
 \frac{\|D^2\varphi(x)-D^2\varphi(y)\|}{|x-y|^\alpha}
 &=\lim_{j\to\infty}
   \frac{\|D^2\varphi_j(x)-D^2\varphi_j(y)\|}{|x-y|^\alpha}
 \le C.
\end{align*}
Taking the supremum for each component and summing over the fixed cover gives \eqref{eq:holder}, with $C$ depending only on $M,J,\omega_g,\chi,\alpha,K_F$.
\end{proof}

\subsection{Identification of continuous viscosity solutions}\label{sec:viscosity}

Let $v\in C(M)$ with $\sup_M v=0$.
We call $(v,b')$ a viscosity solution of \eqref{eq:main} if, at every point $x$, each local $C^2$ test function $q$ with $q(x)=v(x)$ satisfies
\begin{align*}
 q\ge v\ \text{near }x
 &\ \Longrightarrow\ A_q(x)\ge0,\quad
    \det A_q(x)\ge e^{F(x)+b'-G_0(x)},\\
 q\le v\ \text{near }x,\quad A_q(x)\ge0
 &\ \Longrightarrow\ \det A_q(x)\le e^{F(x)+b'-G_0(x)}.
\end{align*}
Lower tests outside the closed positive cone impose no condition.

To check that a classical pair $(\varphi,b)$ satisfies these conditions, let $h=q-\varphi$ at a point of contact.
Since $dh(x)=0$, we deduce from \eqref{eq:realprojection} that
\begin{align*}
 2(A_q-A_\varphi)(X,X)
 &=\nabla^2h(X,X)+\nabla^2h(JX,JX),\\
 q\ge\varphi\ \text{locally}
 &\ \Longrightarrow\ \nabla^2h\ge0
 \ \Longrightarrow\ A_q\ge A_\varphi>0,\\
 q\le\varphi\ \text{locally}
 &\ \Longrightarrow\ \nabla^2h\le0
 \ \Longrightarrow\ A_q\le A_\varphi.
\end{align*}
When $A_q>0$, both determinant inequalities follow by monotonicity.
For a singular semipositive lower test we have $\det A_q=0<\det A_\varphi$.

\begin{corollary}\label{cor:viscosity}
If $F$ has a modulus $\Omega$ satisfying \eqref{eq:dini}, every normalized continuous viscosity solution of \eqref{eq:main} agrees with the classical pair of Theorem~\ref{thm:modulus}.
For $F\in C^\alpha$ its potential belongs to $C^{2,\alpha}$ and the pair satisfies \eqref{eq:holder}.
\end{corollary}

\begin{proof}
\textbf{Step 1. The constants.}
Let $(v,b')$ be a viscosity solution and $(\varphi,b)$ the classical pair.
We use translates of the classical potential as upper and lower tests.
Let $x_+$ and $x_-$ be a maximum point and a minimum point of $w=v-\varphi$, respectively, and set $q_\pm=\varphi+w(x_\pm)$.
Then $q_-\le v\le q_+$, $q_\pm(x_\pm)=v(x_\pm)$ and $A_{q_\pm}=A_\varphi>0$.
The two tests give
\begin{align*}
 e^{b'-b}
 &\le\frac{\det A_{q_+}(x_+)}{e^{F(x_+)+b-G_0(x_+)}}
 =\frac{\det A_\varphi(x_+)}{\det A_\varphi(x_+)}=1,\\
 e^{b'-b}
 &\ge\frac{\det A_{q_-}(x_-)}{e^{F(x_-)+b-G_0(x_-)}}
 =\frac{\det A_\varphi(x_-)}{\det A_\varphi(x_-)}=1.
\end{align*}
Thus $b'=b$.

\medskip\noindent\textbf{Step 2. Upper tests for the difference.}
If $\zeta$ touches $w$ from above at $x$, then $\varphi+\zeta$ touches $v$ from above there.
Applying the upper test at $x$, we obtain
\begin{align*}
 A_{\varphi+\zeta}&=A_\varphi+A_\zeta-\Id\ge0,\\
 \det A_{\varphi+\zeta}&\ge e^{F+b-G_0}=\det A_\varphi>0.
\end{align*}
Thus $A_{\varphi+\zeta}>0$.
The supporting plane inequality of Section~\ref{sec:projection} gives
\begin{equation}\label{eq:visc-linear}
 \begin{aligned}
 0&\le\log\det A_{\varphi+\zeta}-\log\det A_\varphi\\
  &\le\tr\big(A_\varphi^{-1}(A_{\varphi+\zeta}-A_\varphi)\big)
   =\tr\big(A_\varphi^{-1}(A_\zeta-\Id)\big)=L_\varphi\zeta.
 \end{aligned}
\end{equation}

\medskip\noindent\textbf{Step 3. A tangent annulus.}
Let $m=\max_M w$ and $\mathcal M_w=\{w=m\}$.
If $\mathcal M_w\ne M$, connectedness gives a boundary point of $\mathcal M_w$.
We center a closed coordinate ball $\overline B_r(0)$ at this point and choose $y\in B_{r/2}(0)\setminus\mathcal M_w$.
We expand the ball about $y$ until it first meets the maximum set.
By compactness there is a point of tangency $x_*$ such that
\begin{align*}
 0<R&:=\min_{z\in\mathcal M_w\cap\overline B_r(0)}|z-y|
   =|x_*-y|\le |y|<r-|y|,\\
 \overline B_R(y)&\subset B_r(0),\qquad
 B_R(y)\cap\mathcal M_w=\varnothing,\qquad
 x_*\in\partial B_R(y)\cap\mathcal M_w.
\end{align*}
On $\overline B_r(0)$, the linearized operator has the form $L_\varphi=a^{ij}\partial_{ij}+\beta^i\partial_i$.
By \eqref{eq:linear-symbol}, metric equivalence and continuity, there is a $\lambda>0$ depending only on the chart and the fixed classical pair such that
\begin{equation*}
 a^{ij}X_iX_j\ge\lambda|X|^2,\qquad
 \|\tr_\R a\|_\infty=\sup\sum_i a^{ii}<\infty,\qquad
 \|\beta\|_\infty<\infty.
\end{equation*}
For $\sigma>0$ we consider the radial barrier
\begin{equation*}
 h(x)=e^{-\sigma|X|^2}-e^{-\sigma R^2},\qquad X=x-y.
\end{equation*}
On $R/2\le |X|\le R$, ellipticity and Cauchy--Schwarz give
\begin{align*}
 4a^{ij}X_iX_j&\ge4\lambda|X|^2\ge\lambda R^2,\\
 |\beta^iX_i|&\le\Big(\sum_i|\beta^i|^2\Big)^{1/2}
                    \Big(\sum_i|X_i|^2\Big)^{1/2}\le \|\beta\|_\infty|X|\le \|\beta\|_\infty R.
\end{align*}
Differentiating the barrier gives
\begin{align*}
 \partial_i h&=-2\sigma X_i e^{-\sigma|X|^2},\\
 \partial_{ij}h
 &=-2\sigma\big(\delta_{ij}e^{-\sigma|X|^2}
                -2\sigma X_iX_je^{-\sigma|X|^2}\big)\\
 &=(-2\sigma\delta_{ij}+4\sigma^2X_iX_j)e^{-\sigma|X|^2},\\
 L_\varphi h
 &=\sigma e^{-\sigma|X|^2}
   \left(4\sigma a^{ij}X_iX_j-2\sum_i a^{ii}-2\beta^i X_i\right)\\
 &\ge\sigma e^{-\sigma|X|^2}
   \big(4\sigma\lambda|X|^2-2\|\tr_\R a\|_\infty-2\|\beta\|_\infty|X|\big)\\
 &\ge\sigma e^{-\sigma|X|^2}
   \big(\sigma\lambda R^2-2\|\tr_\R a\|_\infty-2R\|\beta\|_\infty\big).
\end{align*}
We make the last bracket equal to one by taking
\begin{equation*}
 \sigma=\frac{1+2\|\tr_\R a\|_\infty+2R\|\beta\|_\infty}{\lambda R^2}.
\end{equation*}
Since the inner sphere is disjoint from the maximum set, we can choose the amplitude
\begin{equation*}
 \delta=\frac{m-\max_{\partial B_{R/2}(y)}w}
 {e^{-\sigma R^2/4}-e^{-\sigma R^2}}>0.
\end{equation*}

\medskip\noindent\textbf{Step 4. Contact with the barrier.}
On the closed annulus, we therefore have
\begin{equation*}
 L_\varphi h\ge \sigma e^{-\sigma|X|^2}>0.
\end{equation*}
With this choice of $\delta$, the function $W=w+\delta h$ has the same maximum on both boundary spheres, since
\begin{align*}
 \max_{|X|=R/2}W
 &=\max_{|X|=R/2}w+\delta(e^{-\sigma R^2/4}-e^{-\sigma R^2})=m,\\
 \max_{|X|=R}W&=\max_{|X|=R}w=w(x_*)=m.
\end{align*}
Let $m'$ be the maximum of $W$ on the closed annulus.

\medskip\noindent\textbf{Case 1. $m'>m$.}
Since both boundary maxima are smaller than $m'$, there is an interior maximizer $z$.
Here $m'-\delta h$ touches $w$ from above.
Applying \eqref{eq:visc-linear} at $z$ gives the contradiction
\begin{equation*}
 0\le L_\varphi(m'-\delta h)(z)
   =-\delta L_\varphi h(z)<0.
\end{equation*}

\medskip\noindent\textbf{Case 2. $m'=m$.}
Here $W\le m$ throughout the annulus.
Outside the outer sphere we have
\begin{equation*}
 |X|\ge R\ \Longrightarrow\ h\le0
 \ \Longrightarrow\ W\le w\le m=W(x_*).
\end{equation*}
Thus $m-\delta h$ touches $w$ from above in a full neighborhood of $x_*$.
Applying \eqref{eq:visc-linear} at this point gives
\begin{equation*}
 0\le L_\varphi(m-\delta h)(x_*)
   =-\delta L_\varphi h(x_*)<0.
\end{equation*}
Consequently $\mathcal M_w=M$ and $v=\varphi+m$.
Since $0=\sup_M v=\sup_M\varphi+m=m$, the potentials agree.
Corollary~\ref{thm:main} gives \eqref{eq:holder} for H\"older data.
\end{proof}

\subsection{Bounded potentials in the K\"ahler case}\label{sec:kahler}

In this subsection $J$ is integrable and $\chi=\omega_g$ is K\"ahler.
For $V_g=\int_M\omega_g^n$ and $d\mu_g=\omega_g^n/V_g$, we impose the mass normalization
\begin{equation*}
 \int_M e^F\,d\mu_g=1.
\end{equation*}
There is a cover of $M$ by holomorphic coordinate balls on each of which $\omega_g=\ii\partial\bar\partial\rho$ for a smooth local potential $\rho$.
If $v$ is bounded and $\omega_g$-plurisubharmonic, then $\rho+v$ is locally bounded and plurisubharmonic.
Its Bedford--Taylor product~\cite{BT} defines the measure $(\omega_g+\ii\partial\bar\partial v)^n$ on the ball.

\begin{corollary}\label{cor:psh}
Under these assumptions, suppose $F$ has a modulus $\Omega$ satisfying \eqref{eq:dini}.
Let $v$ be bounded and $\omega_g$-plurisubharmonic with
\begin{equation*}
 \sup_M v=0,\qquad
 (\omega_g+\ii\partial\bar\partial v)^n=e^F\omega_g^n.
\end{equation*}
Then $(v,0)$ is the classical pair of Theorem~\ref{thm:modulus}.
For $F\in C^\alpha$ this gives the estimate for bounded potentials in \cite[Theorem~1.1]{LWZ}.
\end{corollary}

\begin{proof}
\textbf{Step 1. The mass of the classical solution.}
Let $(\varphi,b)$ be the pair of Theorem~\ref{thm:modulus}.
For $u\in C^2(M)$, integrability of the complex structure gives
\begin{align*}
 d^cu&=-du\circ J=i(\bar\partial u-\partial u),\\
 dd^cu&=i(\partial\bar\partial u-\bar\partial\partial u)
        =2\ii\partial\bar\partial u,\\
 \omega_u&=\omega_g+\tfrac12dd^cu
          =\omega_g+\ii\partial\bar\partial u.
\end{align*}
This is the convention of \cite[(1.1)]{LWZ}.
We compute the mass first for the smooth approximants in \eqref{eq:classical-limit}, setting $\omega_j=\omega_{\varphi_j}$.
Since $d\omega_j=d\omega_g+\tfrac12d^2d^c\varphi_j=0$, we have
\begin{align*}
 S_j&:=\sum_{k=0}^{n-1}\omega_j^k\wedge\omega_g^{n-1-k},
 \qquad dS_j=0,\\
 (\omega_j-\omega_g)\wedge S_j
 &=\sum_{k=0}^{n-1}\big(\omega_j^{k+1}\wedge\omega_g^{n-1-k}
                  -\omega_j^k\wedge\omega_g^{n-k}\big)
 =\omega_j^n-\omega_g^n,\\
 \omega_j^n-\omega_g^n
 &=\tfrac12 dd^c\varphi_j\wedge S_j
 =\tfrac12 d(d^c\varphi_j\wedge S_j)+\tfrac12 d^c\varphi_j\wedge dS_j\\
 &=\tfrac12 d(d^c\varphi_j\wedge S_j),\\
 \int_M\omega_j^n-V_g
 &=\tfrac12\int_{\partial M}d^c\varphi_j\wedge S_j=0.
\end{align*}
By the $C^2$ convergence in \eqref{eq:classical-limit},
\begin{align*}
 \omega_j-\omega_\varphi&=\ii\partial\bar\partial(\varphi_j-\varphi)
       \longrightarrow 0\quad\text{uniformly},\\
 \omega_j^n-\omega_\varphi^n
 &=(\omega_j-\omega_\varphi)\wedge
   \sum_{k=0}^{n-1}\omega_j^k\wedge\omega_\varphi^{n-1-k}
       \longrightarrow 0\quad\text{uniformly}.
\end{align*}
Thus \eqref{eq:main} and the mass normalization yield
\begin{align*}
 V_g&=\lim_{j\to\infty}\int_M\omega_j^n
     =\int_M\omega_\varphi^n
     =e^b V_g\int_M e^F\,d\mu_g=e^b V_g,\\
 V_g&>0\quad\Longrightarrow\quad e^b=1\quad\Longrightarrow\quad b=0.
\end{align*}

\medskip\noindent\textbf{Step 2. Equality of the bounded potentials.}
For the classical solution we first verify that the pointwise determinant and the Bedford--Taylor product define the same measure.
On a smaller coordinate ball, let $p=\rho+\varphi$ and choose a smooth nonnegative radial mollifier $\theta$ of mass one supported in $B_1$.
Let $\theta(\xi)=\theta_0(|\xi|)$ and $a=|\mathbb S^{2n-1}|$.
Since $\ii\partial\bar\partial p=\omega_\varphi>0$, the Euclidean Laplacian satisfies $\Delta p\ge0$.
Differentiating the spherical mean with respect to the radius and applying the divergence theorem, we obtain
\begin{align*}
 m(z,t)&=\frac1a\int_{\mathbb S^{2n-1}}p(z+t\xi)\,dS_\xi,\\
 \partial_t m(z,t)
 &=\frac1a\int_{\mathbb S^{2n-1}}Dp(z+t\xi)[\xi]\,dS_\xi\\
 &=\frac1{at^{2n-1}}\int_{\partial B_t(z)}\partial_\nu p\,dS
  =\frac1{at^{2n-1}}\int_{B_t(z)}\Delta p\,dx\ge0.
\end{align*}
For $\eps\downarrow0$ the smooth convolutions therefore satisfy
\begin{align*}
 p_\eps(z)&:=\int_{B_1}p(z-\eps\xi)\theta(\xi)\,d\xi
   =a\int_0^1 m(z,\eps s)\theta_0(s)s^{2n-1}\,ds\downarrow p(z),\\
 \ii\partial\bar\partial p_\eps(z)
 &=\int_{B_1}\ii\partial\bar\partial p(z-\eps\xi)\theta(\xi)\,d\xi\ge0,\\
 \|D^kp_\eps(z)-D^kp(z)\|
 &\le\sup_{|h|\le\eps}\|D^kp(z+h)-D^kp(z)\|\longrightarrow0
 \qquad(0\le k\le2)
\end{align*}
locally uniformly.
The decreasing approximation gives convergence in the sense of Bedford--Taylor, while the $C^2$ convergence identifies the limit with the classical measure.
Thus
\begin{align*}
 (\ii\partial\bar\partial p)^n_{\rm BT}
 &=\lim_{\eps\downarrow0}(\ii\partial\bar\partial p_\eps)^n
   =\omega_\varphi^n\\
 &=e^F\omega_g^n=(\ii\partial\bar\partial(\rho+v))^n_{\rm BT}
\end{align*}
as measures.
With the convention of B{\l}ocki~\cite[Theorem~1.1]{Blocki}, the corresponding potentials are $\varphi/2$ and $v/2$, since
\begin{align*}
 \omega_g+dd^c(\varphi/2)&=dd^c\big((\rho+\varphi)/2\big)=\omega_\varphi,\\
 \omega_g+dd^c(v/2)&=dd^c\big((\rho+v)/2\big)
                    =\omega_g+\ii\partial\bar\partial v.
\end{align*}
Applying his uniqueness theorem to $\varphi/2$ and $v/2$ gives
\begin{align*}
 v/2&=\varphi/2+c,\qquad
 0=\sup_M v=\sup_M\varphi+2c=2c.
\end{align*}
Thus $v=\varphi$ pointwise.

\medskip\noindent\textbf{Step 3. Mean normalization.}
For $F\in C^\alpha$, let $u$ be any bounded $\omega_g$-plurisubharmonic solution with $\int_M u\,d\mu_g=0$, as in \cite[Theorem~1.1]{LWZ}.
To recover the normalization used above, we set $v=u-\sup_Mu$.
Then $\omega_v=\omega_u$ and $\sup_Mv=0$.
By the preceding steps and \eqref{eq:holder}, we have $\|v\|_{C^{2,\alpha}}\le C$.
Since $\mu_g(M)=1$, we obtain
\begin{align*}
 \bar v&:=\int_M v\,d\mu_g
 =\int_Mu\,d\mu_g-\mu_g(M)\sup_Mu=-\sup_Mu,\\
 u&=v-\bar v,\qquad |\bar v|\le\int_M|v|\,d\mu_g\le\|v\|_\infty,\\
 \|u\|_{C^{2,\alpha}}
 &\le\|v\|_{C^{2,\alpha}}+|\bar v|
 \le 2\|v\|_{C^{2,\alpha}}\le 2C.\qedhere
\end{align*}
\end{proof}

\section{Necessity on each fixed background}\label{converse}
By Theorem~\ref{thm:modulus}, condition~(1) of Theorem~\ref{thm:B} implies (2)--(4).
Suppose now that $\Omega$ is concave and its Dini integral diverges.
For any prescribed point $o\in M$ we construct smooth data $F_N\in\Cls$ for which $\tr_\chi\omega_{\varphi_N}(o)\to\infty$.
The uniform limit of the $F_N$ will give a datum for which no classical solution exists.

\subsection{A deformation preserving the determinant at one point}
Let $(\varphi_*,b_*)$ be the normalized smooth solution for $F=0$, given by \cite[Theorem~1.1]{CTW} with $\log(\chi^n/\omega_g^n)$ included in the prescribed datum.
We choose real coordinates, grouped into $z\in\C^n$, in which $J(o)$ is standard and $\omega_g(o)=\ii\sum_a dz_a\wedge d\bar z_a$.
After a unitary change of coordinates, $A_{\varphi_*}(o)$ is diagonal.
We extend the frame at $o$ to a smooth local unitary frame and set
\begin{equation*}
 B_0=A_{\varphi_*}(o)=\operatorname{diag}(\gamma_1,\ldots,\gamma_n)>0.
\end{equation*}
By \eqref{eq:realprojection} and the coordinate formula of Section~\ref{sec:frozen-operator},
\begin{equation*}
 A_{\varphi_*+h}=A_{\varphi_*}+\mathcal P_z(D^2h)+\mathcal L_z(Dh),\qquad
 \mathcal P_0(D^2h)=(h_{a\bar b})_{a,b}.
\end{equation*}
Thus a real diagonal matrix $B$ gives a quadratic polynomial $q_B(z)=\sum_a B_{aa}|z_a|^2$ with $\mathcal P_0(D^2q_B)=B$.

Choose $0<\rho_0<\min\{1,r_0\}$ so that the closed coordinate ball of radius $\rho_0$ lies in the chart.
For $j\ge0$ let
\begin{equation*}
 \rho_j=4^{-j}\rho_0,\qquad
 \delta_j=\eps\Omega(\rho_j),\qquad
 S_j=1+\sum_{i<j}\delta_i,
\end{equation*}
where $\eps>0$ is small enough that $\delta_0\le1$.
The divergence of the Dini integral gives
\begin{align*}
 \int_{\rho_{j+1}}^{\rho_j}\Omega(r)\,\frac{dr}{r}
 &\le(\log4)\Omega(\rho_j),\\
 S_j&\ge1+\frac{\eps}{\log4}\int_{\rho_j}^{\rho_0}\Omega(r)\,\frac{dr}{r}
 \longrightarrow\infty.
\end{align*}
On the other hand, $\delta_j\le1$ gives $S_j\le1+j$.

We multiply the first eigenvalue by $S_j$ and rescale all eigenvalues to restore the determinant.
The resulting matrix is
\begin{equation*}
 B_j=S_j^{-1/n}\operatorname{diag}(S_j\gamma_1,\gamma_2,\ldots,\gamma_n),
 \qquad \det B_j=S_j^{-1}S_j\det B_0=\det B_0.
\end{equation*}
Since $S_{j+1}-S_j=\delta_j$, the mean value theorem gives
\begin{align*}
 S_{j+1}^{1-1/n}-S_j^{1-1/n}
 &\le(1-1/n)\delta_j S_j^{-1/n},\\
 S_j^{-1/n}-S_{j+1}^{-1/n}
 &\le n^{-1}\delta_j S_j^{-1-1/n},\\
 \|B_{j+1}-B_j\|&\le C\delta_j S_j^{-1/n}.
\end{align*}
For a smooth cutoff $\eta$ supported in the unit ball and equal to one on the half ball, put
\begin{equation*}
 h_j(z)=\eta(z/\rho_j)q_{B_{j+1}-B_j}(z),\qquad
 U_N=\varphi_*+\sum_{j=0}^{N-1}h_j,\qquad \varphi_N=U_N-\sup_M U_N.
\end{equation*}
The functions $h_j$ extend smoothly by zero.
On $|z|<\rho_j$ all preceding cutoffs equal one, and hence
\begin{equation*}
 U_j=\varphi_*+\sum_{i<j}q_{B_{i+1}-B_i}=\varphi_*+q_{B_j-B_0}.
\end{equation*}
Since $dh_j(o)=0$ and adding a constant does not change $A_{\varphi_N}$, we have
\begin{equation}\label{diverges}
 A_{\varphi_N}(o)=B_N,\qquad
 \tr B_N=\gamma_1 S_N^{1-1/n}+S_N^{-1/n}\sum_{a>1}\gamma_a\longrightarrow\infty.
\end{equation}
To estimate the cutoff derivatives, we rescale to the unit ball.
Since $q_{B_{j+1}-B_j}$ is homogeneous of degree two,
\begin{align*}
 h_j(\rho_j y)&=\rho_j^2\,\eta(y)q_{B_{j+1}-B_j}(y),\\
 D_y^k(\eta q_{B_{j+1}-B_j})
 &=\sum_{a=0}^k\binom{k}{a}
  \operatorname{Sym}(D_y^a\eta\otimes D_y^{k-a}q_{B_{j+1}-B_j}),\\
 \sup_{|y|\le1}|D_y^k(\eta q_{B_{j+1}-B_j})|&\le C\|B_{j+1}-B_j\|,\qquad 0\le k\le3,\\
 \|D_z^k h_j\|_\infty
 &\le C\rho_j^{2-k}\delta_j S_j^{-1/n},\\
 \sum_{j\ge0}\|h_j\|_{C^1}
 &\le C\sum_{j\ge0}\rho_j\delta_j S_j^{-1/n}\le\tfrac43 C\rho_0.
\end{align*}

\subsection{Positivity on each rescaled ball}
On the $j$th ball we set $z=\rho_j y$ and use $D$ for differentiation with respect to $z$.
To compare the matrices at successive scales, we multiply each on the left and right by
\begin{equation*}
 W=S_j^{1/(2n)}\operatorname{diag}(S_j^{-1/2},1,\ldots,1).
\end{equation*}
Then $\det W=1$, $WB_jW=B_0$ and $\|W\|^2=S_j^{1/n}$.

For $q=q_{B_j-B_0}$, subtracting the value at the center gives
\begin{align*}
 W A_{U_j}W&=B_0+H,\\
 H&=W\big(A_{\varphi_*}-B_0+(\mathcal P_z-\mathcal P_0)(D^2q)+\mathcal L_z(Dq)\big)W.
\end{align*}
For the increment $h_j$ we keep the complex Hessian for the constant structure $J(o)$ separate from the remaining terms.
This gives
\begin{align*}
 W A_{U_{j+1}}W&=B_0+H+E+\mathcal R,\\
 E&=W\mathcal P_0(D^2h_j)W,\\
 \mathcal R&=W\big((\mathcal P_z-\mathcal P_0)(D^2h_j)+\mathcal L_z(Dh_j)\big)W.
\end{align*}
In $C^1_y$ on the unit ball, $\|A_{\varphi_*}-B_0\|+\|\mathcal P_z-\mathcal P_0\|\le C\rho_j$ and $\|\mathcal L_z\|\le C$.
Differentiating the cutoff at scale one gives
\begin{align*}
 \|D_z^2q\|+\rho_j^{-1}\|D_zq\|&\le CS_j^{1-1/n},&
 \|D_z^2h_j\|+\rho_j^{-1}\|D_zh_j\|&\le C\delta_j S_j^{-1/n}.
\end{align*}
The same bounds hold after one derivative in $y$, since $D_y=\rho_j D_z$.
Multiplication by $W$ on both sides yields
\begin{align*}
 \|H\|_{C^1_y}
 &\le CS_j^{1/n}\big(\rho_j+\rho_j S_j^{1-1/n}+\rho_j S_j^{1-1/n}\big)
 \le C\rho_j S_j,\\
 \|E\|_{C^1_y}&\le CS_j^{1/n}\delta_j S_j^{-1/n}\le C\delta_j,\\
 \|\mathcal R\|_{C^1_y}
 &\le CS_j^{1/n}\big(\rho_j\delta_j S_j^{-1/n}+\rho_j\delta_j S_j^{-1/n}\big)
 \le C\rho_j\delta_j.
\end{align*}
Since $\delta_j\le1$,
\begin{equation*}
 \sum_{j\ge0}\rho_j S_j\le\rho_0\sum_{j\ge0}4^{-j}(1+j)=16\rho_0/9.
\end{equation*}
Let $\gamma_{\min}=\min_a\gamma_a$.
With the chart and the cutoff fixed, we first decrease $\rho_0$ and then $\eps>0$ so that
\begin{align*}
 16C\rho_0/9&\le\gamma_{\min}/8,\\
 \eps\Omega(\rho_0)&\le1,\qquad C(1+\rho_0)\eps\Omega(\rho_0)\le\gamma_{\min}/8.
\end{align*}
For $0\le a,b,c\le1$ it follows that
\begin{align*}
 \|aH+bE+c\mathcal R\|
 &\le C\rho_jS_j+C(1+\rho_j)\delta_j\le\gamma_{\min}/4,\\
 B_0+aH+bE+c\mathcal R&\ge(3\gamma_{\min}/4)\Id.
\end{align*}
In particular $W A_{U_{j+1}} W$ is positive on the $j$th ball.
Outside that ball $U_{j+1}=U_j$, so induction starting with $\varphi_*$ proves global positivity.

\subsection{The common modulus of the log densities}
Let $F_N=\log(\omega_{\varphi_N}^n/\chi^n)-b_*$, so $F_0=0$.
The change from $F_j$ to $F_{j+1}$ is supported in the $j$th ball.
There the factors involving $\chi$ and $b_*$ cancel.
For positive Hermitian matrices let $G(A)=\log\det\nolimits_{\C} A$.
Since $\det W=1$,
\begin{align*}
 F_{j+1}-F_j
 &=G\big(WA_{U_{j+1}}W\big)-G\big(WA_{U_j}W\big)\\
 &=G(B_0+H+E+\mathcal R)-G(B_0+H)=g_j+e_j,
\end{align*}
where
\begin{align*}
 g_j&=G(B_0+E)-G(B_0),\\
 e_j&=\int_0^1DG(B_0+H+E+s\mathcal R)[\mathcal R]\,\dd s\\
 &\quad+\int_0^1\!\int_0^1D^2G(B_0+sH+tE)[H,E]\,\dd s\,\dd t.
\end{align*}
For the second integral we used the identity
\begin{align*}
 &G(B_0+H+E)-G(B_0+H)-G(B_0+E)+G(B_0)\\
 &\qquad=\int_0^1\big(DG(B_0+H+tE)-DG(B_0+tE)\big)[E]\,dt\\
 &\qquad=\int_0^1\int_0^1D^2G(B_0+sH+tE)[H,E]\,ds\,dt.
\end{align*}
The functions $g_j$ and $e_j$ extend smoothly by zero.
On the half ball, $B_0+E=WB_{j+1}W$ has determinant $\det B_0$, so $g_j$ vanishes there.
In particular the $g_j$ have disjoint supports.

Let $\partial$ denote a derivative in a unit $y$-direction.
In the two integrands below $A$ stands for $B_0+H+E+s\mathcal R$ and $B_0+sH+tE$, respectively.
The chain rule gives
\begin{align*}
 \partial\big(DG(A)[\mathcal R]\big)
 &=D^2G(A)[\partial A,\mathcal R]+DG(A)[\partial \mathcal R],\\
 \partial\big(D^2G(A)[H,E]\big)
 &=D^3G(A)[\partial A,H,E]+D^2G(A)[\partial H,E]\\
 &\quad+D^2G(A)[H,\partial E].
\end{align*}
The derivatives of $G$ up to order three are uniformly bounded on the matrix ball $\|A-B_0\|\le\gamma_{\min}/4$, so
\begin{align*}
 \|g_j\|_{C^1_y}&\le C\|E\|_{C^1_y}\le C\delta_j,\\
 \|e_j\|_{C^1_y}
 &\le C\big(\|\mathcal R\|_{C^1_y}+\|H\|_{C^1_y}\|E\|_{C^1_y}\big)\\
 &\le C(\rho_j\delta_j+\rho_j S_j\delta_j)\le C\rho_j S_j\delta_j.
\end{align*}
Returning to the manifold yields
\begin{align*}
 \|g_j\|_\infty+\rho_j\|\dd g_j\|_\infty&\le C\delta_j,&
 \|e_j\|_\infty+\rho_j\|\dd e_j\|_\infty&\le C\rho_j S_j\delta_j.
\end{align*}
For $r=d_g(x,x')\le r_0$, concavity gives
\begin{align*}
 \delta_j\min(1,r/\rho_j)
 &=\eps
 \begin{cases}
 (r/\rho_j)\Omega(\rho_j),&r\le\rho_j,\\
 \Omega(\rho_j),&r>\rho_j
 \end{cases}
 \ \le\eps\Omega(r).
\end{align*}
Combining the supremum and gradient estimates for each increment gives
\begin{align*}
 |g_j(x)-g_j(x')|&\le\min(2\|g_j\|_\infty,r\|\dd g_j\|_\infty)
    \le C\delta_j\min(1,r/\rho_j)\le C\eps\Omega(r),\\
 |e_j(x)-e_j(x')|&\le C\rho_j S_j\delta_j\min(1,r/\rho_j)
    \le C\eps\rho_j S_j\Omega(r).
\end{align*}
At most two of the $g_j$ contribute at the two endpoints, so
\begin{align*}
 |F_N(x)-F_N(x')|&\le C\eps\Omega(r)(2+\textstyle\sum_j\rho_j S_j),\\
 \|F_N\|_\infty&\le C\eps\Omega(\rho_0)(1+\textstyle\sum_j\rho_j S_j).
\end{align*}
With $\rho_0$ fixed we further decrease $\eps>0$ so that
\begin{align*}
 C\eps(2+16\rho_0/9)&\le1,&
 C\eps\Omega(\rho_0)(1+16\rho_0/9)&\le K_F.
\end{align*}
Thus $F_N\in\Cls$ for every $N$.
The fixed metrics are equivalent, so \eqref{diverges} gives $\tr_\chi\omega_{\varphi_N}(o)\ge c\tr B_N\to\infty$.
Moreover,
\begin{equation*}
 \tr_\chi\omega_{\varphi_N}(o)\le C(1+|\dd \varphi_N(o)|+|\nabla^2\varphi_N(o)|)
\end{equation*}
by \eqref{eq:realprojection}.
Since $|\sup_M U_N-\sup_M U_{N-1}|\le\|h_{N-1}\|_\infty$, the common $C^1$ bound from the summable increments forces $|\nabla^2\varphi_N(o)|\to\infty$.
Thus (2) and (3) both fail.

\subsection{Nonexistence for the limiting datum}
In the decomposition $F_{j+1}-F_j=g_j+e_j$ the $g_j$ have disjoint supports.
For $N>m$ the preceding estimates give
\begin{align*}
 \|F_N-F_m\|_\infty
 &\le C\sup_{j\ge m}\delta_j+C\sum_{j\ge m}\rho_j S_j\delta_j\longrightarrow0,\\
 \sum_j\|h_j\|_{C^1}&\le C\sum_j \rho_j\delta_jS_j^{-1/n}<\infty.
\end{align*}
Here $S_j\le1+j$ and $\delta_j\to0$.
It follows that $F_N\to F_\infty\in\Cls$ uniformly.
The series for $U_N$ converges in $C^1$, so $\sup_M U_N$ converges as well.
Thus $\varphi_N\to\varphi_\infty$ in $C^1$.
On compact subsets of $M\setminus\{o\}$ the potentials eventually agree up to constants.
There $\varphi_\infty$ is smooth, $\omega_{\varphi_\infty}>0$, and $\omega_{\varphi_\infty}^n=e^{F_\infty+b_*}\chi^n$.

\medskip\noindent\textbf{A second difference at the center.}
Let $w=\varphi_\infty-\varphi_*$ and let $e$ be the first real coordinate vector.
At $\pm t_j e$, where $t_j=\rho_j/3$, the cutoffs of indices $i\le j$ equal one and those of indices $i>j$ vanish.
All the quadratic corrections vanish at $o$.
The normalizing constants cancel in the second difference, and hence
\begin{align*}
 \frac{w(t_j e)+w(-t_j e)-2w(0)}{t_j^2}
 &=2\sum_{i=0}^j(B_{i+1}-B_i)_{11}\\
 &=2\gamma_1(S_{j+1}^{1-1/n}-1)\longrightarrow\infty.
\end{align*}
Since $\varphi_*$ is smooth, $\varphi_\infty$ has no $C^2$ extension across $o$.

\medskip\noindent\textbf{Exclusion of any other solution.}
Suppose $(v,b)$ solves \eqref{eq:main} classically for $F_\infty$.
At a maximum $x_N^+$ and a minimum $x_N^-$ of $\varphi_N-v$, comparison of the Hermitian matrices gives
\begin{equation*}
 (F_N-F_\infty)(x_N^+)\le b-b_*\le(F_N-F_\infty)(x_N^-).
\end{equation*}
In particular $|b-b_*|\le\|F_N-F_\infty\|_\infty\to0$, so $b=b_*$.
On $M\setminus\{o\}$ put $a=\varphi_\infty-v$ and $\omega_s=(1-s)\omega_v+s\omega_{\varphi_\infty}$.
Differentiation of the log determinant gives
\begin{equation*}
 0=\log\frac{\omega_{\varphi_\infty}^n}{\omega_v^n}
 =\int_0^1\tr_{\omega_s}\big(\tfrac12(\dd\dd^ca)^{1,1}\big)\,\dd s.
\end{equation*}
On every relatively compact open subset of the punctured manifold the two forms have a common positive lower bound and a finite upper bound.
Thus the same is true for $\omega_s$ uniformly in $s$, and \eqref{eq:realprojection} gives a locally uniformly elliptic linear equation for $a$ with no zeroth-order term.
If $a$ is nonconstant, at least one of its two extrema on $M$ is attained away from $o$.
The punctured manifold is connected since $\dim_{\R}M=2n\ge4$.
The strong maximum principle applied to $a$ or $-a$ forces $a\equiv c$ there.
Continuity gives $\varphi_\infty=v+c$ on $M$, contrary to the second difference above.
Thus (4) fails, proving Theorem~\ref{thm:B}.\hfill$\square$

\begin{remark}[General nondecreasing upper moduli]
For a general $\Omega$ the exact condition on the data class in Theorem~\ref{thm:B} is the Dini condition on
\begin{equation*}
 \oeff(0)=0,\qquad \oeff(r)=r\inf_{0<s\le r}\frac{\Omega(s)}s
 \quad(0<r\le r_0).
\end{equation*}
One has $\oeff\le\Omega$, and $\oeff(r)/r$ is nonincreasing.
If $0<r<t\le r_0$, then
\begin{equation*}
 \frac{t\Omega(s)}s\ge
 \begin{cases}
 r\Omega(s)/s\ge\oeff(r)&(0<s\le r),\\
 \Omega(r)\ge\oeff(r)&(r<s\le t).
 \end{cases}
\end{equation*}
Taking the infimum gives $\oeff(r)\le\oeff(t)\le(t/r)\oeff(r)$.
Dividing a minimizing geodesic of length $r$ into $\lceil r/s\rceil$ equal pieces gives
\begin{equation*}
 |F(x)-F(y)|\le \lceil r/s\rceil\,\Omega(s)\le 2r\,\Omega(s)/s
 \quad(0<s\le r),\qquad |F(x)-F(y)|\le2\oeff(r).
\end{equation*}
Consequently Theorem~\ref{thm:modulus} applies with $2\oeff$ whenever $\oeff$ is Dini.
If the integral diverges for $\oeff$, the same construction with $\delta_j=\eps\oeff(\rho_j)$ works because
\begin{align*}
 \int_{\rho_{j+1}}^{\rho_j}\oeff(r)\,\frac{\dd r}{r}
 &\le(\log4)\oeff(\rho_j),\\
 \delta_j\min(1,r/\rho_j)&\le\eps\oeff(r)\le\eps\Omega(r).
\end{align*}
For concave $\Omega$ the function $\Omega(r)/r$ is nonincreasing, so $\oeff=\Omega$.
\end{remark}

\section*{Use of AI and formal verification}\begingroup\makeatletter\def\@currentlabel{Use of AI and formal verification}\label{sec:verification}\endgroup
The work of Li, Wang and Zheng~\cite{LWZ} drew our attention to the question of Chen and Cheng~\cite[Conjecture~1.1]{ChenCheng}.
We chose to study it on almost Hermitian manifolds by elliptic methods.
Discussions with ChatGPT~6.2~Astra helped us develop the arguments and check the calculations, particularly in the comparison across scales and the construction of the non-Dini examples.
We used generative AI in drafting and revising the manuscript and OpenAI Codex in developing and testing the Lean~4 proofs.
The authors take full responsibility for the mathematics, references and code.

The numbered theorems, propositions, lemmas and corollaries have been formalized in Lean~4.
Some of the formal proofs differ from those presented here.
The source code and a guide to the proofs are available at \url{https://github.com/YijieMiao/AlmostHermitianMA-Lean}.

\begingroup
\renewcommand{\addcontentsline}[3]{}

\endgroup
\end{document}